\documentclass[11pt]{amsart}
\usepackage[T1]{fontenc}
\usepackage{a4wide,amsmath,amssymb,amsthm,mathtools}
\usepackage{booktabs,array,tikz}
\usepackage{subcaption}
\usepackage[colorlinks=true,linkcolor=blue,citecolor=blue,urlcolor=blue]{hyperref}
\usepackage[mathscr]{eucal}

\numberwithin{equation}{section}

\theoremstyle{plain}
\newtheorem{theorem}{Theorem}[section]
\newtheorem{lemma}[theorem]{Lemma}
\newtheorem{proposition}[theorem]{Proposition}
\newtheorem{corollary}[theorem]{Corollary}

\theoremstyle{definition}
\newtheorem{definition}[theorem]{Definition}
\newtheorem{example}[theorem]{Example}

\newtheorem{question}{Question}

\theoremstyle{remark}

\newtheorem{remark}[theorem]{Remark}
\newcommand{\F}{\mathbb F}

\newcommand{\N}{\mathbb N}

\newcommand{\sfT}{\mathsf{T}}
\newcommand{\core}{\mathsf{core}}

\newcommand{\scrX}{\mathscr{X}}

\DeclareMathOperator{\rank}{rank}

\DeclareMathOperator{\im}{im}

\newcommand{\grape}[2][0]{%
 \draw[thick,fill] (#2.center) circle(2pt)
   -- +({30+#1}:0.5) +(0,0) -- +({-30+#1}:0.5);
 \draw[thick] (#2.center) +({30+#1}:0.5)
   arc ({120+#1}:{-120+#1}:{0.5/sqrt(3)});
}

\title[Degree-one generation for graph configuration spaces]
{Degree-one generation of the cohomology rings
of graph configuration spaces}
\author{Byung Hee An}
\address{Department of Mathematics Education, Kyungpook National University, Daegu 41566, Republic of Korea}
\email{anbyhee@knu.ac.kr}
\date{December 9, 2026}
\subjclass[2020]{Primary 55R80, 20F36; Secondary 05C10, 57M15}
\keywords{Graph configuration space, graph braid group, cup product,
degree-one generation, forbidden topological subgraph}
\begin{document}
\begin{abstract}
We classify when the cohomology ring of an unordered graph
configuration space is generated in degree one, for every finite
connected graph with at least one edge, every particle number,
and every nonzero commutative coefficient ring with identity.
The complete topological obstruction sets are empty for at most
two particles, consist of seven graphs for three particles and
two graphs for four particles, and reduce to a single graph for
every particle number at least five.  The same classification
holds over all such coefficient rings, and every failure is
detected in degree two.  We also describe the allowed graphs by
cutting separating edges with essential vertices on both sides,
retaining the pendant ends.  Apart from the interval and circle,
the resulting pieces have a feedback point or are subdivisions
of $\mathsf K_4$ with possible pendant edges at three particles;
they are generalized suns or elementary bunches of grapes at
four particles; and they are elementary bunches of grapes at
five or more particles.  Consequently, generation at every
particle number is equivalent to being a bunch of grapes, and
it suffices to test five particles.  The proofs combine integral
cup evaluations, homology bases, and gluing along the cut edges.
\end{abstract}
\maketitle

\setcounter{tocdepth}{2}
\tableofcontents

\section{Introduction}
For a finite connected graph $\Gamma$ with at least one edge, let
\[
 B_n\Gamma=\bigl\{\{x_1,\ldots,x_n\}\subset\Gamma:
                              x_i\ne x_j\text{ for }i\ne j\bigr\}
\]
be its unordered configuration space of $n$ particles, and set
$B_0\Gamma=\{\varnothing\}$.  These spaces are aspherical
\cite{Abr00}, so their cohomology rings are also those of the
graph braid groups $\pi_1(B_n\Gamma)$.  The cup product records
how one-dimensional motions interact.  A first question is
whether these motions account for the entire cohomology ring.

Throughout, $R$ denotes a nonzero commutative ring with identity,
and $\F$ denotes a field.  Unless a subdivision is explicitly
introduced, we suppress vertices of valency two in the full graph.
The circle is represented by one vertex and one loop.  These
choices preserve the graph and its configuration spaces up to
homeomorphism.

\subsection{Degree-one cup generation}
\label{subsec:cup-generation-question}

We say that $H^*(B_n\Gamma;R)$ is \emph{generated in degree one}
if it is generated as an $R$-algebra by its unit and
$H^1(B_n\Gamma;R)$.  Thus, in each positive degree $d$, every
class must be an $R$-linear combination of products of $d$
degree-one classes.  All factors lie in the cohomology of the
same configuration space $B_n\Gamma$.

\begin{question}[Degree-one cup generation]
For which finite connected graphs $\Gamma$, particle numbers $n\geq1$,
and nonzero commutative coefficient rings $R$ is
$H^*(B_n\Gamma;R)$ generated in degree one?
\end{question}

Discrete Morse theory gives explicit models for graph braid
groups and their cup rings \cite{FS05,FS08}.  For trees,
Gonz\'alez--Hoekstra-Mendoza describe cup products in terms of
interactions among essential vertices \cite{GHM22}.  For general
graphs, the reduced Swiatkowski complex and edge stabilization
provide a complementary framework for homology
\cite{ADCK19,ADCK20}.  An--Kim construct explicit homology bases
for bunches of grapes using half-edge configurations \cite{AK}.
These results supply chain models and cycles, but a description
of homology by products of cycles does not by itself establish
generation of the cohomology ring.  One must also control the
evaluations of cup products on those cycles.

We answer the question for every $n$ and $R$ by combining integral
cup evaluations with a decomposition of the graph into pieces
joined in a tree.  The answer can be expressed either by forbidden
topological subgraphs or by an explicit list of allowed pieces.
The classification concerns generation; it does not determine all
relations among the generators.  Exterior face presentations and
cohomological reconstruction are studied separately in \cite{AnEFA,AnRig}.

\subsection{Graph decompositions and obstruction graphs}

A vertex is \emph{essential} if its valency in the full graph is
at least three.  If $\Gamma$ has no essential vertex, it is an
interval or a circle, and degree-one generation holds for every
particle number.  For the remaining graphs, we use the bridge
decomposition of Subsection~\ref{subsec:bridge-gluing}.
A \emph{cut-edge} is an edge whose interior deletion disconnects
the graph.  We call it a \emph{bridge} when both sides contain
an essential vertex of the original graph.  In our reduced model,
these are precisely the cut-edges that are not pendant edges.

Cut each bridge at an interior point and retain both resulting
pendant ends.  Original pendant edges remain intact.  The pieces
are \emph{bridgeless} in this convention, although they may have
pendant edges, and each contains an essential vertex.  The graph
is recovered by identifying the paired new leaves and suppressing
the resulting bivalent joining vertices.  The incidence graph of
the pieces is a tree; see Figure~\ref{fig:bridge-decomposition}.
This construction differs from deleting all cut-edges, an auxiliary
operation used in the three-particle graph classification.

The following graph classes describe the allowed pieces.
A \emph{feedback point} lies on every cycle; equivalently,
deleting it leaves a forest.  This convention includes circles
and trees, including an isolated vertex.  A \emph{generalized sun}
is a cycle with pendant edges attached at its vertices.
A \emph{bunch of grapes} is obtained from a tree $\sfT$, its
\emph{stem}, by attaching $\ell^v\geq0$ loops at each vertex $v$;
we write $\Gamma=(\sfT,\ell)$.  It is \emph{elementary} if it has
exactly one essential vertex.  A star with at least three arms
is elementary.  The interval and circle also belong to the grape class,
but are kept separate from the bridge decomposition.

For a finite connected graph model, let $c(\Gamma)$ be the greatest
number of edges in a simple cycle, with value zero for trees.
Loops and pairs of parallel edges count as cycles of length one
and two, respectively.  Following An--Kim \cite{AK},
define the \emph{topological circumference} by
\[
 c_{\mathrm{top}}(\Gamma)
   =\min_{\Gamma'\cong_{\mathrm{homeo}}\Gamma}c(\Gamma').
\]
It is computed by suppressing bivalent subdivisions, with a circle
represented by one loop.  Thus $c_{\mathrm{top}}(\Gamma)=0$
precisely for trees, and $c_{\mathrm{top}}(\Gamma)\leq1$ precisely
for bunches of grapes.

A connected graph is a \emph{cactus} if any two distinct simple
cycles meet in at most one point.  Bunches of grapes are cacti;
a cycle in a general cactus may contain several essential vertices.
Let $S_0$ be a circle with a pendant interval attached at each of
two distinct points.  The absence of a topological copy of $S_0$
characterizes bunches of grapes; Section~\ref{sec:five-or-more}
establishes its role as the obstruction for five or more particles.
For four particles, let $\Theta_3$ be the multigraph with two
vertices joined by three parallel edges, and put
$\mathsf{N}_1=\Theta_3$.  Let $\mathsf{N}_2$ be a circle with a
pendant interval at one point and a second circle attached at a
distinct point (Figure~\ref{fig:cactus-n2}).  These are the first
two nuclei of \cite[Figure~1]{KLP16}.  For three particles, write
$\mathscr O_3=\{\mathsf{O}_1,\ldots,\mathsf{O}_7\}$ for the seven
graphs defined and drawn in
Figure~\ref{fig:seven-three-particle-obstructions}.
Throughout, containing an obstruction means containing a subgraph
homeomorphic to it, equivalently a subdivision of it; arbitrary
edge contractions are not part of this containment relation.

\subsection{Main results}

The main theorem gives the obstruction description.  Table~\ref{tab:cup-generation-classification}
also gives its equivalent description in terms of bridge pieces.

\begin{theorem}[Classification of degree-one generation]
\label{main:cup-generation-classification}
Let $\Gamma$ be a finite connected graph with at least one edge,
and let $R$ be a nonzero commutative ring with identity.
\begin{enumerate}
\item For $n=1,2$, the ring $H^*(B_n\Gamma;R)$ is generated
      in degree one for every $\Gamma$.
\item For $n=3$, it is generated in degree one if and only if
      $\Gamma$ contains no member of $\mathscr O_3$ as a topological
      subgraph.  Equivalently, every connected component obtained by
      deleting all cut-edges has a feedback point or is homeomorphic
      to $\mathsf K_4$.
\item For $n=4$, it is generated in degree one if and only if
      $\Gamma$ contains neither $\mathsf{N}_1$ nor $\mathsf{N}_2$ as a topological subgraph.
\item For each fixed $n\geq5$, it is generated in degree one
      if and only if $\Gamma$ contains no topological copy of $S_0$.
\end{enumerate}
In the last case this is equivalent to $\Gamma$ being a bunch of
grapes.  In every negative case, generation already fails in
degree two.  All four statements are independent of $R$, and the
bound $5$ in (4) is optimal.
\end{theorem}

For graphs with an essential vertex, the last column of
Table~\ref{tab:cup-generation-classification} lists precisely the
allowed pieces of the bridge decomposition.  Both original
pendant edges and the pendant ends created by cutting are retained.
In particular, a piece based on $\mathsf K_4$ may have pendant
edges at arbitrary points of a subdivision.  The interval and
circle are the separate cases described above.

\begin{table}[htbp]
\centering
\begin{tabular}{@{}l p{.28\textwidth} p{.48\textwidth}@{}}
\toprule
Particle number & Complete topological obstructions & Allowed pieces \\
\midrule
$0,1,2$ & $\varnothing$ & Any bridgeless graph \\
\addlinespace
$3$ & $\mathscr O_3=\{\mathsf{O}_1,\ldots,\mathsf{O}_7\}$ &
A graph with a feedback point; or a subdivision of $\mathsf K_4$,
possibly with pendant edges \\
\addlinespace
$4$ & $\{\mathsf{N}_1,\mathsf{N}_2\}$ &
A generalized sun or an elementary bunch of grapes \\
\addlinespace
$n\geq5$ & $\{S_0\}$ & An elementary bunch of grapes \\
\bottomrule
\end{tabular}
\caption{Degree-one cup generation over every nonzero commutative
ring $R$ with identity.  Obstructions are topological subgraphs.
The pieces retain both original pendant edges and the pendant
edges created by cutting bridges; each piece has an essential vertex.}
\label{tab:cup-generation-classification}
\end{table}

Theorems~\ref{thm:two-particle-generation},
\ref{thm:three-particle-classification},
\ref{thm:four-particle-classification}, and
\ref{thm:cup-generation-classification} prove (1)--(4), respectively.
The case $n=0$ is immediate from $H^*(B_0\Gamma;R)=R$.
The lists of allowed pieces become more restrictive as the
particle number increases, and stabilize at five particles.
This gives the following consequence.

\begin{corollary}[Generation at every particle number]
\label{cor:all-particle-cup-generation}
Let $\Gamma$ be a finite connected graph with at least one edge,
and let $R$ be a nonzero commutative ring with identity.
Then $H^*(B_n\Gamma;R)$ is generated in degree one for every
$n\geq1$ if and only if $\Gamma$ is a bunch of grapes.
It suffices to check degree-one generation at $n=5$.
\end{corollary}
\begin{proof}
By Theorem~\ref{main:cup-generation-classification}(4),
degree-one generation at $n=5$ forces $\Gamma$ to be a bunch
of grapes.  Conversely, Theorem~\ref{thm:cup-generation} gives
degree-one generation for bunches of grapes at every $n\geq1$.
\end{proof}

The threshold is sharp: $S_0$ is not a bunch of grapes, but
$H^*(B_4S_0;R)$ is generated in degree one
(see Section~\ref{sec:four-particle} and
\cite[Example~2.3]{KKP12}).  Every graph has degree-one generation
at two particles, whereas every nonplanar graph fails it at three
particles (Corollary~\ref{cor:nonplanar-three-particle-generation}).
The obstruction description also gives the following consequence.

\begin{corollary}[Coefficients and topological subgraphs]
\label{cor:cup-generation-monotonicity}
Fix $n\geq1$.  Whether $H^*(B_n\Gamma;R)$ is generated in degree
one is independent of the nonzero commutative coefficient ring $R$.
If it is generated in degree one and $H\subseteq\Gamma$ is a
connected topological subgraph with at least one edge, then
$H^*(B_nH;R)$ is also generated in degree one.
\end{corollary}
\begin{proof}
By Theorem~\ref{main:cup-generation-classification}, for each $n$
the classification is exclusion of a fixed finite family of
topological subgraphs, independent of $R$.  Excluding that family
passes to topological subgraphs.
\end{proof}

Thus failure of degree-one generation is upward closed under
topological subgraph containment.  This conclusion follows from
the classification, rather than from
a general cohomological retraction for graph inclusions.

\begin{example}[Failure of minor-closedness at three particles]
\label{ex:cup-generation-minor}
Choose an interior point $v$ of one arm of $\Theta_3$ and join
$v$ by a bridge to a disjoint circle.  The components after deleting
all cut-edges are $\Theta_3$ and a circle, both with feedback points.
Hence the three-particle cup ring is generated in degree one by
Theorem~\ref{thm:three-particle-classification}.  Contracting the
bridge attaches the circle directly at $v$, giving $\mathsf{O}_2$
(Figure~\ref{fig:seven-three-particle-obstructions}), whose
three-particle ring is not generated in degree one.  Thus the
positive class is not minor closed, although it is closed under
connected topological subgraphs.
\end{example}

\subsection{Methods and organization}

The bridge decomposition separates the graph-theoretic
classification from the cup calculations on its pieces.
Lemma~\ref{lem:bridge-cup-generation} reassembles degree-one
generation across a cut-edge under an integral homological
freeness hypothesis.  We verify this hypothesis for the pieces
used in the positive arguments.  Keeping the pendant ends is
essential to this construction: they record the attachment
points and provide edge stabilizations for distributing particles.

For three particles, Lov\'asz's classification of multigraphs
with no two vertex-disjoint cycles, in the form of
\cite[Theorem~3.1]{KKY17}, leads to the feedback-point and
tetrahedral pieces.  Exploding a feedback point gives a primitive
homology injection whose dual is realized by cups of graph-trace
classes and stabilized-star duals.  A separate calculation handles
$\mathsf K_4$, and pendant attachment allows arbitrary attachment
points.  For four particles, the positive calculation uses
star--star tori on generalized suns.  For bunches of grapes,
bridge gluing already proves generation at every particle number,
since each elementary piece has cohomology concentrated in degrees
zero and one.  We then use the half-edge configuration basis of
\cite{AK} to obtain explicit cup-monomial bases: straightening the
torus coordinate circles and recovering the original configurations
give a triangular integral evaluation matrix with unit diagonal.

The negative arguments use integral degree-two cycles---two-star
tori or differences of stabilized tori---on which every product
of degree-one classes evaluates to zero.  Integral detecting
cocycles evaluate to one on these cycles.  Thus the obstruction
survives over every nonzero $R$, without a flatness assumption.
For five or more particles, these detectors refine the rigid-torus
argument of \cite[Lemma~3.15]{ADCK20}.  We distinguish graphs
containing $\Theta_3$, where failure holds for every $n\geq4$,
from theta-free graphs, which are cacti.  Together the two cases
give the single obstruction $S_0$ at every $n\geq5$.

Section~\ref{sec:general-tools} develops the chain model,
stabilization, cup evaluations, bridge decomposition and gluing,
and integral detectors, and treats one and two particles.
Sections~\ref{sec:three-particle} and~\ref{sec:four-particle}
prove the classifications for three and four particles.
Section~\ref{sec:cup-generation} first proves generation for bunches
of grapes by bridge gluing, then constructs explicit cup-monomial
bases from half-edge configurations.
Section~\ref{sec:five-or-more} completes the classification for
five or more particles.

\medskip\noindent\textbf{Acknowledgement.}\enspace
This work was supported by Samsung Science and Technology Foundation under Project Number SSTF-BA2202-03.

\section{General tools and small particle numbers}
\label{sec:general-tools}
\label{sec:generation-obstructions}

Throughout this section, $\Gamma$ is an arbitrary finite connected
graph with at least one edge; no planarity or cactus hypothesis
is imposed.  A vertex is \emph{essential} if its valency in the
full graph is at least three, and $V^{\mathrm{ess}}(\Gamma)$ denotes
the set of these vertices.  We use the reduced graph models
specified in the Introduction, introducing subdivisions when needed.
The coefficient ring $R$ is commutative with identity and nonzero.

\subsection{The Swiatkowski complex}
\label{subsec:swiatkowski}
Let $E=E(\Gamma)$ and let $H^v$ be the incident half-edges
at $v$; a loop contributes two elements to $H^v$.
For coefficients $R$, write $R[E]$ for the edge polynomial ring and put
\[
 S(v)=R\langle\varnothing,v,h^v:h^v\in H^v\rangle,\qquad
 S(\Gamma;R)=R[E]\otimes_{R}\bigotimes_{v\in V(\Gamma)}S(v).
\]
This is the Swiatkowski complex in the presentation of
\cite[Construction~4.3]{ADCK19} and
\cite[Definition~2.7]{ADCK20}.  Its two gradings are
homological degree and particle weight:
\[
 \deg(\varnothing)=(0,0),\qquad
 \deg(v)=\deg(e)=(0,1),\qquad \deg(h^v)=(1,1).
\]
If $e(h^v)$ is the edge containing $h^v$, the differential is
\[
 \partial h^v=e(h^v)\varnothing-v,\qquad
 \partial\varnothing=\partial v=\partial e=0,
\]
extended $R[E]$-linearly with the tensor-product signs.
Write $S(\Gamma;R)_n$ for its particle-weight-$n$ part.
The comparison theorem identifies
\begin{equation}
 H_i(S(\Gamma;R)_n)\cong H_i(B_n\Gamma;R)
 \label{eq:swiatkowski-comparison}
\end{equation}
naturally, with the edge action described below
\cite[Theorem~4.5]{ADCK19} and \cite[Theorem~2.10]{ADCK20}.
The full complex retains all particle weights:
\begin{equation}\label{eq:particle-weight-decomposition}
 \begin{aligned}
 S(\Gamma;R)&=\bigoplus_{n\geq0}S(\Gamma;R)_n,\\
 H_d(S(\Gamma;R))&\cong\bigoplus_{n\geq0}H_d(B_n\Gamma;R).
 \end{aligned}
\end{equation}
This particle-weight grading lets edge stabilization act between
successive weights, while cup products remain within each $B_n\Gamma$.
The model is a differential bigraded $R[E]$-module;
a cup product on cohomology is not supplied by simply
multiplying its local generators.  Neither its definition
nor the comparison theorem requires a planar embedding.

\subsubsection{Reduction and edge stabilization}
Choose a distinguished half-edge $h_0^v$ at each vertex.
The reduced local factor is spanned by $\varnothing$ and
the differences $h^v-h_0^v$, with
\[
 \partial(h^v-h_0^v)=e(h^v)-e(h_0^v).
\]
The tensor product of these factors with $R[E]$ is denoted
$\widetilde S(\Gamma;R)$.  Its inclusion into the full
complex is a quasi-isomorphism
\cite[Definition~4.7 and Proposition~4.9]{ADCK19};
see also \cite[Definition~2.11]{ADCK20}.
The reduction hypothesis is satisfied here because a
connected graph with an edge has no isolated vertices.
Thus either model computes \eqref{eq:swiatkowski-comparison}.

For an edge $e$, choose a parametrization of its interior by $(0,1)$.
If the particles in the interior of $e$ have coordinates
$0<x_1<\cdots<x_j<1$, set $x_0=0$ and $x_{j+1}=1$.
Replace these $j$ particles by the $j+1$ particles at
$(x_i+x_{i+1})/2$, for $0\leq i\leq j$, and leave the remaining
particles unchanged.  This defines the \emph{edge-stabilization map}
$e:B_n\Gamma\to B_{n+1}\Gamma$; its homotopy class is independent
of the parametrization \cite[Definition~2.4 and Remark~2.5]{ADCK20}.
On homology these maps give the commuting edge actions
\[
 e_*:H_i(B_n\Gamma)\longrightarrow
 H_i(B_{n+1}\Gamma).
\]
The comparison \eqref{eq:swiatkowski-comparison}
identifies this action with multiplication by $e$ in
the chain model \cite[Theorem~2.10]{ADCK20}.
Consequently, a monomial $p\in R[E]$ of degree $a$
stabilizes a cycle by $a$ particles.  Stabilization changes
particle weight and preserves homological degree;
ordinary cup multiplication stays in a fixed weight.

\subsection{Loop classes, star classes, and cup evaluations}

An oriented embedded circle $C\subseteq\Gamma$ determines a
\emph{loop class} in $H_1(B_1\Gamma;\mathbb Z)=H_1(\Gamma;\mathbb Z)$.
The circle may pass through several essential vertices.
For three distinct half-edge germs $h_0,h_1,h_2$ at a vertex,
write $e_i=e(h_i)$.  The chain
\[
 \alpha=(e_1-e_2)h_0+(e_2-e_0)h_1+(e_0-e_1)h_2
\]
is a weight-two cycle.  It represents the \emph{star class}
obtained by exchanging two particles in a small three-armed
neighborhood of that vertex.  These constructions and their
relations are described in \cite[Section~5.1]{ADCK19}.
No planar order or choice of a stem is required.

Disjoint embedded subgraphs $\Gamma_1,\ldots,\Gamma_d\subseteq\Gamma$
give a union map
\[
 B_{n_1}\Gamma_1\times\cdots\times B_{n_d}\Gamma_d
       \longrightarrow B_{n_1+\cdots+n_d}\Gamma.
\]
The resulting homology operation is called the \emph{external product}.
External products of loop and star circles, followed by edge
stabilizations, give torus maps into a fixed configuration space.
Their cup evaluations use only the homology classes of their
coordinate circles.

\begin{lemma}[Cup evaluation on a torus]
\label{lem:torus-cup-evaluation}
Let $f:(S^1)^d\to X$ be a continuous map, and orient the torus
by its ordered circle factors.  Put $z=f_*[(S^1)^d]$ and
$z_j=f_*[S^1_j]$, where the other coordinates are held fixed.
For every commutative ring $R$ and $\eta_1,\ldots,\eta_d\in H^1(X;R)$,
\begin{equation}\label{eq:torus-determinant}
 \langle\eta_1\smile\cdots\smile\eta_d,z\rangle
       =\det\bigl(\langle\eta_i,z_j\rangle\bigr)_{i,j=1}^d.
\end{equation}
\end{lemma}
\begin{proof}
If $t_j$ is the degree-one class dual to the $j$th coordinate
circle, then $f^*\eta_i=\sum_j\langle\eta_i,z_j\rangle t_j$.
The coefficient of $t_1\smile\cdots\smile t_d$ in the product
of these expressions is the displayed determinant.  Naturality
of cup products gives the formula.
\end{proof}

This statement requires neither an embedding of the torus nor
any freeness hypothesis on the homology of $X$.  We apply it with
$X=B_n\Gamma$, for arbitrary graphs and coefficient rings.

The torus formula reads cup evaluations from coordinate circles.
In Lemma~\ref{lem:three-particle-feedback-positive}, we instead
work with general two-cycles through a primitive homology injection,
so we need a formula directly on chains.
Fix an order on the vertices.  On the full integral complex,
define a diagonal by
\begin{equation}\label{eq:swiatkowski-cubical-diagonal}
 \begin{aligned}
 \Delta(\varnothing)&=\varnothing\otimes\varnothing,
 &\Delta(v)&=v\otimes v,\\
 \Delta(h)&=h\otimes e(h)+v(h)\otimes h,
 &\Delta(e)&=e\otimes e.
 \end{aligned}
\end{equation}
For a cell $m\prod_v s_v$, where $m$ is an edge monomial,
extend this by
$\Delta(m\prod_v s_v)=(m\otimes m)\prod_v\Delta(s_v)$,
using the tensor-product signs in the chosen vertex order,
and then extend linearly.  Each tensor factor has the original
particle weight: in weight $n$ this is a chain map
$S(\Gamma;\mathbb Z)_n\to
 S(\Gamma;\mathbb Z)_n\otimes S(\Gamma;\mathbb Z)_n$.
Thus it is a fixed-weight diagonal, not a particle-splitting coproduct.

\begin{lemma}[Degree-one cup evaluations in the chain model]
\label{lem:swiatkowski-cup-diagonal}
Let $\Gamma$ be a finite connected graph with at least one edge.
Under \eqref{eq:swiatkowski-comparison}, integral degree-one
cocycles $\xi,\eta$ and an integral two-cycle $z$ satisfy
\[
 \langle[\xi]\smile[\eta],[z]\rangle
   =\langle\xi\otimes\eta,\Delta z\rangle.
\]
Reduced cycles are included in the full complex before applying
\eqref{eq:swiatkowski-cubical-diagonal}.
\end{lemma}
\begin{proof}
If every vertex has valency at least three, the full complex
is the cellular chain complex of Swiatkowski's cubical
deformation retract \cite[Remark~4.6]{ADCK19}.
The endpoints of the oriented half-edge cell $h$ are $v(h)$
and $e(h)$, so \eqref{eq:swiatkowski-cubical-diagonal}
is its Serre diagonal and computes the ordinary cup pairing.

For a general $\Gamma$, attach a small loop at each vertex
of valency one or two, obtaining $\Gamma^+$ with every vertex
at least trivalent.  At each modified vertex $x$, choose an
old incident half-edge $h_x$.  The chain inclusion
$i:S(\Gamma;\mathbb Z)\to S(\Gamma^+;\mathbb Z)$ has a
weight-preserving integral chain retraction $r$: fix the old
generators, send the new loop edge at $x$ to $e(h_x)$,
and send both new half-edges to $h_x$.
This commutes with the differential since
$\partial h_x=e(h_x)-x$, and $ri=\mathrm{id}$.
Consequently $\xi\circ r$ and $\eta\circ r$ are cocycle
extensions of $\xi$ and $\eta$.
The comparison theorem is natural for the actual graph
inclusion \cite[Theorem~4.5]{ADCK19}.
In degree one, the universal coefficient identification
$H^1\cong\operatorname{Hom}(H_1,\mathbb Z)$ therefore
identifies the restricted classes of these extensions with
$[\xi]$ and $[\eta]$.
Apply the cubical cup formula in $\Gamma^+$ and restrict
along $B_n\Gamma\to B_n\Gamma^+$.
Since $\Delta i=(i\otimes i)\Delta$, evaluation on $iz$
gives the stated formula.  The ring map used here is
restriction along this inclusion; the chain retraction is
used only to extend the cocycles.
\end{proof}

\subsection{One and two particles}
\label{subsec:small-particle-generation}

For $n=0$ the ring is $R$.  For $n=1$, the space is $\Gamma$
itself and has no cohomology above degree one.  The next theorem
handles two particles without a planarity assumption.

\begin{theorem}[Two-particle cup generation]
\label{thm:two-particle-generation}
Let $\Gamma$ be a finite connected graph with at least one edge,
and let $R$ be a commutative ring with unit.  Then
\[
 \smile:H^1(B_2\Gamma;R)\otimes_R H^1(B_2\Gamma;R)
       \longrightarrow H^2(B_2\Gamma;R)
\]
is surjective.  Since $H^d(B_2\Gamma;R)=0$ for $d>2$,
the ring $H^*(B_2\Gamma;R)$ is generated by its unit and its
degree-one classes.
\end{theorem}
\begin{proof}
Subdivide $\Gamma$ sufficiently and let
\[
 D=D_2\Gamma\subseteq\Gamma\times\Gamma,\qquad
 U=D/\Sigma_2.
\]
Here $D$ is the ordered discrete configuration complex, whose
cells are products of graph cells with disjoint closures.
The inclusions in the continuous configuration spaces are
homotopy equivalences, in particular $U\simeq B_2\Gamma$
\cite{Abr00}; see also \cite[Theorem~3.1]{FS05}.
Both $D$ and $U$ have dimension at most two, and the quotient
map $p:D\to U$ is a double covering, whether or not $D$ is
connected.  In this proof all cohomology has coefficients in $R$.

First, restriction induces a surjection
\[
 H^2(\Gamma\times\Gamma)\twoheadrightarrow H^2(D).
\]
Indeed, $D$ is a cellular subcomplex, so every cellular
$2$-cochain on $D$ extends to $\Gamma\times\Gamma$.
The extension is a cocycle because the latter has no
$3$-cells.  By the Kunneth formula for a product of graphs,
$H^2(\Gamma\times\Gamma)$ is generated by products of the
degree-one classes from its two factors.  Thus $H^2(D)$ is
spanned over $R$ by
\[
 a_1\smile b_2,\qquad
 a_i=\operatorname{pr}_i^*a,\quad
 b_i=\operatorname{pr}_i^*b,\qquad a,b\in H^1(\Gamma),
\]
where $\operatorname{pr}_i:D\to\Gamma$ is the $i$th projection.

Second, the cohomological transfer of $p$ is surjective in
degree two:
\[
 \operatorname{tr}:H^2(D)\twoheadrightarrow H^2(U).
\]
To see this directly, orient each cell of $U$ and orient its
two lifts by the covering map.  On cellular cochains the
transfer adds the values on these two lifts
\cite[Section~3.G]{Hat02}.  A prescribed value on each
$2$-cell of $U$ is obtained by assigning it to one lift and
assigning zero to the other.  Every resulting $2$-cochain on
$D$ is a cocycle, since $C^3(D;R)=0$.  Hence the induced
transfer on $H^2$ is surjective over $R$, including in
characteristic two.

For $a\in H^1(\Gamma)$, put
\[
 s(a)=\operatorname{tr}(a_1)\in H^1(U).
\]
If $\tau$ exchanges the two coordinates of $D$, the norm
identity gives
\[
 p^*s(b)=b_1+\tau^*b_1=b_1+b_2.
\]
The transfer projection formula follows directly from the
sum over lifts: in the singular cochain formula for a cup
product, a pulled-back factor has the same value on every
lift of the relevant face and can be taken outside the sum.
Thus $\operatorname{tr}(x\smile p^*y)=\operatorname{tr}(x)\smile y$,
which yields
\begin{align*}
 s(a)\smile s(b)
 &=\operatorname{tr}\bigl(a_1\smile p^*s(b)\bigr)\\
 &=\operatorname{tr}\bigl(a_1\smile b_1+a_1\smile b_2\bigr)\\
 &=\operatorname{tr}(a_1\smile b_2),
\end{align*}
because $a_1\smile b_1=\operatorname{pr}_1^*(a\smile b)=0$
by $H^2(\Gamma;R)=0$.  The last expressions span $H^2(U)$
by the two surjections above, proving the assertion.
\end{proof}

No division by two is used.  In particular, the conclusion holds
for nonplanar graphs and in characteristic two.  It concerns
generation only: degree-one squares need not vanish, so it does
not assert an exterior-face presentation.

\subsection{Bridge decomposition and gluing}
\label{subsec:bridge-gluing}

\subsubsection{Bridge decomposition}
We use the reduced graph model fixed in the Introduction, before
introducing any auxiliary subdivisions.  If there is no essential
vertex, the connected graph is an interval or a circle; these cases
require no decomposition.  Assume henceforth in this construction
that $V^{\mathrm{ess}}(\Gamma)\ne\varnothing$.

A \emph{cut-edge} is an edge whose interior deletion disconnects
the graph, and a \emph{pendant edge} is an edge incident to a leaf.
We call a cut-edge a \emph{bridge} if both sides contain an essential
vertex of the original graph $\Gamma$.  In the reduced model these
are exactly the cut-edges that are not pendant: both endpoints of
a bridge are essential.  We use \emph{bridgeless} to mean that
there is no bridge in this sense; pendant edges are allowed.
When all separating edges are meant, including pendant edges,
we use the term \emph{cut-edge}.

Cut every bridge at one interior point, replacing that point by
two distinct leaves and retaining the two resulting pendant edges.
The original pendant edges are left intact.  The resulting connected
graphs $\Gamma_1,\ldots,\Gamma_s$, together with the pairing of the
new leaves, form the \emph{bridge decomposition} of $\Gamma$.
No original vertex is suppressed during this operation.

Cutting leaves the valency of every original vertex unchanged.
Every piece contains an essential vertex: if a cut was made,
each piece contains a pendant edge whose original endpoint was
essential; otherwise the piece is $\Gamma$ itself.
Every original edge that was not a cut-edge still lies on a cycle,
and every remaining cut-edge is pendant.  Thus each piece is
bridgeless.  More precisely, each consists of a connected graph
without cut-edges, possibly a single vertex, with pendant edges
attached.  Deleting all cut-edges instead is the auxiliary operation
used in Section~\ref{sec:three-particle}; it does not retain these
pendant edges.

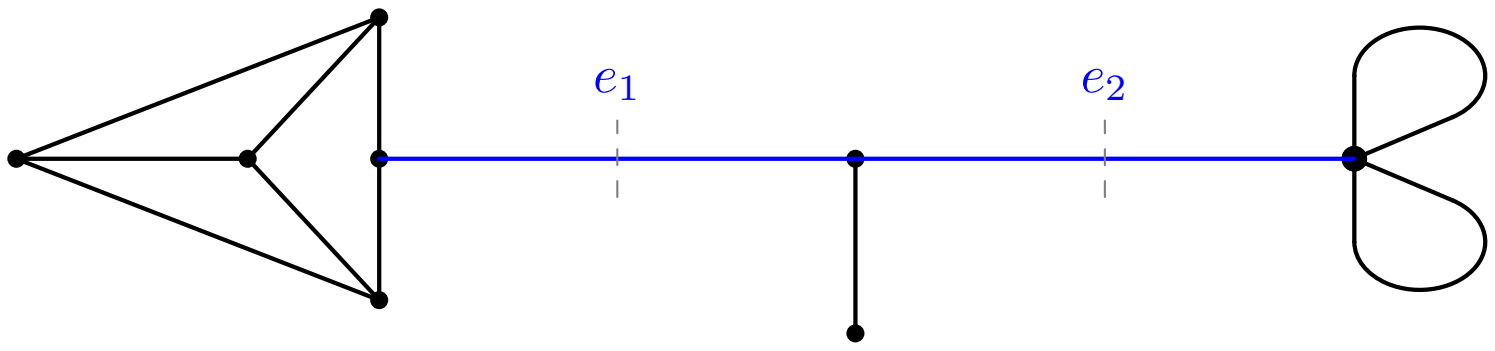
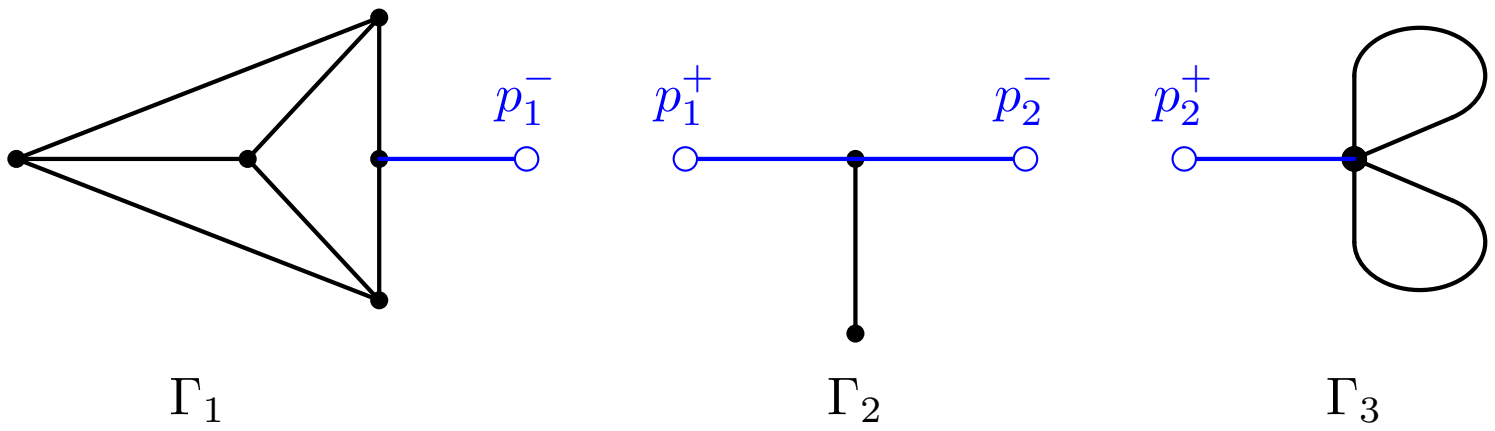
\begin{figure}[htbp]
\centering
\newcommand{\bridgepieceskeleton}{%
 \coordinate (A) at (0,0);
 \coordinate (B) at (1.6,-.85);
 \coordinate (C) at (1.6,.85);
 \coordinate (D) at (1.02,0);
 \coordinate (P) at (1.6,0);
 \coordinate (S) at (3.7,0);
 \coordinate (R) at (5.9,0);
 \draw[thick] (A)--(B)--(P)--(C)--cycle;
 \draw[thick] (A)--(D) (B)--(D)--(C);
 \draw[thick] (S)--(3.7,-1.05);
 \foreach \v in {A,B,C,D,P,S,R}{\fill (\v) circle(1.7pt);}
 \fill (3.7,-1.05) circle(1.7pt);
 \grape[60]{R}\grape[-60]{R}
}
\begin{subfigure}{.96\textwidth}
\centering
\begin{tikzpicture}[x=1.5cm,y=1.1cm,line cap=round,line join=round,
 every node/.style={font=\small}]
 \bridgepieceskeleton
 \draw[thick,blue] (P)--(S)--(R);
 \draw[gray,dashed] (2.65,-.23)--(2.65,.23);
 \draw[gray,dashed] (4.8,-.23)--(4.8,.23);
 \node[blue,above] at (2.65,.23) {$e_1$};
 \node[blue,above] at (4.8,.23) {$e_2$};
\end{tikzpicture}
\caption{The graph $\Gamma$ and its two bridges.}
\end{subfigure}

\medskip
\begin{subfigure}{.96\textwidth}
\centering
\begin{tikzpicture}[x=1.5cm,y=1.1cm,line cap=round,line join=round,
 every node/.style={font=\small}]
 \bridgepieceskeleton
 \draw[thick,blue] (P)--(2.25,0) (2.95,0)--(S)--(4.45,0)
                      (5.15,0)--(R);
 \foreach \x in {2.25,2.95,4.45,5.15}
   {\draw[blue,fill=white] (\x,0) circle(2.2pt);}
 \node[blue,above] at (2.25,.08) {$p_1^-$};
 \node[blue,above] at (2.95,.08) {$p_1^+$};
 \node[blue,above] at (4.45,.08) {$p_2^-$};
 \node[blue,above] at (5.15,.08) {$p_2^+$};
 \node at (.8,-1.45) {$\Gamma_1$};
 \node at (3.7,-1.45) {$\Gamma_2$};
 \node at (5.9,-1.45) {$\Gamma_3$};
\end{tikzpicture}
\caption{The pieces, with the cut leaves paired by their indices.}
\end{subfigure}
\caption{Bridge decomposition and gluing.  The blue bridges are
cut at the dashed marks.  Each pair $p_i^-,p_i^+$ records the two
leaves created by the same cut.  The original black pendant edge
at the middle vertex remains intact.  The left piece is a
subdivision of $\mathsf K_4$ with a pendant edge at its attachment
vertex; the other pieces are elementary bunches of grapes.}
\label{fig:bridge-decomposition}
\end{figure}

The graph with one vertex for each piece and one edge for each
paired set of cut leaves is a tree.  To reconstruct $\Gamma$,
identify each pair of cut leaves and suppress the resulting
bivalent joining vertex.  Original leaves are not paired.
Figure~\ref{fig:bridge-decomposition} illustrates the construction.
In particular, a piece based on $\mathsf K_4$ may require a
subdivision vertex at an attachment point and a pendant edge
ending in the leaf used for gluing.

For a bunch of grapes, these pieces are precisely its elementary
local graphs, described in Section~\ref{sec:cup-generation}.
The same decomposition applies to the generalized suns and
tetrahedral pieces in Table~\ref{tab:cup-generation-classification}.
The interval and circle, which have no essential vertices, remain
separate cases throughout.

\subsubsection{Cup generation under gluing}
The positive directions at three and four particles use the following
gluing lemma.  We state it for any cut-edge, so that it also applies
to pendant edges.  All tensor products of chain complexes in this
subsubsection are over $\mathbb Z$ unless indicated otherwise.
We use the integral reduced Swiatkowski complex
$\widetilde S(\Gamma;\mathbb Z)$.

Fix an edge $e$ of a connected graph and replace the other edge
variables by $x_f=f-e$.  Every differential is a difference of
edge variables, so it is independent of $e$.  Thus
\begin{equation}\label{eq:edge-polynomial-splitting}
 \widetilde S(\Gamma;\mathbb Z)
 \cong\mathbb Z[e]\otimes\overline S_e(\Gamma).
\end{equation}
The variable $e$ and every $x_f$ have particle weight one.
In particular, edge stabilization is a split injection on integral
homology, and $H_*(\overline S_e(\Gamma))$ records its homogeneous
primitive summands.  Here ``primitive'' refers only to this
polynomial-module decomposition.

\begin{lemma}[Cup generation across a cut-edge]
\label{lem:bridge-cup-generation}
Cut an interior point of a cut-edge of $\Gamma$, retaining its two
ends as pendant intervals in the connected pieces $\Gamma_1,\Gamma_2$.
Fix $n\geq1$, and assume that $H_*(B_n\Gamma_i;\mathbb Z)$ is free
abelian for $i=1,2$.  Then $H_*(B_n\Gamma;\mathbb Z)$ is free
abelian, and, for every $R$,
\[
 \begin{gathered}
 H^*(B_n\Gamma;R)\text{ is generated in degree one}
 \\
 \Longleftrightarrow\quad
 H^*(B_n\Gamma_i;R)\text{ is generated in degree one for }i=1,2.
 \end{gathered}
\]
\end{lemma}
\begin{proof}
Write $e$ for both new pendant-edge variables.  The vertex factors
and edge variables give the chain decomposition
\[
 \widetilde S(\Gamma;\mathbb Z)
 \cong\widetilde S(\Gamma_1;\mathbb Z)
       \otimes_{\mathbb Z[e]}\widetilde S(\Gamma_2;\mathbb Z)
 \cong\mathbb Z[e]\otimes\overline S_e(\Gamma_1)
                         \otimes\overline S_e(\Gamma_2).
\]
This is the cut-edge external-product decomposition; compare
\cite[Proposition~5.22]{ADCK19}.
By \eqref{eq:edge-polynomial-splitting}, the freeness hypothesis
also gives freeness in every particle weight at most $n$.
Integral Kunneth therefore has no Tor terms in these weights.
Choose homogeneous primitive homology bases $\{a_i\}$ and
$\{b_j\}$ of weights $p_i,q_j$, including the empty configuration
as the unique degree-zero primitive on each side.  An integral
homology basis in weight $n$ is
\begin{equation}\label{eq:bridge-homology-basis}
 z_{ij}=e^{n-p_i-q_j}(a_i\times b_j),\qquad p_i+q_j\leq n.
\end{equation}
In degree one this gives
$H_1(B_n\Gamma;\mathbb Z)\cong
H_1(B_n\Gamma_1;\mathbb Z)\oplus H_1(B_n\Gamma_2;\mathbb Z)$.
Lift a degree-one cohomology class from either side by making it
zero on the other summand.

Suppose both side rings are generated in degree one.  Let
$\alpha_i$ be dual to $e^{n-p_i}a_i$ on the first side, and
express it as a homogeneous polynomial in degree-one classes.
Lift that polynomial to a cup polynomial $\widehat\alpha_i$
on $B_n\Gamma$.  Define $\widehat\beta_j$ similarly.
To evaluate on $z_{i'j'}$, shrink the two pieces to disjoint
subgraphs and use the product inclusion with $p_{i'}$ particles
on the first side, $q_{j'}$ on the second, and the remaining
particles parked on the intervening cut-edge segment.
The first-side degree-one lift restricts to
$(e^{n-p_{i'}})^*$ of the original class on the first factor
and to zero on the second.  To identify this restriction,
let a loop of configurations move in the shrunken first piece
and freeze the second factor.  Its frozen particles and the
particles parked on the cut-edge can be moved through the connected
complement of the first piece into a collar of its cut leaf.
This motion avoids the entire moving first piece and gives
a homotopy to its $(n-p_{i'})$-fold leaf stabilization.
Interchanging the two pieces proves the corresponding statement
for a loop in the second factor, where the first-side lift
vanishes by its definition.  These loops generate degree-one
homology of the product, so the asserted restriction follows.
Cup naturality now gives the same restriction identity for
the lifted polynomials, without requiring the higher cycles
$a_{i'},b_{j'}$ to be represented by tori.
Consequently, with the fixed
external-product orientation,
\[
 \langle\widehat\alpha_i\smile\widehat\beta_j,z_{i'j'}\rangle
 =\alpha_i(e^{n-p_{i'}}a_{i'})
  \beta_j(e^{n-q_{j'}}b_{j'})
 =\delta_{ii'}\delta_{jj'}.
\]
Different degree allocations give zero.  Freeness and the
universal coefficient theorem identify these products with a
cohomology basis over every $R$.

Conversely, the inclusion of either piece identifies its homology
with the direct summand in \eqref{eq:bridge-homology-basis}
whose other factor is empty.  Restriction is therefore a surjective
cohomology ring map over every $R$.  A quotient of an algebra
generated in degree one has the same property.
\end{proof}

\subsection{Integral coefficient detectors}
\label{sec:theta-obstruction}

For the obstruction arguments, we need a two-cycle annihilated by
pair cups but detected by a cocycle with value one.
The construction below retains two chosen local factors and
identifies edge variables within each component of an exploded
graph.  This identification kills contributions to that coefficient
from degree-three boundaries, while a coefficient equal to $1$ or
$-1$ gives detection over every nonzero coefficient ring.

For distinct vertices $u,v$, set $W=\{u,v\}$ and let $\Gamma_W$
be the graph obtained by exploding them: each incident half-edge
ends at a separate new leaf.  Write
\[
 \pi_W:\mathbb Z[E(\Gamma)]\longrightarrow
 \mathbb Z[t_D:D\in\pi_0(\Gamma_W)],
 \qquad e\longmapsto t_{D(e)},
\]
where $D(e)$ is the component containing the interior of $e$.
At each vertex choose an integral basis of the reduced half-edge
differences, and distinguish basis elements $\xi^u,\xi^v$ at $u,v$.
On homological degree two of the reduced complex, define
\[
 D_W(c)=\pi_W\!\left(
       \operatorname{coeff}_{\xi^u\otimes\xi^v}(c)\right).
\]
All other local factors in this coefficient are $\varnothing$.

\begin{lemma}[An integral coefficient detector]
\label{lem:integral-coefficient-detector}
The map $D_W$ annihilates every degree-three boundary.
If a weight-$n$ integral cycle $z$ has a coefficient equal to
$1$ or $-1$ in $D_W(z)$, then there is an integral degree-two
cocycle $\eta$ with $\langle\eta,z\rangle=1$.
The same evaluation holds after changing coefficients to any $R$.
\end{lemma}
\begin{proof}
A boundary term containing both $\xi^u$ and $\xi^v$ must arise
by differentiating a half-edge difference at a third vertex
$w\notin W$.  Its coefficient contains $e(h)-e(h')$ for two
half-edges at $w$.  These edges lie in the same component of
$\Gamma_W$, so $\pi_W$ kills their difference.
All other terms lack at least one of the two distinguished factors.
Thus $D_W\partial_3=0$.  Extracting the specified monomial
coefficient, and reversing its sign if necessary, defines $\eta$.
The chain comparison identifies it with a cocycle on $B_n\Gamma$;
its value becomes $1_R$ over $R$.
This is the coefficient argument in the proof of
\cite[Lemma~3.15, $(3)\Rightarrow(1)$]{ADCK20}, made integral.
\end{proof}

\section{The three-particle classification}
\label{sec:three-particle}

The proof separates graph structure from cup generation.  We first
develop an ambient obstruction from 3-connected torsos.
Proposition~\ref{prop:three-particle-structure} then identifies the
graphs avoiding the seven shapes, and
Theorem~\ref{thm:seven-three-particle-obstructions} proves that these
shapes obstruct generation in the full ambient graph.  For the
converse, Lemmas~\ref{lem:three-particle-feedback-positive}--\ref{lem:three-particle-k4-positive}
establish generation on the remaining pieces, including the pendant
edges left by bridge cutting.
Theorem~\ref{thm:three-particle-classification} assembles these pieces
using the bridge-gluing lemma.

\subsection{Obstructions from 3-connected torsos}
\label{sec:three-particle-torsos}

The obstruction will be a difference of two tori with the same
ordered pair of coordinate classes in integral first homology, distinguished
by an integral degree-two cocycle.  The next two lemmas supply the
geometry: a theta relates the star coordinates, an arm disjoint
from a cycle relates the loop coordinates, and a separated torso
edge supplies distinct component variables for the detector of
Lemma~\ref{lem:integral-coefficient-detector}.  The torso construction
preserves this separation inside the full graph.

We use \emph{3-connected torso} in the following sense.  Start with
a biconnected block of $\Gamma$, delete loops, and identify parallel
edges.  At a separating pair $\{x,y\}$, retain one component $D$
of the graph with $x,y$ removed, restore $x,y$ and the edges on
$D\cup\{x,y\}$, and add a virtual edge $xy$ recording the discarded
pieces.  Repeat, identifying parallel edges when necessary.
A simple 3-connected terminal piece with at least four vertices
is a 3-connected torso.  Thus cycle and two-vertex pieces are
excluded from this terminology.  The virtual edges keep track of
separations at two vertices; they do not authorize arbitrary edge
contractions.

\begin{lemma}[Realizing torso edges]
\label{lem:torso-edge-realization}
Let $H$ be a 3-connected torso of $\Gamma$.  There is a subdivision
$J\subseteq\Gamma$ of $H$ with the following property: for each
$xy\in E(H)$, after exploding $x,y$, the interior of its representing
path $P_{xy}$ lies in a component containing no interior of any
other representing path.  If $\Gamma$ is nonplanar, it has a
nonplanar 3-connected torso.
\end{lemma}
\begin{proof}
Work first in the biconnected block $B$ giving the torso.  Record
each current edge $xy$ by a connected subgraph with terminals
$x,y$ that meets the rest of $B$ only at these terminals.
Distinct edge pieces have disjoint interiors.  Initially the
pieces are the original edges or parallel families.  When a
piece is discarded at a separating pair, combine it and its
recorded edge pieces with any existing $xy$-piece to represent
the new virtual edge.  This preserves the stated properties;
biconnectivity ensures that each piece contains a path between
its terminals.  Loops may be kept as one-vertex attachments.

Choose one terminal-to-terminal path in each final edge piece.
Their union is a subdivision $J$ of $H$.  Exploding $x,y$
separates the interior of $P_{xy}$ from every other edge piece.
Each component outside the maximal block $B$ attaches to $B$
at only one vertex, so these attachments cannot destroy the
separation in $\Gamma$.

For the last assertion, choose a nonplanar biconnected block.
At a separating pair $\{x,y\}$, if all pieces augmented by a
virtual edge $xy$ were planar, their embeddings could be glued
along these edges to give a planar embedding of the block.
Thus a nonplanar augmented piece can always be retained.
It is still biconnected and has fewer vertices.  Deleting loops
and identifying parallel edges preserves planarity, so this
process ends at a simple nonplanar 3-connected torso.
\end{proof}

\begin{lemma}[A cycle and an adjacent theta]
\label{lem:torso-cycle-theta}
Let $H$ be a simple 3-connected graph with at least five vertices.
There are a cycle $C$, vertices $u,w\notin V(C)$ and $v\in V(C)$,
and a theta subgraph with branch vertices $u,w$, such that $uw$
is one of its arms and $uv$ is the first edge of another arm.
\end{lemma}
\begin{proof}
First find a cycle whose vertex complement contains an edge.
Let $C_0$ be a shortest cycle, of length $g$.  If its complement
already contains an edge, take $C=C_0$.  Otherwise the complement
has no edges.  It is nonempty: if $C_0$ used every vertex, minimum
degree at least three would force a chord and a shorter cycle.
Every outside vertex has at least three neighbors on $C_0$.
If $g\geq4$, two consecutive such neighbors have cyclic distance
at most $\lfloor g/3\rfloor$, yielding a cycle of length at most
$\lfloor g/3\rfloor+2<g$.  Hence $C_0$ is a triangle.
There are at least two outside vertices, and each is adjacent to
all three triangle vertices.  Replacing one triangle vertex by
one outside vertex gives a new triangle $C$ whose complement
contains an edge from the omitted vertex to a second outside vertex.

Choose a component of $H-V(C)$ containing an edge and a vertex
$u$ in it adjacent to $v\in V(C)$.  It is a nontrivial connected
component, so $u$ has a neighbor $w$ in the same component.
Choose a third neighbor $t$ of $u$.  Since $H-u$ is 2-connected,
the two-fan form of Menger's theorem gives internally disjoint
paths from $w$ to $v$ and to $t$.  Appending $uv$ and $ut$ and
including the edge $uw$ gives the required theta.
\end{proof}

\begin{theorem}[Three-particle torso obstruction]
\label{thm:three-particle-torso-obstruction}
Suppose that a finite connected graph $\Gamma$ has a 3-connected
torso with at least five vertices.  For every nonzero commutative
ring $R$ with identity, degree-one products do not span
$H^2(B_3\Gamma;R)$.  In particular, $H^*(B_3\Gamma;R)$ is not
generated in degree one.
\end{theorem}
\begin{proof}
Choose a torso $H$ and a subdivision $J\subseteq\Gamma$ as in
Lemma~\ref{lem:torso-edge-realization}.  Apply
Lemma~\ref{lem:torso-cycle-theta} in $H$ and lift its cycle and
theta using the same chosen path for each torso edge.
Continue to write $C$ and $\Theta$ for the lifted subgraphs.
Their branch vertices $u,w$ are outside $C$, and the arm
$P_{uw}$ is disjoint from $C$.

Take small three-arm stars at $u,w$ in the theta directions,
disjoint from $C$, with star cycles $\alpha^u,\alpha^w$.
Orient them so that the integral theta relation gives
\[
 \alpha^u=\alpha^w\quad\text{in }H_1(B_2\Theta;\mathbb Z)
\]
by \cite[Lemma~5.8(4)]{ADCK19}.  Let $\beta_C$ be an oriented
loop cycle on $C$ and put
\begin{equation}\label{eq:torso-torus-difference}
 T_u=\alpha^u\times\beta_C,\qquad
 T_w=\alpha^w\times\beta_C,\qquad
 z=T_u-T_w\in H_2(B_3\Gamma;\mathbb Z).
\end{equation}
Each torus uses two particles in a star and one on $C$.

We first compare their coordinate circles.  Every cycle of a
theta contains both branch vertices, whereas $C$ contains
neither, so choose a point $p$ in an open segment of
$C\setminus\Theta$.  With the loop particle fixed at $p$,
the inclusion $B_2\Theta\to B_3\Gamma$ obtained by adjoining
$p$ carries the theta relation to equality of the two star
coordinate classes.  For the loop coordinates, base each star
with its two particles on the $P_{uw}$-arm.  The two resulting
configurations can be joined inside $B_2P_{uw}$, disjoint from
$C$, so the loop coordinate classes also agree.  Thus the two
tori have the same ordered pair of integral $H_1$-classes,
say $(s,\lambda)$.  For every $a,b\in H^1(B_3\Gamma;R)$,
\[
 \langle a\smile b,T_u\rangle
 =a(s)b(\lambda)-a(\lambda)b(s)
 =\langle a\smile b,T_w\rangle.
\]
Consequently all degree-one pair products evaluate to zero on $z$,
including squares in characteristic two.

It remains to detect $z$ in the full ambient graph.  Explode
$W=\{u,v\}$, where $v\in C$ is the endpoint of the torso edge
$uv$.  At $u$ write $e_0^u,e_1^u,e_2^u$ for the initial edges
of the three lifted theta arms, with $e_0^u$ on $P_{uv}$ and
$e_2^u$ on $P_{uw}$.  Up to an overall sign, the star cycle is
\[
 \alpha^u=(e_0^u-e_2^u)(h_1^u-h_2^u)
          -(e_1^u-e_2^u)(h_0^u-h_2^u).
\]
Choose a local basis containing both $\xi^u=h_1^u-h_2^u$
and $h_0^u-h_2^u$.  At $v$, choose
the difference of the two cycle half-edges as $\xi^v$; its
coefficient in $\beta_C$ is $1$ up to orientation.
These choices extend to integral local bases even when the
ambient valencies are larger than those in the chosen subgraphs.

Let $A$ be the component variable of the interior of $P_{uv}$
in $\Gamma_W$, and let $B$ be that of $e_2^u$.  By
Lemma~\ref{lem:torso-edge-realization}, $A\ne B$.  The detector
of Lemma~\ref{lem:integral-coefficient-detector} gives
\[
 D_W(T_u)=\pm(A-B),\qquad D_W(T_w)=0.
\]
Indeed, $T_w$ has no half-edge factor at $u$, since neither
its star nor $C$ is supported there.  The coefficient of $A$
in $D_W(z)$ is therefore $1$ or $-1$.  The detector lemma gives
an integral cocycle $\eta$ with $\langle\eta,z\rangle=1$.
After changing coefficients to $R$, its value is $1_R\ne0$,
whereas every pair cup evaluates to zero.  This proves the theorem.
In fact, evaluation on $z$ defines a split surjection
\[
 \frac{H^2(B_3\Gamma;R)}
 {\im\bigl(H^1(B_3\Gamma;R)\otimes_R H^1(B_3\Gamma;R)
                   \xrightarrow{\smile}H^2(B_3\Gamma;R)\bigr)}
 \longrightarrow R,
\]
split by the coefficient image of $\eta$.
\end{proof}

\begin{corollary}[Nonplanar graphs at three particles]
\label{cor:nonplanar-three-particle-generation}
For every finite connected nonplanar graph $\Gamma$ and every
nonzero commutative ring $R$ with identity,
$H^*(B_3\Gamma;R)$ is not generated in degree one;
generation already fails in degree two.  In particular, this
holds for $\mathsf K_5$ and $\mathsf K_{3,3}$ and for every graph containing a
subdivision of either graph.
\end{corollary}
\begin{proof}
By Lemma~\ref{lem:torso-edge-realization}, $\Gamma$ has a
simple nonplanar 3-connected torso.  It has at least five
vertices, since every simple graph on at most four vertices
is planar.  Apply Theorem~\ref{thm:three-particle-torso-obstruction}.
\end{proof}

The torso hypothesis also detects planar examples: the cube
$Q_3$ is simple and 3-connected with eight vertices, so its
three-particle cup ring is not generated in degree one over
any $R$.  The proof detects the torus difference in the full
ambient complex; it uses no general injectivity assertion
for homology under graph inclusion.

\subsection{Seven obstructions at three particles}
\label{sec:seven-three-particle-obstructions}

We now identify the topological subgraphs that obstruct generation at
three particles.  Throughout this subsection, a cycle means a subspace
homeomorphic to a circle; loops and pairs of parallel edges are included.

The seven obstruction shapes arise from two complementary configurations
of cycles. First consider a connected component after deleting all
cut-edges. If it contains two disjoint cycles, a suitable pair can be
joined by two paths whose interiors are mutually disjoint and avoid
both cycles. Their endpoints coincide on both cycles, on exactly one
cycle, or on neither cycle. These three attachment patterns give
$\mathsf O_1,\mathsf O_2,\mathsf O_3$, respectively; the precise reduction
is Lemma~\ref{lem:three-particle-cycle-connectors}.

If the component has no two disjoint cycles, Lov\'asz's classification
of multigraphs without two vertex-disjoint cycles
\cite[Theorem~3.1]{KKY17} supplies the remaining possibilities.
After suppressing bivalent subdivisions, the cases without a feedback
point either give $\mathsf K_4$ or contain one of the four shapes
$\mathsf O_4,\ldots,\mathsf O_7$ below, as shown in
Proposition~\ref{prop:three-particle-structure}.
Thus the list leaves two possible families of building blocks. In the
bridge-cutting convention, which retains pendant ends, these are graphs
with a feedback point and subdivisions of $\mathsf K_4$ with possible
pendant edges.

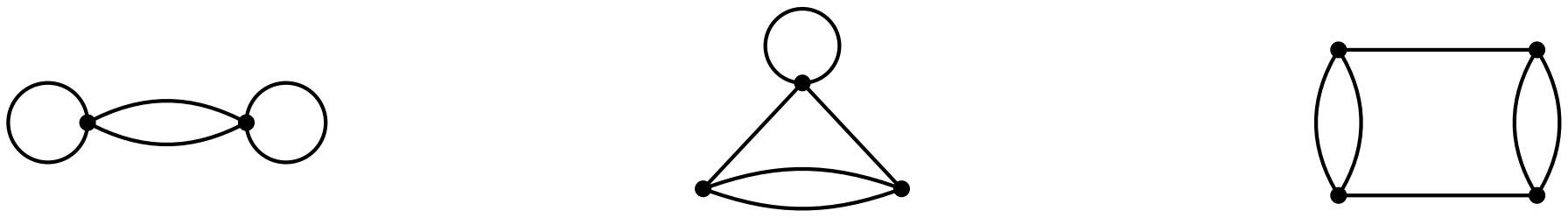
\begin{figure}[tb]
\centering
\hfill
\begin{subfigure}[b]{.235\textwidth}
\centering
\begin{tikzpicture}[line width=.8pt]
 \useasboundingbox (-.2,-.35) rectangle (2.4,1.65);
 \coordinate (A) at (.5,.65);
 \coordinate (B) at (1.7,.65);
 \draw (A) to[bend left=28] (B);
 \draw (A) to[bend right=28] (B);
 \draw (.2,.65) circle (.3);
 \draw (2,.65) circle (.3);
 \foreach \v in {A,B} {\fill (\v) circle (1.8pt);}
\end{tikzpicture}
\caption{$\mathsf{O}_1$}
\end{subfigure}\hfill
\begin{subfigure}[b]{.235\textwidth}
\centering
\begin{tikzpicture}[line width=.8pt]
 \useasboundingbox (-.2,-.35) rectangle (2.4,1.65);
 \coordinate (A) at (.35,.15);
 \coordinate (B) at (1.85,.15);
 \coordinate (C) at (1.1,.95);
 \draw (A) to[bend left=20] (B);
 \draw (A) to[bend right=20] (B);
 \draw (A)--(C)--(B);
 \draw (1.1,1.23) circle (.28);
 \foreach \v in {A,B,C} {\fill (\v) circle (1.8pt);}
\end{tikzpicture}
\caption{$\mathsf{O}_2$}
\end{subfigure}\hfill
\begin{subfigure}[b]{.235\textwidth}
\centering
\begin{tikzpicture}[line width=.8pt]
 \useasboundingbox (-.2,-.35) rectangle (2.4,1.65);
 \coordinate (A) at (.35,.1);
 \coordinate (B) at (.35,1.2);
 \coordinate (C) at (1.85,.1);
 \coordinate (D) at (1.85,1.2);
 \draw (A) to[bend left=32] (B);
 \draw (A) to[bend right=32] (B);
 \draw (C) to[bend left=32] (D);
 \draw (C) to[bend right=32] (D);
 \draw (A)--(C) (B)--(D);
 \foreach \v in {A,B,C,D} {\fill (\v) circle (1.8pt);}
\end{tikzpicture}
\caption{$\mathsf{O}_3$}
\end{subfigure}\hfill\mbox{}

\par\medskip
\begin{subfigure}[b]{.235\textwidth}
\centering
\begin{tikzpicture}[line width=.8pt]
 \useasboundingbox (-.2,-.35) rectangle (2.4,1.65);
 \coordinate (A) at (.25,.1);
 \coordinate (B) at (1.95,.1);
 \coordinate (C) at (1.1,1.35);
 \draw (A) to[bend left=12] (B);
 \draw (A) to[bend right=12] (B);
 \draw (A) to[bend left=12] (C);
 \draw (A) to[bend right=12] (C);
 \draw (B) to[bend left=12] (C);
 \draw (B) to[bend right=12] (C);
 \foreach \v in {A,B,C} {\fill (\v) circle (1.8pt);}
\end{tikzpicture}
\caption{$\mathsf{O}_4$}
\end{subfigure}\hfill
\begin{subfigure}[b]{.235\textwidth}
\centering
\begin{tikzpicture}[line width=.8pt]
 \useasboundingbox (-.2,-.35) rectangle (2.4,1.65);
 \coordinate (A) at (.25,.1);
 \coordinate (B) at (1.95,.1);
 \coordinate (C) at (1.1,1.4);
 \coordinate (D) at (1.1,.6);
 \draw (A)--(B)--(C)--cycle;
 \draw (A) to[bend right=20] (B);
 \draw (A)--(D)--(B) (C)--(D);
 \foreach \v in {A,B,C,D} {\fill (\v) circle (1.8pt);}
\end{tikzpicture}
\caption{$\mathsf{O}_5$}
\end{subfigure}\hfill
\begin{subfigure}[b]{.235\textwidth}
\centering
\begin{tikzpicture}[line width=.8pt]
 \useasboundingbox (-.2,-.35) rectangle (2.4,1.65);
 \coordinate (A) at (.3,.65);
 \coordinate (B) at (1.1,1.45);
 \coordinate (C) at (1.9,.65);
 \coordinate (D) at (1.1,-.15);
 \coordinate (V) at (1.1,.65);
 \draw (A)--(B)--(C)--(D)--cycle;
 \foreach \v in {A,B,C,D} {\draw (V)--(\v);}
 \foreach \v in {A,B,C,D,V} {\fill (\v) circle (1.8pt);}
\end{tikzpicture}
\caption{$\mathsf{O}_6=\mathsf W_4$}
\end{subfigure}\hfill
\begin{subfigure}[b]{.235\textwidth}
\centering
\begin{tikzpicture}[line width=.8pt]
 \useasboundingbox (-.2,-.35) rectangle (2.4,1.65);
 \foreach \i/\x in {1/.3,2/1.1,3/1.9} {
   \coordinate (A\i) at (\x,1.3);
   \coordinate (B\i) at (\x,0);
 }
 \foreach \i in {1,2,3} {
   \foreach \j in {1,2,3} {\draw (A\i)--(B\j);}
 }
 \foreach \i in {1,2,3} {
   \fill (A\i) circle (1.8pt);
   \fill (B\i) circle (1.8pt);
 }
\end{tikzpicture}
\caption{$\mathsf{O}_7=\mathsf K_{3,3}$}
\end{subfigure}
\caption{The seven three-particle obstructions.  Distinct arcs represent
distinct edges; crossings without a dot in the last panel are not vertices.}
\label{fig:seven-three-particle-obstructions}
\end{figure}

Let
\[
 \mathscr O_3=\{\mathsf{O}_1,\mathsf{O}_2,\mathsf{O}_3,\mathsf{O}_4,\mathsf{O}_5,\mathsf{O}_6,\mathsf{O}_7\}
\]
be the following graphs, drawn in
Figure~\ref{fig:seven-three-particle-obstructions}:
\begin{enumerate}
\item $\mathsf{O}_1$ has two vertices, a loop at each vertex, and two edges
      joining them.
\item $\mathsf{O}_2$ has vertices $A,B,C$, two $AB$-edges, the edges $AC,BC$,
      and a loop at $C$.
\item $\mathsf{O}_3$ consists of two disjoint bigons, with vertices
      $A_0,A_1$ and $B_0,B_1$, joined by the edges $A_0B_0,A_1B_1$.
\item $\mathsf{O}_4$ is the triangle with each of its three edges doubled.
\item $\mathsf{O}_5$ is $\mathsf K_4$ with one edge doubled.
\item $\mathsf{O}_6=\mathsf W_4$ is the wheel with a four-vertex rim and one hub.
\item $\mathsf{O}_7=\mathsf K_{3,3}$.
\end{enumerate}
The first three graphs have cycle rank three, and the remaining four
have cycle rank four.  All seven are connected and have no cut-edges.

\begin{lemma}[Two disjoint cycles and their connectors]
\label{lem:three-particle-cycle-connectors}
A finite connected graph $G$ with no cut-edges contains two disjoint cycles
if and only if it contains a subdivision of $\mathsf{O}_1$, $\mathsf{O}_2$, or $\mathsf{O}_3$.
When these conditions hold, the cycles $C_1,C_2$ and their two
connectors $P,Q$ can be chosen so that every internal vertex of $P$
has valency two in $G$.
\end{lemma}
\begin{proof}
Each of $\mathsf{O}_1,\mathsf{O}_2,\mathsf{O}_3$ has two disjoint cycles.  Conversely, choose
disjoint cycles $C_1,C_2$ at minimum graph distance, and let $P$ be a
shortest path from $a\in C_1$ to $b\in C_2$.  Give the edges of a
fixed finite subdivision length one.  The interior of $P$ avoids
both cycles.

Suppose that an internal vertex $x$ of $P$ has an additional incident
edge.  Since $G$ has no cut-edges, that edge lies on a cycle.  Follow
the cycle from $x$ until its first return to
$C_1\cup P\cup C_2$, obtaining an ear from $x$ to a point $t$.
If $t\in P$, close the ear with the $P$-segment from $t$ to $x$;
the case $t=x$ already gives a cycle.  If $t\in C_i\setminus P$,
close it using an arc of $C_i$ and the segment of $P$ leading back
to $x$.  In either case the resulting cycle $C'$ contains $x$
and avoids at least one of $C_1,C_2$, say $C_j$.  Hence
\[
 \operatorname{dist}(C',C_j)
 \leq\operatorname{dist}_P(x,C_j)<\operatorname{length}(P),
\]
contrary to the minimal choice.  Thus every internal vertex of $P$
has valency two.

A cycle containing an edge of $P$ must now traverse all of $P$.
Its complementary $a$--$b$ path avoids the interior of $P$.
Trim this path between its last visit to $C_1$ before its first
visit to $C_2$.  The resulting connector $Q$ has interior disjoint
from $C_1\cup C_2\cup P$.  The union of the two cycles and the two
connectors is a subdivision of $\mathsf{O}_1$, $\mathsf{O}_2$, or $\mathsf{O}_3$, according
as their endpoints coincide on both cycles, exactly one cycle,
or neither cycle.
\end{proof}

Recall that a \emph{feedback point} meets every cycle; equivalently,
its deletion leaves a forest.  After subdivision we regard such a
point as a vertex $a$.  Exploding $a$ also gives a forest,
$\Gamma_{\{a\}}$: the newly separated half-edges are pendant
branches, and a loop at $a$ becomes an interval.

\begin{proposition}[Graphs avoiding the seven obstructions]
\label{prop:three-particle-structure}
A finite connected graph $\Gamma$ contains no member of
$\mathscr O_3$ as a topological subgraph if and only if each
connected component obtained by deleting all cut-edges of $\Gamma$
has a feedback point or is homeomorphic to $\mathsf K_4$.
Isolated vertices are included among the components with a
feedback point.
\end{proposition}
\begin{proof}
Every connected subgraph without cut-edges lies in one component after
cut-edge deletion: an edge traversed by one of its cycles cannot
be a cut-edge of the ambient graph.  Since all seven obstructions
have no cut-edges, it suffices to consider a connected graph $G$
with no cut-edges.

Suppose that $G$ avoids the seven.  By
Lemma~\ref{lem:three-particle-cycle-connectors}, it has no two
disjoint cycles.  A point and a circle already have feedback
points.  Otherwise suppress the bivalent vertices to obtain a
multigraph $H$ of minimum valency at least three.  If $H$ has a
loop at $x$, every cycle meets $x$, so $x$ is a feedback vertex.
We may therefore assume that $H$ is loopless and has no feedback
vertex.

Lov\'asz's classification of multigraphs without two vertex-disjoint
cycles, as stated in \cite[Theorem~3.1]{KKY17}, leaves four
possibilities: $\mathsf K_5$;
a wheel with possibly multiple spokes; a simple $\mathsf K_{3,n}$
with an additional multigraph on its three-vertex class; or a
forest with one additional vertex, allowing loops there and
multiple edges from it to the forest.

More explicitly, in the last case one starts with a forest $F$,
adds a vertex $a$, and joins $a$ to vertices of $F$ by any number
of edges, possibly zero for some vertices.  Parallel edges and
loops at $a$ are allowed.  Deleting $a$ and its incident edges
leaves precisely $F$, so every cycle contains $a$: it is a
feedback vertex.  Conversely, every graph with a feedback vertex
has this form.  This family includes loopless graphs; for example,
$\Theta_3$ is obtained by taking $F$ to be a single vertex and
joining it to $a$ by three parallel edges.  Thus the last case is
excluded by our assumption that $H$ has no feedback vertex,
regardless of whether it has a loop.

The graph $\mathsf K_5$ contains $\mathsf W_4$.  A wheel whose
rim has at least four vertices contains a subdivision of
$\mathsf W_4$: retain four spokes and the rim.  A three-vertex
rim gives $\mathsf K_4$, and any multiple spoke gives $\mathsf{O}_5$.
Thus the wheel case leaves exactly $\mathsf K_4$.

Consider $\mathsf K_{3,n}$ with additional edges on its
three-vertex class $U$.  If $n\geq3$, it contains $\mathsf{O}_7$.
If $n=2$, write $x,y$ for the other two vertices.  Minimum
valency forces every vertex of $U$ to have a neighbor in $U$,
so the additional edges contain a path $u_1u_2u_3$.
The cycle $xu_1yu_3x$ and the hub $u_2$ form $\mathsf W_4$.
If $n=1$, the additional multigraph on $U$ has minimum valency
at least two.  Its simple support is a path or a triangle.
In the path case, deleting its middle vertex leaves a forest.
In the triangle case, the whole graph is $\mathsf K_4$ unless
an edge is multiple, in which case it contains $\mathsf{O}_5$.
Finally, if $n=0$, the graph has three vertices.  A pair joined
by at most one edge makes the third vertex a feedback vertex;
otherwise all three pairs have multiplicity at least two,
giving $\mathsf{O}_4$.  This proves the asserted alternatives.

Conversely, none of the seven has a feedback point.
For $\mathsf{O}_1,\mathsf{O}_2,\mathsf{O}_3$ this follows from their disjoint cycles.
Deleting any vertex of $\mathsf{O}_4$, $\mathsf{O}_5$, $\mathsf{O}_6$, or $\mathsf{O}_7$ leaves,
respectively, a bigon, a triangle, a cycle, or a copy of
$\mathsf K_{2,3}$.  Deleting a point in an edge also leaves
a cycle, since these graphs have no cut-edges and have cycle
rank at least three.  A graph with a feedback point therefore
cannot contain one of them.  The graph $\mathsf K_4$ has no
two disjoint cycles and has cycle rank three, so it contains
none of the seven either.  Applying these observations to
each component after cut-edge deletion finishes the proof.
\end{proof}

The proposition retains the locations at which bridges attach.
Cutting a bridge in its interior leaves a pendant stub on each
side, possibly at a point that is bivalent in the bare cyclic
component.  The positive direction below will account for these
attachments rather than discard them.

\begin{remark}
\label{rem:park-feedback-points}
In an earlier personal communication, H.~W.~Park\footnote{H.~W.~Park is
  a coauthor of \cite{KKP12,KLP16,KP12}.} suggested that feedback
points in the pieces obtained by cutting bridges, after discarding
pendant edges, might play a role in classifying graphs whose three-strand
braid groups are right-angled Artin groups.
Proposition~\ref{prop:three-particle-structure} gives a related structural
characterization of $\mathscr O_3$-avoidance, with pieces homeomorphic to
$\mathsf K_4$ as an additional possibility.
\end{remark}

The detectors below must distinguish components in the full graph,
where additional paths may join components that are separate in an
embedded obstruction shape.  The bivalent connector in
Lemma~\ref{lem:three-particle-cycle-connectors} prevents this merger
in the two-cycle case.  For parallel paths,
Lemma~\ref{lem:three-particle-parallel-path-obstruction} first assumes
the required separation; the proof of
Theorem~\ref{thm:seven-three-particle-obstructions} handles failed
separation by producing a wheel minor or another pair of disjoint
cycles.

\begin{lemma}[An ambient two-cycle obstruction]
\label{lem:three-particle-two-cycle-obstruction}
Suppose that a component of $\Gamma$ after cut-edge deletion
contains two disjoint cycles.  Over every $R$, degree-one
products do not span $H^2(B_3\Gamma;R)$.
\end{lemma}
\begin{proof}
In that component choose $C_1,C_2,P,Q$ as in
Lemma~\ref{lem:three-particle-cycle-connectors}, with $P$ joining
$a\in C_1$ to $b\in C_2$.  Let $\beta_1,\beta_2$ be oriented
loop cycles on $C_1,C_2$, and choose edges $p,q$ in the interiors
of $P,Q$, after subdivision if necessary.  The difference
\begin{equation}\label{eq:three-particle-loop-loop-difference}
 z=(p-q)(\beta_1\times\beta_2)
       \in H_2(B_3\Gamma;\mathbb Z)
\end{equation}
is represented by two tori, with their third particle fixed
on $p$ and on $q$.

Their corresponding coordinate circles have equal integral
$H_1$-classes.  For the $C_1$ coordinate, move the stationary
particle from $p$ to $q$ using the $C_2$-ends of $P,Q$ and an
arc of $C_2$ avoiding the fixed basepoint of its particle.
This motion avoids all of $C_1$.  For the $C_2$ coordinate,
use the analogous route through $C_1$ avoiding its basepoint.
The two routes need not agree: basepoint changes do not affect
the resulting homology classes.  Thus, for all
$r,s\in H^1(B_3\Gamma;R)$, the determinant formula for cup
evaluation on a torus gives
\[
 \langle r\smile s,z\rangle=0.
\]

Explode $W=\{a,b\}$.  The interior of $P$ lies in a component
different from the interior of $Q$.  Indeed, the internal
vertices of $P$ have valency two in the cut-edge-deletion
component, and a path outside that component cannot rejoin
it at a different vertex: such a path would put a deleted
cut-edge on a cycle.  Write $X_P\ne X_Q$ for the two component
variables.  At $a,b$, choose the differences of the two cycle
half-edges as distinguished local basis elements, orienting
the cycles so that their coefficients are one.  The detector
of Lemma~\ref{lem:integral-coefficient-detector} then gives
\[
 D_W(z)=X_P-X_Q.
\]
Its $X_P$ coefficient supplies an integral cocycle $\eta$ with
$\langle\eta,z\rangle=1$.  The evaluation remains $1_R$ after
coefficient change, whereas all pair cups vanish on $z$.
\end{proof}

\begin{lemma}[A separated pair of parallel paths]
\label{lem:three-particle-parallel-path-obstruction}
Suppose that $\Gamma$ contains a subdivision of $\mathsf{O}_4$ or $\mathsf{O}_5$.
Write $x_0,x_1$ for its two distinguished parallel $A$--$B$
paths.  If their interiors lie in different components after
exploding $A,B$ in $\Gamma$, then degree-one products do not
span $H^2(B_3\Gamma;R)$ for any $R$.
\end{lemma}
\begin{proof}
For $\mathsf{O}_4$, label the remaining paths $AC=a,b$ and $BC=c,d$,
and let $\beta$ traverse the $BC$-bigon.  For $\mathsf{O}_5$, label
them $AC=a$, $AD=b$, $BC=c$, $BD=d$, and $CD=e$, and let
$\beta$ traverse the triangle $BCD$.  The same letters denote
the relevant initial edges when used as stabilization variables.

For three germs $u,v,w$ at $A$, use the star cycle
\[
 \alpha(u,v,w)
   =(u-w)(h_v-h_w)-(v-w)(h_u-h_w).
\]
Set $\alpha_j=\alpha(a,b,x_j)$ and
\[
 T_j=\alpha_j\times\beta,\qquad z=T_0-T_1.
\]
These tori use two particles in a small star at $A$ and one
on $\beta$.  Their star coordinate classes agree by the
integral theta relation \cite[Lemma~5.8(4)]{ADCK19}.
More explicitly, the two theta subgraphs have branch vertices
$A,C$ and arms $a,b,x_jc$ for $\mathsf{O}_4$, or $a,be,x_jc$ for $\mathsf{O}_5$.
The germs at $C$ are independent of $j$.  Both theta subgraphs
omit the interior of $d$, so their homologies remain valid
after adjoining the stationary third particle at a point of
$d$.  Base both stars with their two particles on $a$ near
$A$.  The loop coordinate circles are then identical.
Consequently all degree-one pair cups evaluate to zero on $z$.

The local cycles satisfy the literal chain identity
\begin{equation}\label{eq:three-particle-star-difference}
 \alpha_0-\alpha_1
  =(x_0-x_1)(h_a-h_b)+(b-a)(h_{x_0}-h_{x_1}).
\end{equation}
Explode $W=\{A,B\}$.  The edges $a,b$ belong to the same
component: through $C$ in $\mathsf{O}_4$, and through the $CD$-path
in $\mathsf{O}_5$.  Their component variables therefore agree.
Choose $h_a-h_b$ as a distinguished basis element at $A$,
and the difference of the two $\beta$-germs at $B$ as the
one at $B$.  These choices extend to integral local bases
at the ambient valencies.  Equation
\eqref{eq:three-particle-star-difference} gives
\[
 D_W(z)=X_0-X_1,
\]
where $X_j$ is the component variable containing $x_j$.
The hypothesis says $X_0\ne X_1$, so
Lemma~\ref{lem:integral-coefficient-detector} detects $z$ by
a cocycle evaluating to one over every $R$.
\end{proof}

\begin{theorem}[The seven ambient obstructions]
\label{thm:seven-three-particle-obstructions}
If a finite connected graph $\Gamma$ contains a member of
$\mathscr O_3$ as a topological subgraph, then, for every
nonzero commutative ring $R$ with identity, degree-one products
do not span $H^2(B_3\Gamma;R)$.  In particular,
$H^*(B_3\Gamma;R)$ is not generated in degree one.
\end{theorem}
\begin{proof}
An embedded $\mathsf{O}_1$, $\mathsf{O}_2$, or $\mathsf{O}_3$ lies in one component after
cut-edge deletion and supplies two disjoint cycles there.
Apply Lemma~\ref{lem:three-particle-two-cycle-obstruction}.

We will also use the following consequence of the torso theorem.
If $\Gamma$ has a $\mathsf W_4$ or $\mathsf K_{3,3}$ minor,
then it has a 3-connected torso with at least five vertices.
Indeed, a 3-connected minor localizes to one side of each
separation of order at most two; iterate this observation as
in \cite[Lemmas~2.3 and~2.4]{DL13}.  The resulting torso
contains the specified minor.  Theorem
\ref{thm:three-particle-torso-obstruction} therefore applies.
This handles embeddings of $\mathsf{O}_6$ and $\mathsf{O}_7$ as well.

It remains to consider a subdivision $F\subseteq\Gamma$ of
$\mathsf{O}_4$ or $\mathsf{O}_5$.  Retain the notation of
Lemma~\ref{lem:three-particle-parallel-path-obstruction}, and
let $C_0=x_0\cup x_1$ be the doubled-path rim.  The part of
$F$ off this rim is connected and attaches to the rim at
both $A$ and $B$.  More precisely, after cutting its
incident edges near $A,B$, its remainder $J$ is connected;
it joins through $C$ in $\mathsf{O}_4$, and through the $CD$-path
in $\mathsf{O}_5$.

If the interiors of $x_0,x_1$ are separated after exploding
$A,B$, the preceding lemma applies.  Otherwise choose a
path $Q$ between points $p_0\in\operatorname{int}(x_0)$
and $p_1\in\operatorname{int}(x_1)$ in
$\Gamma\setminus\{A,B\}$.  Trim it so that its interior
avoids the whole rim $C_0$.

Suppose first that the interior of $Q$ meets the part of $F$
off the rim.  Choose the cuts defining $J$ close enough to
$A,B$ to retain such an intersection.  Truncating $Q$ near
$p_0,p_1$, the union with $J$ is connected and disjoint from
$C_0$, and has four disjoint short attachment paths to the
distinct rim points $A,p_0,B,p_1$.  Contract this connected
union to a hub and retain the rim and the attachment paths.
This gives a $\mathsf W_4$ minor, so the torso obstruction
applies.

If the interior of $Q$ misses the remainder, then $Q$ meets
$F$ only at its endpoints $p_0,p_1$.  The path $Q$ together with
the $A$-side portions of $x_0,x_1$ is a cycle disjoint from
$\beta$.  Since $F$ has no cut-edges, adjoining $Q$ keeps
$F\cup Q$ connected and introduces no cut-edge.  These two disjoint
cycles consequently lie in one component of $\Gamma$
after cut-edge deletion.  Lemma
\ref{lem:three-particle-two-cycle-obstruction} applies again.
All cases are proved in the ambient graph; no general
heredity assertion for cup generation is used.
\end{proof}

\subsection{Positive building blocks at three particles}
\label{subsec:three-particle-positive}

We now prove the converse to
Theorem~\ref{thm:seven-three-particle-obstructions}.
The proofs use integral chains; their conclusions hold over every
commutative ring with identity.  We write
$C(G)=\widetilde S(G;\mathbb Z)$ in this subsection.
For $\lambda\in H^1(G;\mathbb Z)$, its \emph{trace class}
$\tau(\lambda)\in H^1(B_3G;\mathbb Z)$ evaluates a braid by
applying $\lambda$ to the sum of its particle trajectories.
Equivalently, if $g:G\to S^1$ represents $\lambda$, the map
$\{x_1,x_2,x_3\}\mapsto g(x_1)g(x_2)g(x_3)$ represents
$\tau(\lambda)$.  Trace classes vanish on star cycles.

\begin{lemma}[A feedback vertex]
\label{lem:three-particle-feedback-positive}
Suppose that a connected graph $\Gamma$ with at least one edge
has a vertex $a$ meeting every cycle.  Then
$H^*(B_3\Gamma;R)$ is generated in degree one
for every commutative ring $R$ with identity.  Moreover,
$H_*(B_3\Gamma;\mathbb Z)$ is free abelian and vanishes in
degrees at least three.
\end{lemma}
\begin{proof}
Explode $a$ to obtain a possibly disconnected forest $F$.
We will embed second homology primitively into the tensor product
of graph-cycle homology and two-particle star homology of $F$.
Every integral functional on second homology will then extend to
this tensor product.  We will realize its decomposable functionals
by cups of trace classes and classes dual to stabilized stars.
The explosion sequence constructs the injection; primitivity is
what makes this strategy work integrally.

Choose a reference half-edge $h_0$ at $a$, and let
\[
 U=\mathbb Z\langle h-h_0:h\ne h_0\text{ is incident to }a\rangle,
 \qquad \Sigma=H_1(B_2F;\mathbb Z).
\]
Each generator of $U$ has homological degree one and particle
weight one.  Omitting the local factor at $a$ gives $C(F)$,
so there is a short exact sequence of complexes
\begin{equation}\label{eq:feedback-explosion-sequence}
 0\longrightarrow C(F)\longrightarrow C(\Gamma)
   \longrightarrow U\otimes C(F)\longrightarrow0,
\end{equation}
where the last tensor product includes the degree and weight
of $U$.  Its connecting homomorphism is multiplication by
the edge differences $e(h)-e(h_0)$.

For a tree, the Morse complex at at most three particles is
one-dimensional \cite[Theorem~4.3]{FS05}.  The same homological
conclusion holds for a forest: two positive-degree factors in
a particle allocation would require at least four particles.
Thus $H_i(B_kF;\mathbb Z)=0$ for $i\geq2$ and $k\leq3$, and
its first homology is free.  In particular, $\Sigma$ has an
integral basis of minimal local star cycles.  At a vertex $v$
of valency $q$, choose a reference direction and the
$\binom{q-1}{2}$ stars using that direction and two others.
These cycles have particle weight two and can be supported
in arbitrarily small neighborhoods of the vertices of $F$.

\emph{The primitive homology injection.}
The weight-three part of
\eqref{eq:feedback-explosion-sequence} gives
\begin{equation}\label{eq:feedback-h2-injection}
 0\longrightarrow H_2(B_3\Gamma;\mathbb Z)
 \xrightarrow{J}U\otimes\Sigma
 \xrightarrow{d}H_1(B_3F;\mathbb Z).
\end{equation}
Since the last group is free, $\im J=\ker d$ is primitive.
The same sequence gives $H_i(B_3\Gamma;\mathbb Z)=0$ for
$i\geq3$.
Let $M=\mathbb Z\langle\pi_0(F)\rangle$.  In particle weight
one, the explosion sequence identifies
\begin{equation}\label{eq:feedback-graph-cycle-kernel}
 L:=H_1(\Gamma;\mathbb Z)=\ker(\delta:U\to M),
 \qquad
 \delta(h-h_0)=[F_{e(h)}]-[F_{e(h_0)}],
\end{equation}
where $F_e$ denotes the component containing $e$.

To force the first tensor factor into $L$, we record only the
component containing the parked particle in a stabilized forest
star.  The following projection will turn $d$ into
$\delta\otimes\mathrm{id}_\Sigma$:
\[
 \rho:H_1(B_3F;\mathbb Z)\longrightarrow M\otimes\Sigma,
 \qquad \rho(f\alpha)=[F_f]\otimes\alpha
 \quad(\alpha\in\Sigma).
\]
To construct it, choose an edge $e_j$ in each component $F_j$.
By \eqref{eq:edge-polynomial-splitting}, the weight-two first
homology of $F_j$ is primitive, since its first homology in
smaller weights vanishes.  Project its weight-three first
homology onto $e_jH_1(B_2F_j;\mathbb Z)$.  This sends every
$f\alpha$, with $f$ in $F_j$, to $e_j\alpha$: the term
$(f-e_j)\alpha$ belongs to the primitive weight-three summand.
For allocations of two particles to $F_j$ and one to $F_k$,
$j\ne k$, use the Kunneth summand
$H_1(B_2F_j;\mathbb Z)\otimes H_0(B_1F_k;\mathbb Z)$.
Together these projections give the asserted $\rho$.
It follows that $\rho d=\delta\otimes\mathrm{id}_\Sigma$.
Consequently \eqref{eq:feedback-h2-injection} restricts to a
primitive injection
\begin{equation}\label{eq:feedback-primitive-tensor-injection}
 J:H_2(B_3\Gamma;\mathbb Z)\lhook\joinrel\longrightarrow
 L\otimes\Sigma.
\end{equation}
Primitivity in $U\otimes\Sigma$ implies primitivity in this
intermediate subgroup as well.

\emph{Degree-one classes dual to stabilized stars.}
In particle weight two the explosion sequence shows that
$\Sigma\to H_1(B_2\Gamma;\mathbb Z)$ is injective: the
preceding term is $U\otimes H_1(B_1F;\mathbb Z)=0$.
Its cokernel is a subgroup of the free group
$U\otimes H_0(B_1F;\mathbb Z)$, so the injection is primitive.
Use the reference edge $e=e(h_0)$, with its parking segment
close to $a$ and outside all chosen star neighborhoods.
Edge stabilization is split by
\eqref{eq:edge-polynomial-splitting}.  Hence
$\alpha\mapsto e\alpha$ embeds $\Sigma$ as a direct summand
of $H_1(B_3\Gamma;\mathbb Z)$.
For each $\sigma\in\Sigma^*$ choose
$\phi_\sigma\in H^1(B_3\Gamma;\mathbb Z)$ such that
\begin{equation}\label{eq:feedback-star-duals}
 \phi_\sigma(e\alpha)=\sigma(\alpha)
 \qquad(\alpha\in\Sigma).
\end{equation}

\emph{The cup evaluation.}
For $\lambda\in L^*$ and $z\in H_2(B_3\Gamma;\mathbb Z)$,
we claim that
\begin{equation}\label{eq:feedback-cup-evaluation}
 \bigl\langle\tau(\lambda)\smile\phi_\sigma,z\bigr\rangle
   =\bigl\langle\lambda\otimes\sigma,Jz\bigr\rangle.
\end{equation}
Here we identify $L^*$ with $H^1(\Gamma;\mathbb Z)$.
Since $L$ is primitive in $U$, extend $\lambda$ to $U$.
It has a graph-cochain representative supported on the short
half-edge segments at $a$, with value zero on $h_0$ and the
prescribed values on $h-h_0$.  Its trace cocycle is zero on
all cubical edge coordinates supported at vertices other
than $a$.

Order $a$ first in the cubical coordinates.  Represent $z$ by
an $a$-free two-chain plus an $a$-part
$\sum_i u_i\otimes\alpha_i$, where each $\alpha_i$ is a
combination of the minimal forest stars.  Such a representative
exists: the projection in
\eqref{eq:feedback-explosion-sequence} makes the coefficients
cycles, and replacing one of them by a homologous minimal-star
combination changes the representative by a boundary
$\partial(u_i\otimes b_i)$ and an $a$-free correction.
The trace cocycle kills the $a$-free part.
Apply Lemma~\ref{lem:swiatkowski-cup-diagonal}, viewing the
reduced chains in the full complex.  Write $u_i=h_i-h_0$ and
$e_i=e(h_i)$.  Only the diagonal term assigning the
$a$-coordinate to the trace cocycle contributes; its value
on the first factor is $\lambda(u_i)$, and the remaining
one-cycle is $e_i\alpha_i$.  Since $\alpha_i$ is a cycle
supported away from $a$, the literal boundary identity
\[
 \partial\bigl((h_i-h_0)\alpha_i\bigr)
       =(e_i-e)\alpha_i
\]
identifies its homology class with $e\alpha_i$.
Equation~\eqref{eq:feedback-star-duals} therefore gives
\[
 \bigl\langle\tau(\lambda)\smile\phi_\sigma,z\bigr\rangle
   =\sum_i\lambda(u_i)\sigma(\alpha_i)
   =\bigl\langle\lambda\otimes\sigma,Jz\bigr\rangle,
\]
with coefficient $+1$ for the chosen coordinate order.

Every integral functional on $H_2(B_3\Gamma;\mathbb Z)$
extends across the primitive injection
\eqref{eq:feedback-primitive-tensor-injection}.
The dual of $L\otimes\Sigma$ is generated by the decomposable
functionals $\lambda\otimes\sigma$, so
\eqref{eq:feedback-cup-evaluation} realizes all these
functionals by degree-one cups.
The graph $\Gamma$ is planar: a cone on a forest is planar,
and loops at $a$ and parallel edges can be inserted locally.
Its first integral braid homology is therefore free by
\cite[Corollary~3.6]{KP12}; its second is free by
\eqref{eq:feedback-h2-injection}, and its higher homology
vanishes.  Universal coefficients identify the functionals
just constructed with all of $H^2(B_3\Gamma;\mathbb Z)$.
The free integral homology and the same cup evaluations give
the conclusion over every $R$.
\end{proof}

\begin{lemma}[Adding a pendant edge]
\label{lem:three-particle-pendant}
Let $\Gamma^+$ be obtained from a connected graph $\Gamma$
with at least one edge by attaching a pendant edge at a
vertex.  For every commutative ring $R$ with identity,
\[
 H^*(B_3\Gamma^+;R)\text{ is generated in degree one}
 \quad\Longleftrightarrow\quad
 H^*(B_3\Gamma;R)\text{ is generated in degree one}.
\]
Moreover, the integral homology of these two configuration
spaces is free simultaneously.
\end{lemma}
\begin{proof}
The new summands will be generated by local two-particle stars
involving the pendant branch.  At particle weight three, each
star leaves one particle available, so its new second-homology
contributions are star--loop tori.  We will split the chain complex
into the old part and these new star terms by cancelling contractible
pairs, then exhibit cup products dual to the new tori.  Restriction
will control the old part.

Let $v$ be the attachment vertex and $f$ the new edge.
Choose a reference half-edge $h_0$ at $v$, and list the
remaining old half-edges as $h_1,\ldots,h_{q-1}$.
Put
\[
 u_i=h_i-h_0,\quad x_i=e_i-e_0,\qquad
 u_f=h_f-h_0,\quad y=f-e_0.
\]
Thus $\partial u_i=x_i$ and $\partial u_f=y$.
Let $E=E(\Gamma)$ and let $D=C(\Gamma_v)$, where $\Gamma_v$
is obtained by exploding $v$.  The new leaf has a trivial
reduced local factor.  With the factor at $v$ ordered first,
the old and new complexes have local factors
\[
 \mathbb Z[E]\{1,u_1,\ldots,u_{q-1}\},\qquad
 \mathbb Z[E][y]\{1,u_1,\ldots,u_{q-1},u_f\},
\]
respectively, tensored with $D$ over $\mathbb Z[E]$.
Define the local star cycles
\[
 \alpha_i=yu_i-x_i u_f,\qquad 1\leq i\leq q-1.
\]
They have homological degree one and particle weight two.
The half-edge germs, rather than their edge names, are
distinct; thus this definition also applies when $e_i=e_0$.

Over $\mathbb Z[E]$, replace the new local basis by
\[
 1,\ u_i;\qquad
 \alpha_i y^j;\qquad
 u_fy^j,\ y^{j+1}\quad(j\geq0).
\]
This is an integral change of basis, since
$u_i y^{j+1}=\alpha_i y^j+x_i u_fy^j$.
Its differential retains the old differential, vanishes on
$\alpha_i y^j$, and pairs $u_fy^j$ with $y^{j+1}$.
Tensoring with $D$ and contracting the last pairs gives the
bigraded chain homotopy equivalence
\begin{equation}\label{eq:pendant-chain-splitting}
 C(\Gamma^+)\simeq C(\Gamma)
       \oplus\bigoplus_{i=1}^{q-1}\alpha_iD[y].
\end{equation}
The old summand is the actual inclusion of $C(\Gamma)$.
The substitution $y\mapsto0$, $u_f\mapsto0$ is a chain
retraction.  We use it only to split groups, not as a cup-ring
map.

In particle weight three the new summand for each $i$ is
\[
 \alpha_i(D_1\oplus yD_0),
\]
where $D_k$ is the particle-weight-$k$ part of $D$, and
homological degree is shifted by one.
It adds free first homology generated by $\alpha_i[p_c]$,
one for each component $c$ of $\Gamma_v$, and $y\alpha_i$;
it adds second homology $\alpha_iH_1(\Gamma_v;\mathbb Z)$,
and nothing in higher degrees.  Since a graph and a point
have free integral homology, these statements, and the
corresponding cohomology splitting, hold over every $R$,
without a freeness assumption on $H_*(B_3\Gamma;\mathbb Z)$.
In particular, restriction to $B_3\Gamma$ is surjective in
all degrees and an isomorphism in degrees at least three.

Choose a simple-cycle basis $\beta_1,\ldots,\beta_b$ of
$H_1(\Gamma_v;\mathbb Z)$, realized away from a small
neighborhood of $v$, and let $c(k)$ be the component containing
$\beta_k$.  The new second-homology basis consists of the
tori
\[
 T_{i,k}=\alpha_i\times\beta_k.
\]
Base both star particles on the old branch $e_0$.
The star coordinate of $T_{i,k}$ is $\alpha_i[p_{c(k)}]$;
its loop coordinate lies entirely in $B_3\Gamma$.
Let $\sigma_{i,c}\in H^1(B_3\Gamma^+;\mathbb Z)$ be dual
to $\alpha_i[p_c]$ in the new direct summand, and zero on
the old summand and all $y\alpha_j$.
The inclusion of the trimmed graph $\Gamma_v$ into $\Gamma$
is primitive on graph homology.  For example, extend a
spanning forest of this subgraph to a spanning tree of
$\Gamma$.  We can therefore choose
$\lambda_k\in H^1(\Gamma;\mathbb Z)$ with
$\lambda_k(\beta_l)=\delta_{kl}$.
Lemma~\ref{lem:torus-cup-evaluation} gives
\begin{equation}\label{eq:pendant-dual-cups}
 \bigl\langle\sigma_{i,c(k)}\smile\tau(\lambda_k),
                  T_{j,l}\bigr\rangle
       =\delta_{ij}\delta_{kl}.
\end{equation}
Indeed, the trace class kills the star coordinate, and
$\sigma_{i,c(k)}$ kills the old loop coordinate.
These cups also restrict to zero on $B_3\Gamma$, so they
form the entire kernel of degree-two restriction, over
$\mathbb Z$ and over every $R$.

If the old ring is generated in degree one, lift expressions
for its degree-two classes along the surjective restriction
on $H^1$.  Subtracting the lifted cups leaves precisely the
kernel generated by \eqref{eq:pendant-dual-cups}.
In degree three restriction is an isomorphism, so lifting
triple products suffices.  There is no cohomology above
degree three.  Conversely, restriction is an actual
surjective cohomology ring map, and hence preserves
degree-one generation.  The integral splitting
\eqref{eq:pendant-chain-splitting} also proves the assertion
about freeness.
\end{proof}

\begin{lemma}[The tetrahedral block]
\label{lem:three-particle-k4-positive}
\emergencystretch=2em
For every commutative ring $R$ with identity,
$H^*(B_3\mathsf K_4;R)$ is generated in degree one.
Moreover, $H_*(B_3\mathsf K_4;\mathbb Z)$ is free abelian.
\end{lemma}
\begin{proof}
Embed $\mathsf K_4$ in the plane.
For each vertex take the local star and the opposite
triangular face cycle.  By \cite[Proposition~5.30]{ADCK19},
any three of the resulting four loop--star tori form an
integral basis of $H_2(B_3\mathsf K_4;\mathbb Z)$;
the integral homology is free and vanishes in degrees
at least three.
Write these three tori, with star coordinate first, as
$T_j=\alpha_j\times\beta_j$, $1\leq j\leq3$.
The corresponding three face cycles form an integral
basis of $H_1(\mathsf K_4;\mathbb Z)$.

To obtain cups dual to these tori, we need one degree-one class
that takes value one on each suitably oriented local star, together with trace classes
that distinguish the opposite face loops.  Planar braid winding
provides the first class.

Let $\eta\in H^1(B_3\mathsf K_4;\mathbb Z)$ be the planar
braid winding class, obtained from the squared discriminant
\[
 \{z_1,z_2,z_3\}\longmapsto
 \frac{\prod_{r<s}(z_r-z_s)^2}
      {|\prod_{r<s}(z_r-z_s)^2|}\in S^1.
\]
Orient each local star so that $\eta(\alpha_j)=1$.
For the graph classes $\lambda_i$ dual to $\beta_i$, the
trace classes vanish on the star coordinates.
Lemma~\ref{lem:torus-cup-evaluation} therefore gives
\[
 \bigl\langle\eta\smile\tau(\lambda_i),T_j\bigr\rangle
       =\delta_{ij}.
\]
Thus these cups form the dual second-cohomology basis.
Freeness gives the same conclusion over every $R$.
\end{proof}

\begin{theorem}[Three-particle classification]
\label{thm:three-particle-classification}
Let $\Gamma$ be a connected finite graph with at least one
edge, and let $R$ be a nonzero commutative ring with identity.
The following conditions are equivalent:
\begin{enumerate}
 \item $H^*(B_3\Gamma;R)$ is generated in degree one.
 \item $\Gamma$ contains no topological subgraph belonging
       to $\mathscr O_3$.
 \item Every connected component obtained by deleting all
       cut-edges of $\Gamma$ either has a vertex meeting every
       cycle or is homeomorphic to $\mathsf K_4$.
\end{enumerate}
In particular, degree-one generation at three particles is
independent of the nonzero coefficient ring.  When these
conditions hold, $H_*(B_3\Gamma;\mathbb Z)$ is free abelian.
\end{theorem}
\begin{proof}
Theorem~\ref{thm:seven-three-particle-obstructions} gives
$(1)\Rightarrow(2)$, and
Proposition~\ref{prop:three-particle-structure} gives
$(2)\Leftrightarrow(3)$.
Assume (3).  The interval and circle satisfy (1) directly.
Otherwise use the bridge decomposition of
Subsection~\ref{subsec:bridge-gluing}.  If the underlying component
without cut-edges has a feedback point, it remains a feedback
point after restoring the pendant edges, so
Lemma~\ref{lem:three-particle-feedback-positive} applies.
A single-vertex component gives a star and is covered by the
same lemma.  A piece based on $\mathsf K_4$ is a subdivision
of $\mathsf K_4$, possibly with pendant edges.  Apply
Lemma~\ref{lem:three-particle-k4-positive} and subdivision invariance,
followed by Lemma~\ref{lem:three-particle-pendant} for those pendant edges.
Every piece therefore has free integral homology and
degree-one-generated cohomology over every $R$.
Reassemble the bridges using
Lemma~\ref{lem:bridge-cup-generation}.  This proves (1)
and integral freeness, and proves the coefficient-independence
assertion at the same time.
\end{proof}

\begin{corollary}[Minimality of the seven obstructions]
\label{cor:three-particle-minimal-obstructions}
Each member of $\mathscr O_3$ is minimal under connected finite
topological subgraphs for failure of degree-one generation of
$H^*(B_3\Gamma;R)$, for every nonzero commutative ring $R$.
\end{corollary}
\begin{proof}
The seven graphs are pairwise incomparable under topological
containment.  Indeed, $\mathsf{O}_1,\mathsf{O}_2,\mathsf{O}_3$ have cycle rank three, and
$\mathsf{O}_4,\ldots,\mathsf{O}_7$ have cycle rank four.  A proper connected
topological subgraph of a graph without cut-edges has strictly
smaller cycle rank: a missing edge interval lies on a cycle of the host,
and its edge coefficient vanishes on every cycle of the subgraph.
This rules out containment among distinct graphs of the same rank.
The four rank-four graphs have no two disjoint cycles, so they
contain none of the first three either.
Consequently any proper connected finite topological subgraph of
a member of $\mathscr O_3$ avoids the whole family.  Apply
Theorem~\ref{thm:three-particle-classification}.
\end{proof}

\section{The four-particle classification}
\label{sec:four-particle}

We first establish the two obstructions $\mathsf{N}_1=\Theta_3$
and $\mathsf{N}_2$, then prove generation for the remaining
building blocks and assemble them across bridges.

\subsection{Theta subgraphs and cactus obstructions}

\begin{lemma}[Cacti and theta subgraphs]
\label{lem:cactus-theta-free}
A finite connected graph is a cactus if and only if it contains
no subdivision of $\Theta_3$.
\end{lemma}
\begin{proof}
The cycles formed by two pairs of arms in $\Theta_3$ share an
arc, so a cactus cannot contain $\Theta_3$.
Conversely, if two distinct simple cycles meet in at least two
points, one cycle contains an arc whose endpoints lie on the
other and whose interior is disjoint from it.  This arc and the
two arcs between its endpoints in the other cycle form a
subdivision of $\Theta_3$.
\end{proof}

The next choice of a theta subgraph ensures that
Lemma~\ref{lem:integral-coefficient-detector} applies even in a nonplanar ambient graph.

\begin{lemma}[A separating theta arm]\label{lem:separating-theta-arm}
If $\Gamma$ contains a subdivision of $\Theta_3$, it contains
one with branch vertices $u,v$ and an arm $P$ such that, after
exploding $u,v$, the component containing the interior of $P$
contains neither of the other two arms.
\end{lemma}
\begin{proof}
Take a maximal two-connected block containing a theta; it is
not a cycle.  Choose an open ear decomposition of this block,
and let $P$ be its last ear, with endpoints $u,v$.
The preceding union is two-connected, so it contains two
internally disjoint $u$--$v$ paths.  Together with $P$ these
form a theta.  Every internal vertex of $P$ has degree two
within the block.  Moreover, no path outside the block joins
two distinct vertices of it, since such a path would enlarge
the two-connected block.  Hence exploding $u,v$ separates
$P$, together with any attachments to its interior, from the
other two arms.  This also covers a last ear consisting of a
single edge.
\end{proof}

\begin{proposition}[A uniform theta obstruction]
\label{prop:theta-generation-obstruction}
Suppose that $\Gamma$ contains a subdivision of $\Theta_3$.
For every $n\geq4$ and every nonzero commutative ring $R$ with
identity, degree-one products do not span $H^2(B_n\Gamma;R)$.
In particular, $H^*(B_n\Gamma;R)$ is not generated in degree one.
Over a field it is therefore not an exterior face algebra.
\end{proposition}
\begin{proof}
The intended obstruction is a torus whose two coordinate circles
agree up to sign in ambient first homology, forcing all pair cups
to vanish on it.  We obtain these circles from the two stars of a
theta; its separating arm will ensure that the detector still
assigns a unit coefficient to the torus.

Choose a theta as in Lemma~\ref{lem:separating-theta-arm}.
Take disjoint small three-arm stars at $u,v$ in its three
directions, and let $\alpha^u,\alpha^v$ be their star cycles.
Choose an edge segment $e$ in the separating arm $P$, disjoint
from both moving supports.  The stabilized external product
\[
 z_n=e^{n-4}(\alpha^u\times\alpha^v)
       \in H_2(B_n\Gamma;\mathbb Z)
\]
is represented by a torus $f_n:T^2\to B_n\Gamma$.

At each $w\in\{u,v\}$ label the three theta half-edges
$h_1^w,h_2^w,h_3^w$, with $h_1^w$ on $P$, and write
\[
 \alpha^w=(e_1^w-e_3^w)(h_1^w-h_2^w)
           -(e_1^w-e_2^w)(h_1^w-h_3^w).
\]
Use $\xi^w=h_1^w-h_2^w$ in the coefficient detector.
Let $A$ be the component variable of $P$, and $B,C$ the
variables of $e_3^u,e_3^v$.  Then $B,C\ne A$, although
$B=C$ is allowed, and
\[
 D_W(z_n)=A^{n-4}(A-B)(A-C).
\]
The coefficient of $A^{n-2}$ is one.
Lemma~\ref{lem:integral-coefficient-detector} therefore gives $\eta_n$ with $\langle\eta_n,z_n\rangle=1$.

It remains to compare the coordinate circles.  Base each star
loop with both moving particles on its $P$-arm and put the other
$n-4$ particles on the intervening segment.  Transporting the
frozen particles in the complement of the moving star identifies
the two coordinate classes with
$i_*(e^{n-2}\alpha^u)$ and $i_*(e^{n-2}\alpha^v)$, where
$i:\Theta_3\hookrightarrow\Gamma$ denotes the chosen embedding.
The integral theta relation identifies these classes up to sign
\cite[Lemma~5.8(4)]{ADCK19}.  Thus, for some
$\varepsilon\in\{1,-1\}$,
\begin{equation}
 (f_n)_*\gamma^u=\varepsilon(f_n)_*\gamma^v
      \quad\text{in }H_1(B_n\Gamma;\mathbb Z).
 \label{eq:theta-coordinate-dependence}
\end{equation}
Consequently, for the coordinate basis $x,y$ of $H^1(T^2;R)$,
\[
 f_n^*H^1(B_n\Gamma;R)\subseteq R(x+\varepsilon y).
\]
Since $(x+\varepsilon y)^2=0$ in the integral torus ring and over every $R$,
all degree-one pair products evaluate to zero on $z_n$.
The coefficient image of $\eta_n$ evaluates to $1_R\ne0$,
so it cannot be a sum of such products.
\end{proof}

The bound $4$ is optimal: the braid group $\pi_1(B_3\Theta_3)$
is a right-angled Artin group \cite[Section~4.1]{KKP12}.
By asphericity, its cohomology is generated in degree one
over every $R$.

\begin{figure}[htbp]
\centering
\begin{tikzpicture}[line cap=round,line join=round,
 every node/.style={font=\small}]
 \coordinate (u) at (-1,0);
 \coordinate (v) at (1,0);
 \draw[thick] (0,0) ellipse[x radius=1cm,y radius=.7cm];
 \draw[thick] (-2,0)--(u);
 \grape[0]{v}
 \fill (-2,0) circle(2pt) (u) circle(2pt);
 \node[below left] at (u) {$u$};
 \node[below,yshift=-4pt] at (v) {$v$};
 \node[above] at (0,.7) {$a$};
 \node[below] at (0,-.7) {$b$};
 \node[above] at (-1.55,0) {$d$};
 \node[right] at (1.8,0) {$f$};
\end{tikzpicture}
\caption{The cactus $\mathsf{N}_2$: two circles meet at $v$, and a pendant
edge is attached at the distinct point $u$.  The two essential
vertices have valencies three and four.}
\label{fig:cactus-n2}
\end{figure}
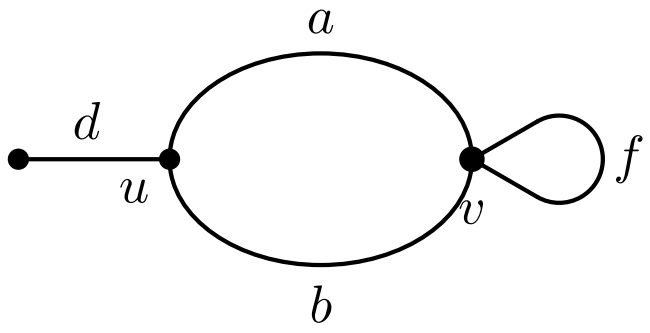

\begin{proposition}[A four-particle cactus obstruction]
\label{prop:cactus-four-particle-obstruction}
Suppose that a finite connected graph $\Gamma$ contains a
topological copy of $\mathsf{N}_2$, depicted in Figure~\ref{fig:cactus-n2}.
For every $n\geq4$ and every nonzero commutative ring $R$ with
identity, degree-one products do not span $H^2(B_n\Gamma;R)$.
In particular, $H^*(B_n\Gamma;R)$ is not generated in degree one.
\end{proposition}

\begin{proof}
If $\Gamma$ contains a theta subgraph, use
Proposition~\ref{prop:theta-generation-obstruction}.
Otherwise $\Gamma$ is a cactus.  We first take $n=4$.
Choose cycles $C,C'$ meeting only at $v$, a point $u\in C\setminus\{v\}$,
and an off-cycle half-edge at $u$ witnessing the copy of $\mathsf{N}_2$.
We will compare one star--loop torus with its fourth particle
parked on the two sides of $u$ along $C$.  Moving the parking
position will leave both coordinate-circle homology classes
unchanged, so pair cups cancel on the difference; after exploding
$u,v$, the two positions remain distinguishable by the detector.

After subdivision, let $a,b$ be the cycle edges at $u$ and $d$ the
chosen off-cycle edge.  In the integral reduced complex put
\[
 x=h_a^u-h_b^u,\qquad y=h_d^u-h_b^u,\qquad
 \alpha=(a-b)y-(d-b)x.
\]
Let $f_+,f_-$ be the two edges of $C'$ incident at $v$.
Let $\beta$ be the loop cycle of $C'$, oriented so that its term at
$v$ is $\xi^v=h_{f_+}^v-h_{f_-}^v$.
The remaining terms of $\beta$ may involve other
essential vertices.  Its support is nevertheless disjoint from a
sufficiently small representative of the star cycle $\alpha$.
Hence
\[
 z=(a-b)(\alpha\times\beta)
\]
is a weight-four integral $2$-cycle.

Put $W=\{u,v\}$.  The two arcs of $C$ cut at $u,v$ belong to distinct
components of $\Gamma_W$: a connection between them outside $C$
would contradict the cactus condition.  Write $A,B$ for their
component variables, so that $\pi_W(a)=A\ne B=\pi_W(b)$.
Use $\xi^u=y$ and $\xi^v$ in the integral coefficient detector,
ordering these two factors as $u,v$.  Only the term of $\beta$ at
$v$ contributes to this coefficient; thus
\[
 D_W(z)=(A-B)^2.
\]
Its $A^2$ coefficient is one.  Lemma~\ref{lem:integral-coefficient-detector}
therefore supplies an integral cocycle $\eta$ with
$\langle\eta,z\rangle=1$, even when $\Gamma$ has further essential
vertices.

It remains to show that every pair cup evaluates trivially on $z$.
Base the star at two points in the interior of $d$, and base the
loop at a point in the interior of an edge $f$ of $C'$.
The tori $a(\alpha\times\beta)$ and $b(\alpha\times\beta)$ have
coordinate-circle classes
\[
 (af\alpha,\;ad^2\beta)
 \quad\text{and}\quad
 (bf\alpha,\;bd^2\beta),
\]
respectively.  These pairs agree in integral $H_1(B_4\Gamma)$.
Indeed, following the path $C\setminus\{u\}$ gives a sum $t$ of
half-edge differences, supported away from $u$, with
$\partial t=a-b$.  Consequently
\[
 \partial(\alpha\times t)=-(a-b)\alpha,
 \qquad
 \partial(x\times\beta)=(a-b)\beta.
\]
Multiplication by $f$ and $d^2$, respectively, gives the required
boundaries.  This argument allows $C$ and $C'$ to pass through any
number of other essential vertices.
By Lemma~\ref{lem:torus-cup-evaluation}, a pair cup on a torus
depends only on its ordered coordinate-circle classes, so all
such cups vanish on their difference $z$.

After changing coefficients to $R$, evaluation on $z$ therefore
descends to the quotient of $H^2$ by degree-one products.  It takes $[\eta]$ to $1_R$,
and the map $r\mapsto r[\eta]$ splits it.
For $n>4$, replace $z$ by $z_n=a^{n-4}z$ and stabilize both
tori in the same way.  Their coordinate classes still agree,
whereas $D_W(z_n)=A^{n-4}(A-B)^2$ has coefficient one on
$A^{n-2}$.  The same argument proves the assertion for every
$n\geq4$.
\end{proof}

Although $H^*(B_4S_0;R)$ is generated in degree one
\cite[Example~2.3]{KKP12}, this does not extend to all cacti at
four particles.  The presentation of $B_4\mathsf{N}_2$ in
\cite[proof of Lemma~2.4, item~(1)]{KLP16} provides another description of this
obstruction; no Massey-product calculation is needed here.

\subsection{Four-particle building blocks}
\label{subsec:four-particle-building-blocks}

We apply Lemma~\ref{lem:bridge-cup-generation} to the pieces in the
four-particle classification.  The remaining cyclic pieces are
generalized sun graphs.

\begin{lemma}[Four particles on a generalized sun]
\label{lem:generalized-sun-four-particles}
Let $\Sigma$ be obtained from a circle by attaching $p_i\geq1$
pendant intervals at each of its distinct vertices $v_i$, for
$1\leq i\leq k$.  Put $s_i=\binom{p_i+1}{2}$.
For every commutative ring $R$ with identity,
$H^*(B_4\Sigma;R)$ is generated in degree one.
More precisely, choose a minimal integral star basis
$\alpha_{i,1},\ldots,\alpha_{i,s_i}$ at each $v_i$.
Then the external products
\[
 \alpha_{i,a}\times\alpha_{j,b},
 \qquad i<j,\quad 1\leq a\leq s_i,\quad 1\leq b\leq s_j,
\]
form an integral basis of $H_2(B_4\Sigma;\mathbb Z)$,
and their dual basis consists of products of degree-one classes.
\end{lemma}

\begin{proof}
We first work over $\mathbb Z$.
To construct cup classes dual to the four-particle star--star tori,
we need integral degree-one classes distinguishing their coordinate
circles.  We first find an integral basis at two particles that
contains the local stars, then use split edge stabilization to
obtain their duals at four particles.

Write $C$ for the unique circle
and $\beta\in H_1(B_1\Sigma;\mathbb Z)$ for its oriented loop class.
Choose pairwise disjoint small star neighborhoods $U_i$ of the
vertices $v_i$, and choose an edge segment $e\subset C$ outside
all the $U_i$.  Subdivision permits us to regard this segment
as an edge.  The standard minimal star basis at $v_i$ has
$s_i$ elements: choose one incident half-edge as a pivot and
take the three-arm stars using that pivot and each pair of the
other $p_i+1$ half-edges.  All these cycles can be supported
inside $U_i$.

We claim that
\begin{equation}
\label{eq:generalized-sun-two-particle-basis}
 \{e\beta\}\cup
 \{\alpha_{i,a}:1\leq i\leq k,\ 1\leq a\leq s_i\}
\end{equation}
is an integral basis of $H_1(B_2\Sigma;\mathbb Z)$.
By \cite[Proposition~5.6]{ADCK19}, this homology group is
generated by minimal star classes and once-stabilized loop
classes.  The O-relation identifies $f\beta$ with $e\beta$
when $f$ lies on $C$.  If $f$ is a pendant edge at $v_i$,
the Q-relation expresses $(f-e)\beta$, up to orientation,
as the star using $f$ and the two directions along $C$;
see \cite[Lemma~5.8(3) and Definition~5.9]{ADCK19}.
Consequently the classes in
\eqref{eq:generalized-sun-two-particle-basis} span integrally.

To count their rank, suppress bivalent vertices and put
$d_i=p_i+1$ and $D=\sum_i d_i=|E(\Sigma)|$.
The Euler-characteristic series of the reduced
Swiatkowski complex is
\[
 \sum_{n\geq0}\chi(B_n\Sigma)t^n
   =\frac{\prod_{i=1}^k(1-d_i t)}{(1-t)^D}.
\]
Its coefficient of $t^2$ is
\[
 \frac{D-\sum_i d_i^2}{2}
   =-\sum_i\binom{d_i}{2}=-\sum_i s_i.
\]
A unicyclic graph has a discrete Morse model with one
deleted edge.  At two particles it has no critical
two-cells: two critical tree edges need four particles,
and a deleted edge together with a critical tree edge
needs three.  This is also the dimension estimate in
\cite[Section~4.2]{KKP12} with one deleted edge.
Thus $B_2\Sigma$ has the homotopy type of a graph, and
\[
 \operatorname{rank}H_1(B_2\Sigma;\mathbb Z)
     =1+\sum_i s_i.
\]
The integral spanning family
\eqref{eq:generalized-sun-two-particle-basis} therefore
has exactly the rank of this free group and is a basis.

By \eqref{eq:edge-polynomial-splitting}, multiplication by $e^2$
is a split injection on homology in each particle weight.  In particular, the classes
\[
 \gamma_{i,a}=e^2\alpha_{i,a}
       \in H_1(B_4\Sigma;\mathbb Z)
\]
admit simultaneous integral dual classes
$\lambda_{i,a}\in H^1(B_4\Sigma;\mathbb Z)$.

Consider the torus
$T_{i,a;j,b}=\alpha_{i,a}\times\alpha_{j,b}$ for $i<j$.
Its coordinate circle moving the star at $v_i$ has ambient
homology class $\gamma_{i,a}$.  To see this, freeze the
other star at any configuration in $U_j$.  The neighborhood
$U_j$ and the edge $e$ lie in the same connected component
of $\Sigma\setminus U_i$: the circle with a small
neighborhood of $v_i$ removed is connected.  Move the two
frozen particles through that component to $e$, while the
active star remains in $U_i$.  This identifies the coordinate
circle with the stabilization $e^2\alpha_{i,a}$.
The other coordinate circle similarly represents
$\gamma_{j,b}$.

Orient the tori according to the vertex order.
The preceding coordinate calculation and
Lemma~\ref{lem:torus-cup-evaluation} give
\begin{equation}
\label{eq:generalized-sun-torus-pairing}
 \left\langle
   \lambda_{i,a}\smile\lambda_{j,b},
   T_{r,c;s,d}\right\rangle
   =\delta_{ir}\delta_{ac}\delta_{js}\delta_{bd}
 \qquad(i<j,\ r<s).
\end{equation}
Thus these star--star tori are integrally independent.
They also span $H_2(B_4\Sigma;\mathbb Z)$:
by \cite[Theorem~1.1 and Definition~3.11]{AnK22}, the second homology of a
planar graph is generated integrally by toric classes and
classes from $\Theta_4$, together with edge stabilization.
Here $\Theta_4$ is the multigraph with two vertices joined by four
parallel edges.  The unicyclic graph $\Sigma$ contains no $\Theta_4$.
Its unique circle meets every possible star center, so
there are no disjoint loop--star or loop--loop products.
At particle weight four, the remaining generators are
precisely external products of two minimal star classes
at distinct vertices.  The chosen local star bases span
all such products.  Equation~\eqref{eq:generalized-sun-torus-pairing}
therefore identifies a basis of $H_2$ and its dual cup basis.

Finally, the same Morse dimension estimate gives a
two-dimensional model for $B_4\Sigma$: a deleted edge
and two critical tree edges need at least five particles.
Its first integral homology is free by the planar
first-homology theorem of \cite[Corollary~3.6]{KP12}; its second integral
homology is free by the basis just constructed, and higher
homology vanishes.  Cohomology therefore commutes with
extension of scalars from $\mathbb Z$ to any $R$, compatibly
with cup products.  This proves the asserted generation
over every $R$.
\end{proof}

\begin{theorem}[The four-particle classification]
\label{thm:four-particle-classification}
Let $\Gamma$ be a finite connected graph with at least one edge.
For every nonzero commutative ring $R$ with identity,
\[
 \begin{gathered}
 H^*(B_4\Gamma;R)\text{ is generated in degree one}
 \\
 \Longleftrightarrow\quad
 \Gamma\text{ contains neither }\mathsf{N}_1\text{ nor }\mathsf{N}_2
 \text{ as a topological subgraph}.
 \end{gathered}
\]
If an obstruction is present, degree-one products do not span
$H^2(B_4\Gamma;R)$.  If neither is present, integral homology
is free in every degree and every particle weight at most four.
\end{theorem}
\begin{proof}
The two negative directions are
Proposition~\ref{prop:theta-generation-obstruction} and
Proposition~\ref{prop:cactus-four-particle-obstruction}.
Suppose now that neither $\mathsf{N}_1$ nor $\mathsf{N}_2$ occurs.
By Lemma~\ref{lem:cactus-theta-free}, the absence of
$\mathsf{N}_1=\Theta_3$ says that $\Gamma$ is a cactus.
If two circles meet at a vertex $v$, neither can have another
essential vertex $u$: the other circle at $v$ and a short
off-circle arm at $u$ would form $\mathsf{N}_2$.

The interval and circle have configuration spaces homotopy
equivalent to a point and a circle, respectively, so handle
them separately.  Otherwise take the bridge decomposition of
Subsection~\ref{subsec:bridge-gluing}.  In a piece with several cycles,
the cyclic part is connected through shared vertices.  The preceding
restriction forces the meeting points along any chain of circles
to coincide; otherwise an intermediate circle would have two
essential vertices.  Thus a piece containing several
cycles is a bouquet at a single vertex with pendant edges;
it is an elementary bunch of grapes.  A piece containing just
one cycle is a generalized sun, and an acyclic piece is a star,
also an elementary bunch of grapes.  These are exactly the
four-particle pieces listed in Table~\ref{tab:cup-generation-classification}.

For generalized suns, Lemma~\ref{lem:generalized-sun-four-particles}
gives integral freeness and cup generation over every $R$.
The other pieces have free integral homology concentrated in
degrees zero and one.  Indeed, after suppressing bivalent vertices,
each has just one nontrivial reduced local factor, so its complex
is concentrated in these degrees and its first homology is a
subgroup of a free abelian chain group.  Applying
Lemma~\ref{lem:bridge-cup-generation} repeatedly gives both
integral freeness and cup generation for $B_4\Gamma$.
The splitting \eqref{eq:edge-polynomial-splitting} gives
freeness in all smaller particle weights as well.
\end{proof}

The obstruction set $\{\mathsf{N}_1,\mathsf{N}_2\}$ is irredundant: $\mathsf{N}_2$ is a
cactus and hence contains no $\mathsf{N}_1$, while the trivalent graph
$\mathsf{N}_1$ cannot contain the four-valent vertex of $\mathsf{N}_2$.

\section{Cup generation and explicit bases for bunches of grapes}
\label{sec:cup-generation}
\label{sec:he-basis}

The bridge-gluing lemma gives a short proof of generation for
bunches of grapes at every particle number.  We give this proof
first; it supplies the positive direction of the classification
for five or more particles.

\begin{theorem}[Cup generation by bridge gluing]
\label{thm:cup-generation}
For every bunch of grapes $\Gamma$, every $n\geq1$, and every
nonzero commutative ring $R$ with identity, the algebra
$H^*(B_n\Gamma;R)$ is generated by its unit and $H^1(B_n\Gamma;R)$.
Moreover, $H_*(B_n\Gamma;\mathbb Z)$ is free abelian.
\end{theorem}
\begin{proof}
Fix $n$.  An elementary bunch of grapes has only one nontrivial
vertex factor in its reduced Swiatkowski complex.  In weight $n$
this is a finite free integral complex concentrated in degrees zero
and one.  Its first homology is a subgroup of a free abelian group,
and its zeroth homology is $\mathbb Z$, since the unordered
configuration space is connected.  Thus its integral homology is
free and vanishes above degree one.  Universal coefficients give
the same vanishing for cohomology over every $R$, so generation
holds for each elementary piece.  The interval and circle satisfy
these assertions directly.

If $\Gamma$ has at least two essential vertices, cutting its
bridges gives elementary bunches of grapes: the remaining stem
edges at each essential vertex are pendant, and its loops stay
attached there.  Reassemble these pieces along their paired cut
leaves.  Lemma~\ref{lem:bridge-cup-generation} preserves integral
freeness and degree-one generation at each gluing step, proving
both assertions for $\Gamma$.
\end{proof}

The remaining subsections give an explicit description of the
generators in terms of An--Kim's HE cycles.  We compute the
coordinate circles of these tori and select products of degree-one
HE duals whose evaluation matrix is triangular with unit diagonal.
The resulting cup-monomial bases are the content of
Theorem~\ref{thm:he-cup-basis}.  The local orders, straightening,
and recovery arguments below serve this explicit construction.

\subsection{Local graphs and loop--star cycles}

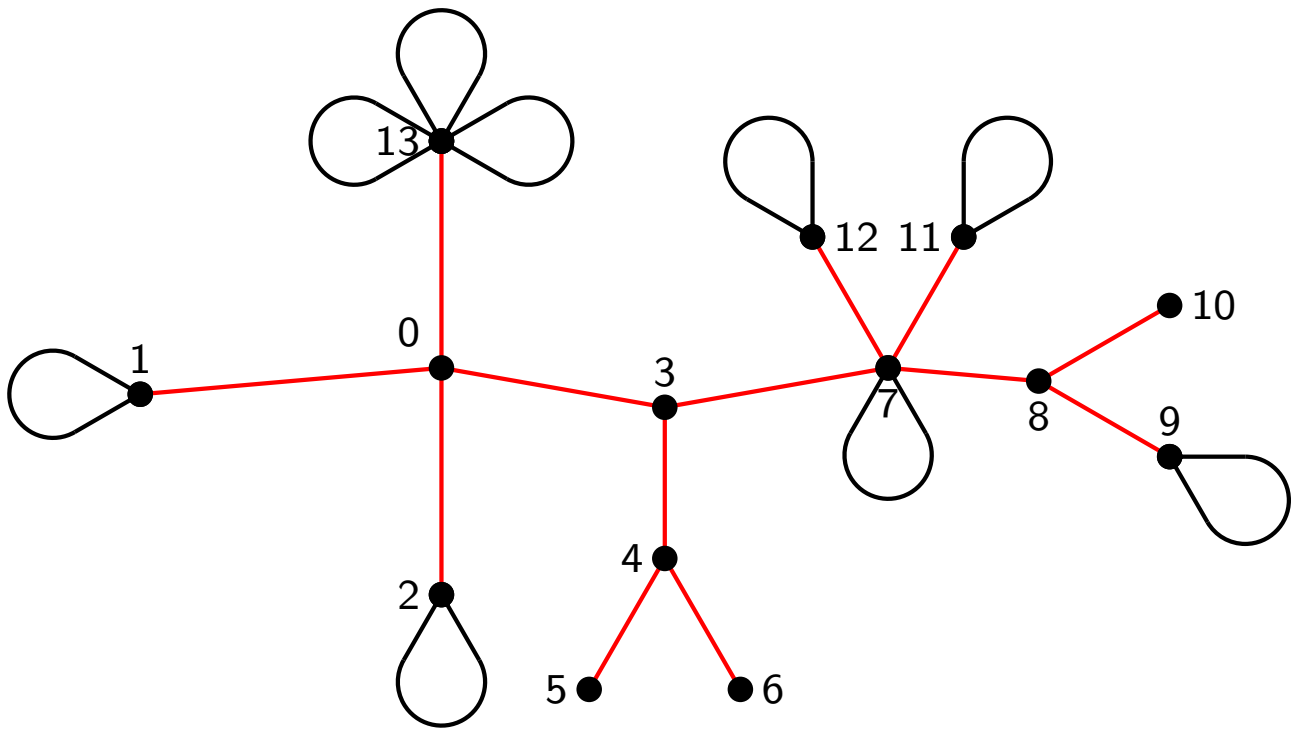
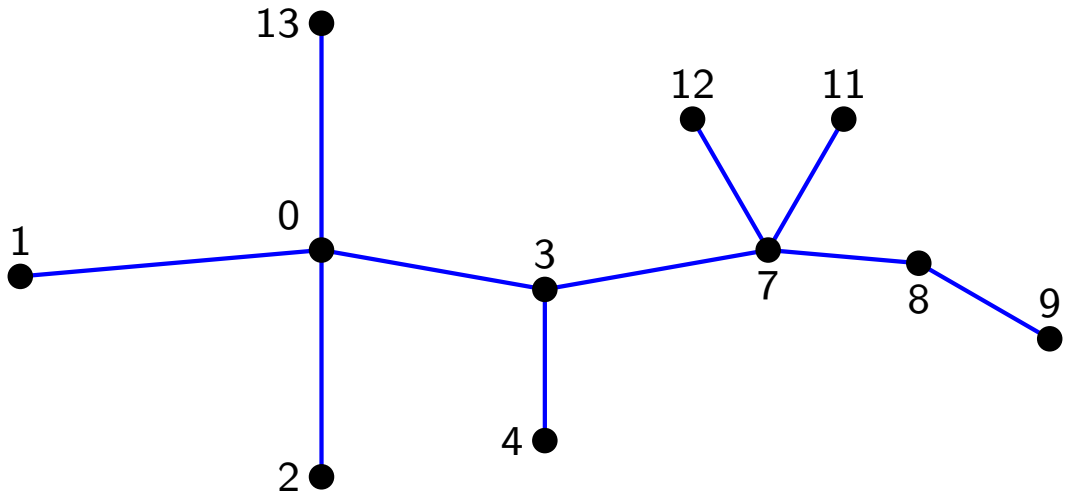
\begin{figure}
\centering
\begin{subfigure}{.95\textwidth}
\centering
\begin{tikzpicture}[baseline=-.5ex]
%\draw[thick,red] (0,0) node (A) {} -- ++(5:2) node(B) {} -- +(0,1.5) node (C) {} +(0,0) -- +(0,-1.5) node(D) {} +(0,0) -- ++(-10:1.5) node(E) {} -- ++(10:1.5) node(F) {} -- +(120:1) node(G) {} +(0,0) -- +(60:1) node(H) {} +(0,0) -- ++(-5:1) node(I) {} -- +(30:1) node(J) {} +(0,0) -- +(-30:1) node(K) {};
%\draw[thick, red] (E.center) -- ++(0,-1) -- +(-60:1) +(0,0) -- +(-120:1);
\draw[thick,red] (0,0) node (A) {} node[black,above] {\(\scriptstyle\mathsf{1}\)} -- ++(5:2) node(B) {} node[black,above left] {\(\scriptstyle\mathsf{0}\)} -- +(0,1.5) node (C) {} node[black,left] {\(\scriptstyle\mathsf{13}\)} +(0,0) -- +(0,-1.5) node(D) {} node[black,left] {\(\scriptstyle\mathsf{2}\)} +(0,0) -- ++(-10:1.5) node(E) {} node[black,above] {\(\scriptstyle\mathsf{3}\)} -- ++(10:1.5) node(F) {} node[black,below] {\(\scriptstyle\mathsf{7}\)} -- +(120:1) node(G) {} node[black,right] {\(\scriptstyle\mathsf{12}\)} +(0,0) -- +(60:1)  node(H) {} node[black,left] {\(\scriptstyle\mathsf{11}\)} +(0,0) -- ++(-5:1) node(I) {} node[black,below] {\(\scriptstyle\mathsf{8}\)} -- +(30:1) node(J) {} node[black,right] {\(\scriptstyle\mathsf{10}\)} +(0,0) -- +(-30:1) node(K) {} node[black,above] {\(\scriptstyle\mathsf{9}\)};
\draw[thick, red] (E.center) -- ++(0,-1) node[black,left] {\(\scriptstyle\mathsf{4}\)} -- +(-60:1) node[black,right] {\(\scriptstyle\mathsf{6}\)} +(0,0) -- +(-120:1) node[black,left] {\(\scriptstyle\mathsf{5}\)};
\draw[thick,fill] (0,0) circle (2pt) ++(5:2) circle(2pt) +(0,1.5) circle (2pt) +(0,0) +(0,-1.5) circle (2pt) +(0,0) ++(-10:1.5) circle(2pt) ++(10:1.5) circle(2pt) +(120:1) circle(2pt) +(0,0) +(60:1) circle (2pt) +(0,0) ++(-5:1) circle (2pt) +(30:1) circle(2pt) +(0,0) +(-30:1) circle (2pt);
\draw[thick, fill] (E.center) ++(0,-1) circle (2pt) +(-60:1) circle (2pt) +(0,0) +(-120:1) circle (2pt);
\grape[180]{A}
\grape[0]{C} \grape[90]{C} \grape[180]{C}
\grape[-90]{D}
\grape[-90]{F}
\grape[120]{G}
\grape[60]{H}
\grape[-30]{K}
\end{tikzpicture}
\caption{$\Gamma$}
\end{subfigure}
\par\medskip
\begin{subfigure}{.95\textwidth}
\centering
\begin{tikzpicture}[baseline=-.5ex]
\draw[thick,blue] (0,0) node (A) {} node[black,above] {\(\scriptstyle\mathsf{1}\)} -- ++(5:2) node(B) {} node[black,above left] {\(\scriptstyle\mathsf{0}\)} -- +(0,1.5) node (C) {} node[black,left] {\(\scriptstyle\mathsf{13}\)} +(0,0) -- +(0,-1.5) node(D) {} node[black,left] {\(\scriptstyle\mathsf{2}\)} +(0,0) -- ++(-10:1.5) node(E) {} node[black,above] {\(\scriptstyle\mathsf{3}\)} -- ++(10:1.5) node(F) {} node[black,below] {\(\scriptstyle\mathsf{7}\)} -- +(120:1) node(G) {} node[black,above] {\(\scriptstyle\mathsf{12}\)} +(0,0) -- +(60:1) node(H) {} node[black,above] {\(\scriptstyle\mathsf{11}\)} +(0,0) -- ++(-5:1) node(I) {} node[black,below] {\(\scriptstyle\mathsf{8}\)} -- +(-30:1) node[black,above] {\(\scriptstyle\mathsf{9}\)};
\draw[thick, blue] (E.center) -- ++(0,-1) node[black,left] {\(\scriptstyle\mathsf{4}\)};
\draw[thick,fill] (0,0) circle (2pt) ++(5:2) circle(2pt) +(0,1.5) circle (2pt) +(0,0) +(0,-1.5) circle (2pt) +(0,0) ++(-10:1.5) circle(2pt) ++(10:1.5) circle(2pt) +(120:1) circle(2pt) +(0,0) +(60:1) circle (2pt) +(0,0) ++(-5:1) circle (2pt) +(0,0) +(-30:1) circle (2pt);
\draw[thick, fill] (E.center) ++(0,-1) circle (2pt);
\end{tikzpicture}
\caption{$\sfT_\core$}
\end{subfigure}
\caption{A bunch of grapes $\Gamma$, with its stem shown in red,
and its essential core $\sfT_\core$, shown in blue.}
\label{figure:example of a bunch of grapes}
\end{figure}

Write $\Gamma=(\sfT,\ell)$ for a bunch of grapes, with stem $\sfT$
and $\ell^v$ loops at $v$.  We use the reduced graph models specified
in the Introduction.  In particular, a bivalent stem vertex
carrying a loop is essential in $\Gamma$ and is retained.
Put
\[
 m^v=\deg_\sfT(v),\qquad q^v=m^v+\ell^v.
\]
There are $q^v$ distinct incident edges, but $m^v+2\ell^v$
incident half-edges.  For at least two essential vertices,
the \emph{essential core} $\sfT_\core$ is the minimal subtree connecting them,
with inessential bivalent subdivisions suppressed.
With one essential vertex, the core is that single vertex; with
none, it is empty.  Thus
\[
 V(\sfT_\core)=V^{\mathrm{ess}}(\Gamma).
\]
A vertex of degree two in $\sfT_\core$ is retained whenever it is
essential in the full graph $\Gamma$.
Figure~\ref{figure:example of a bunch of grapes} shows a bunch
of grapes and its essential core.

Recall that a bunch of grapes $\Gamma$ is \emph{elementary}
if it has exactly one essential vertex $v$.
Its stem is the star $\mathsf{K}_{1,m^v}$, and its homeomorphism type is
determined by the number $\ell^v$ of loops and the number
$m^v$ of pendant edges.
Thus $\Gamma$ is elementary precisely when its essential
core consists of a single vertex.
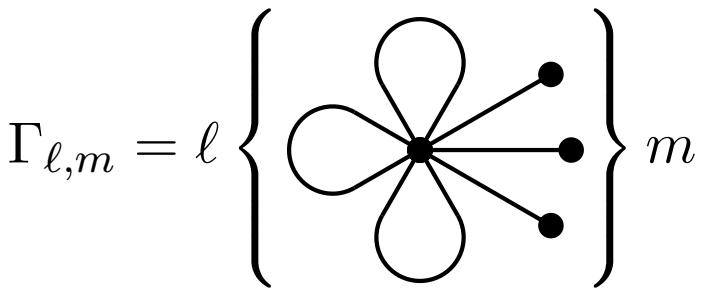
\begin{figure}[ht]
\[
\Gamma_{\ell,m}=\ell\left\{\begin{tikzpicture}[baseline=-.5ex]
\draw[thick,fill] (0,0) circle (2pt) node (X) {} -- (0:1) circle (2pt) (0,0) -- (30:1) circle (2pt) (0,0) -- (-30:1) circle (2pt);
\grape[90]{X}
\grape[180]{X}
\grape[270]{X}
\end{tikzpicture}
\right\}m
\]
\caption{An elementary bunch of grapes \(\Gamma_{\ell,m}\).}
\label{figure:elementary}
\end{figure}

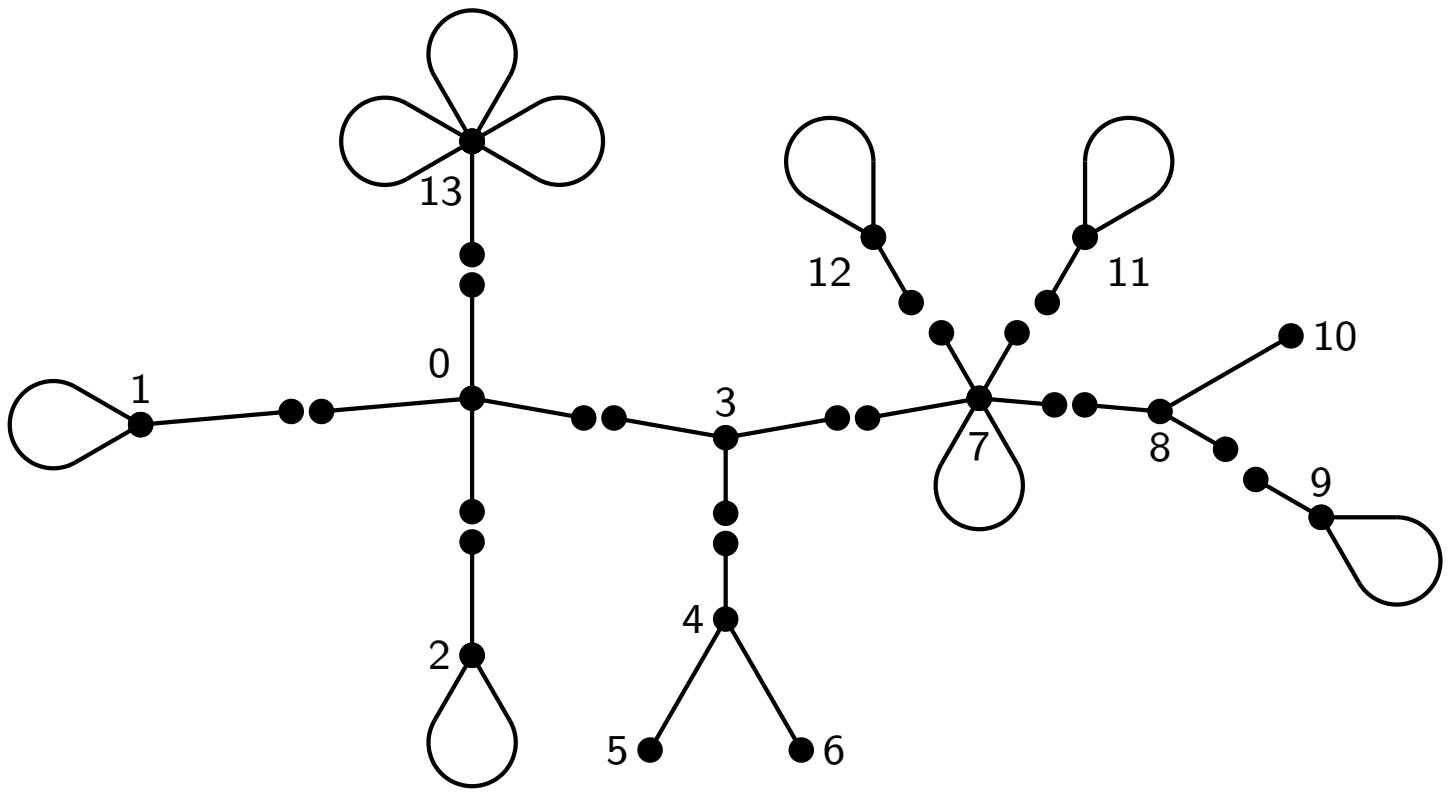
\begin{figure}
\[
\begin{tikzpicture}[baseline=-.5ex]
\draw[thick,fill] (0,0) circle (2pt) node (A) {} node[above] {\(\scriptstyle\mathsf{1}\)} -- ++(5:1) circle (2pt);
\grape[180]{A}
\begin{scope}[xshift=0.2cm]
	\draw[thick,fill] (0,0) +(5:1) circle (2pt) -- ++(5:2) circle(2pt) node(B) {} node[above left] {\(\scriptstyle\mathsf{0}\)} -- +(0,0.75) circle (2pt) +(0,0) -- +(0,-0.75) circle (2pt) +(0,0) -- ++(-10:0.75) circle (2pt);

	\begin{scope}[yshift=0.2cm]
		\draw[thick,fill] (0,0) ++(5:2) +(0,0.75) circle (2pt) -- +(0,1.5) circle (2pt) node (C) {} node[below=2ex, left=-.5ex] {\(\scriptstyle\mathsf{13}\)};
		\grape[0]{C} \grape[90]{C} \grape[180]{C}
	\end{scope}

	\begin{scope}[yshift=-0.2cm]
		\draw[thick,fill] (0,0) ++(5:2) +(0,-0.75) circle (2pt) -- +(0,-1.5) circle (2pt) node (D) {} node[left] {\(\scriptstyle\mathsf{2}\)};
		\grape[-90]{D}
	\end{scope}

	\begin{scope}[xshift=0.2cm]
		\draw[thick,fill] (0,0) ++(5:2) ++(-10:0.75) circle (2pt) -- ++(-10:0.75) circle(2pt) node(E) {} node[above] {\(\scriptstyle\mathsf{3}\)} -- +(10:0.75) circle (2pt) +(0,0) -- +(0,-0.5) circle (2pt);

		\begin{scope}[yshift=-0.2cm]
			\draw[thick,fill] (0,0) ++(5:2) ++(-10:1.5) ++(0,-0.5) circle (2pt) -- ++(0,-0.5) circle (2pt) node[left] {\(\scriptstyle\mathsf{4}\)} -- +(-60:0.5) +(0,0) -- +(-120:0.5);

			\begin{scope}[yshift=0cm]
				\draw[thick,fill] (0,0) ++(5:2) ++(-10:1.5) ++(0,-1) +(-120:0.5) -- +(-120:1) circle (2pt) node[left] {\(\scriptstyle\mathsf{5}\)} +(-60:0.5) -- +(-60:1) circle (2pt) node[right] {\(\scriptstyle\mathsf{6}\)};
			\end{scope}
		\end{scope}

		\begin{scope}[xshift=0.2cm]
			\draw[thick,fill] (0,0) ++(5:2) ++(-10:1.5) ++(10:0.75) circle(2pt) -- ++(10:0.75) circle(2pt) node(F) {} node[below=0.5ex] {\(\scriptstyle\mathsf{7}\)} -- +(120:0.5) circle (2pt) +(0,0) -- +(60:0.5) circle (2pt) +(0,0) -- +(-5:0.5) circle (2pt);
			\grape[-90]{F}

			\begin{scope}[xshift=-0.2cm, yshift=0.2cm]
				\draw[thick,fill] (0,0) ++(5:2) ++(-10:1.5) ++(10:1.5) +(120:0.5) circle (2pt) -- +(120:1) circle (2pt) node(G) {} node[below left] {\(\scriptstyle\mathsf{12}\)};
				\grape[120]{G}
			\end{scope}
			\begin{scope}[xshift=0.2cm, yshift=0.2cm]
				\draw[thick,fill] (0,0) ++(5:2) ++(-10:1.5) ++(10:1.5) +(60:0.5) circle (2pt) -- +(60:1) circle (2pt) node(H) {} node[below right] {\(\scriptstyle\mathsf{11}\)};
				\grape[60]{H}
			\end{scope}

			\begin{scope}[xshift=0.2cm]
				\draw[thick,fill] (0,0) ++(5:2) ++(-10:1.5) ++(10:1.5) ++(-5:0.5) circle (2pt) -- ++(-5:0.5) circle (2pt) node(I) {} node[below] {\(\scriptstyle\mathsf{8}\)} -- +(30:0.5) +(0,0) -- +(-30:0.5) circle (2pt);

				\begin{scope}[xshift=0cm]
					\draw[thick,fill] (0,0) ++(5:2) ++(-10:1.5) ++(10:1.5) ++(-5:1) +(30:0.5) -- +(30:1) circle (2pt) node[right] {\(\scriptstyle\mathsf{10}\)};
				\end{scope}
				\begin{scope}[xshift=0.2cm,yshift=-.2cm]
					\draw[thick,fill] (0,0) ++(5:2) ++(-10:1.5) ++(10:1.5) ++(-5:1) +(-30:0.5) circle (2pt) -- +(-30:1) circle (2pt) node(K) {} node[above] {\(\scriptstyle\mathsf{9}\)};
					\grape[-30]{K}
				\end{scope}
			\end{scope}
		\end{scope}
	\end{scope}
\end{scope}

\end{tikzpicture}
\]
\caption{The decomposition of $\Gamma$ along its essential core.}
\label{figure:decomposion along the stem}
\end{figure}

Suppose that $\Gamma=(\sfT,\ell)$ has at least two essential vertices.
Its bridges are exactly the edges of $\sfT_\core$.
Apply the bridge decomposition of Subsection~\ref{subsec:bridge-gluing}.
Each piece contains a unique essential vertex $v$ and is called
the \emph{local graph} of $\Gamma$ at $v$, denoted by $\Gamma^v$.
It is isomorphic to $\Gamma_{\ell^v,m^v}$.
Figure~\ref{figure:decomposion along the stem} shows these local graphs
for the bunch of grapes in Figure~\ref{figure:example of a bunch of grapes},
with the two copies of each cut vertex separated.

\subsubsection{Local loop and star cycles}
Assume that the local graph \(\Gamma^v\) has a nonloop edge and choose
it as pivot.  Write its distinct edges as
$e_0^v,\ldots,e_{q^v-1}^v$, with pivot $e_0^v$, and choose a
half-edge $h_i^v$ over each $e_i^v$.  For a loop let $h_i'^v$
be its other half-edge.  In the reduced complex,
\[
 \beta_i^v=h_i^v-h_i'^v,\qquad
 \partial(h_i^v-h_0^v)=e_i^v-e_0^v.
\]
The loop cycle $\beta_i^v$ has particle weight one.
For $0<r<s<q^v$, put
\begin{equation}
 \alpha_{rs}^v=(e_r^v-e_s^v)h_0^v+(e_s^v-e_0^v)h_r^v+(e_0^v-e_r^v)h_s^v.
 \label{eq:star-cycle}
\end{equation}
The pivot index is suppressed in $\alpha_{rs}$: its three
arms are $0,r,s$.  This is a weight-two cycle.  Geometrically it exchanges
two particles in the three arms selected by $h_0^v,h_r^v,h_s^v$.
The loop and star representatives agree with the
constructions in \cite[Sections~6.1--6.2]{AK}.
Signs are fixed by these formulas and disappear over $\F_2$.

For the local edge set $E^v=\{e_0^v,\ldots,e_{q^v-1}^v\}$, write
$\F[E^v]=\F[e_0^v,\ldots,e_{q^v-1}^v]$.
Splitting off the loop differences in the reduced local
complex gives
\begin{equation}
 \bigoplus_{n\geq0}H_1(B_n\Gamma^v;\F)
 \cong \F[E^v]^{\ell^v}[1]\oplus
 \ker\left(\F[E^v]^{q^v-1}[1]
        \xrightarrow{\ (e_i^v-e_0^v)_i\ }\F[E^v]\right).
 \label{eq:local-module}
\end{equation}
Here $[1]$ records particle weight one.
The second summand is generated by the stars, with
Koszul X-relations.
Bouquets, for which the stem has no edge, use the
separate convention of \cite[Appendix~A]{AK}; they have
no homology above degree one.

\subsection{Planar orders and HE configurations}
\label{subsec:he-configurations}

We now make the extra choices needed to select An--Kim's
half-edge basis.  The root assigns each selected stem edge to a
unique supporting vertex, and the local orders select a normal
form for stabilized stars.  These choices will let us recover a
global configuration from its coordinate classes in
Lemma~\ref{lem:he-recovery}.

\subsubsection{Root and ordering conventions}
Suppose the stem has an edge. An \emph{oriented root}
is an incident pair $(v_0,e_0)$ consisting of a vertex
and an edge of the reduced stem \cite[Section~5.2]{AK}.
At each essential vertex $v\ne v_0$, the pivot is the
first edge of the path from $v$ to $v_0$; if $v_0$ is
essential, its pivot is $e_0$.
One convenient choice is to take $v_0$ to be a leaf
of the stem. Exchanging the endpoints of $e_0$ as root
vertex leaves all pivot edges unchanged.
The case with no essential vertex needs no HE cycles.

\begin{figure}[ht]
\centering
\[
\Gamma^v=\begin{tikzpicture}[scale=.95, every node/.style={font=\small},baseline=-.5ex]
  % The counterclockwise order starts with the blue nonloop pivot.
  \draw[thick,blue] (0,0)--(-60:1.8);
  \draw[thick] (0,0)--(0:1.8) (0,0)--(180:1.8);
  \draw[thick] (0,0)--(60:.9)
    arc[start angle=-30,end angle=210,radius={.9/sqrt(3)}]--cycle;
  \draw[line width=2.6pt,gray] (0,0)--(-60:.75)
    (0,0)--(0:.75) (0,0)--(60:.75)
    (0,0)--(120:.75) (0,0)--(180:.75);
  \fill (0,0) circle(2pt);
  \fill (0:1.8) circle(2pt) (180:1.8) circle(2pt);
  \fill[blue] (-60:1.8) circle(2pt);
  \node[right] at (-60:1.8) {$*$};
  \node[right,blue] at (-60:1.35) {$e_0^v$};
  \node[above] at (0:1.5) {$e_1^v$};
  \node[above] at (90:{2.7/sqrt(3)}) {$e_2^v$};
  \node[above] at (180:1.5) {$e_3^v$};
  \node[left] at (-60:.8) {$h_0^v$};
  \node[below] at (0:.82) {$h_1^v$};
  \node[right] at (60:.8) {$h_2^v$};
  \node[left] at (120:.8) {$h_2'^v$};
  \node[below] at (180:.82) {$h_3^v$};
  % Center the counterclockwise direction marker at v.
  \draw[->,gray,thick] (-45:.30)
    arc[start angle=-45,end angle=255,radius=.30];
%  \node[align=center,anchor=north,text width=10cm] at (0,-1.95)
%    {$h_0^v<h_1^v<h_2^v<h_2'^v<h_3^v$ \qquad $e_0^v<e_1^v<e_2^v<e_3^v$\\[5pt]
%     The consecutive pair $h_2^v,h_2'^v$ forms the single loop block $e_2^v$.};
\end{tikzpicture}
\]
\caption{The local planar order on $\Gamma^v$, with one loop
and three nonloop arms.  Read the gray half-edges counterclockwise
from the blue pivot $e_0$, then identify the two half-edges of the
loop to obtain the distinct-edge order.
%This is the drawing
%convention of \cite[Section~5.1]{AK}, with indices starting at zero.
}
\label{fig:he-planar-order}
\end{figure}
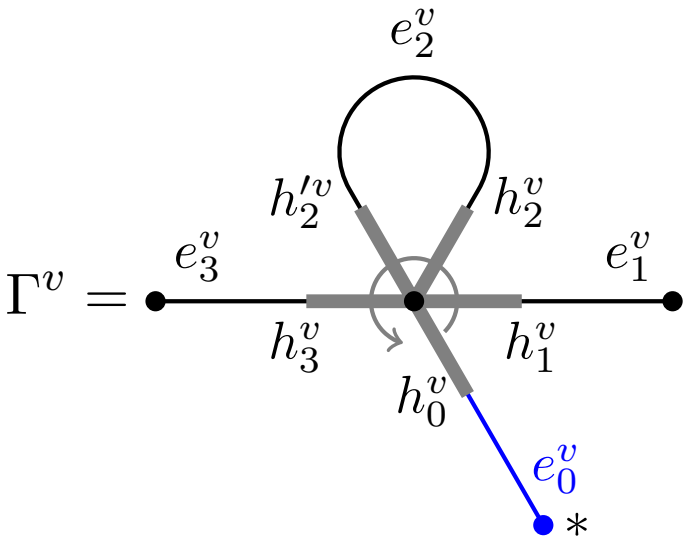

Fix a planar embedding with the following local
conventions \cite[Section~5.1]{AK}.
Begin at the nonloop pivot and read incident half-edges
counterclockwise.  The two half-edges of every loop
are consecutive, its first half-edge $h_i^v$ preceding
its second $h_i'^v$.  Collapsing each such pair to one
block gives the distinct-edge order
\[
 e_0^v<e_1^v<\cdots<e_{q^v-1}^v.
\]
Loop blocks may be interleaved with nonloop directions.
A rooted tree admits arbitrary local
orders of its outgoing branches, and each loop can
be placed in a small disjoint sector.  For a global order, use
first visits in the counterclockwise contour traversal
of the rooted stem, then order local edges by their
indices, as in \cite[Remark~5.7]{AK}.
The superscript $v$ is omitted in local calculations;
the local pivot $e_0^v$ is not generally the fixed
global stabilization edge $e_0$.
These choices label the basis representatives and
orient their tori; the cup ring is independent of them.
Figure~\ref{fig:he-planar-order} illustrates the two local orders.

\subsubsection{Local HE and standard HE configurations}
We use indices starting at zero; the pivot is indexed
by one in \cite{AK}.
For $\mathbf{a}^v=(a_0^v,\ldots,a_{q^v-1}^v)\in\N^{q^v}$, write
$|\mathbf{a}^v|=\sum_ia_i^v$, $e^{\mathbf{a}^v}=\prod_i e_i^{a_i^v}$, and let
$\mathbf{1}_i^v$ be the $i$th unit vector.
We denote by \(E^v(\mathbf{a}^v)\) the subset of edges \(E^v\) chosen by \(\mathbf{a}^v\)
\[
E^v(\mathbf{a}^v) = \{e_j^v\in E^v: a_j^v>0\}\subset E^v.
\]

\begin{definition}[Local HE and SHE data]
\label{def:local-he}
A local HE configuration of weight $n$ is a marked
half-edge \(h_r^v\) or \(h_r'^v\) together with $\mathbf{a}^v$, where $|\mathbf{a}^v|=n$, of one
of the following types.
\begin{enumerate}
\item A type-one marker is $h_r^v$, where $r>0$,
$a_r^v>0$, and there is an occupied index $s>r$.
It selects $s=\min\{j>r:a_j^v>0\}$.
\item A type-two marker is $h_r'^v$ on a loop,
where $r>0$ and $a_r^v>0$.
\end{enumerate}
The configuration is \emph{standard}, abbreviated SHE,
if $a_0^v=0$ and $a_i^v\in\{0,1\}$ for $i>0$.
\end{definition}

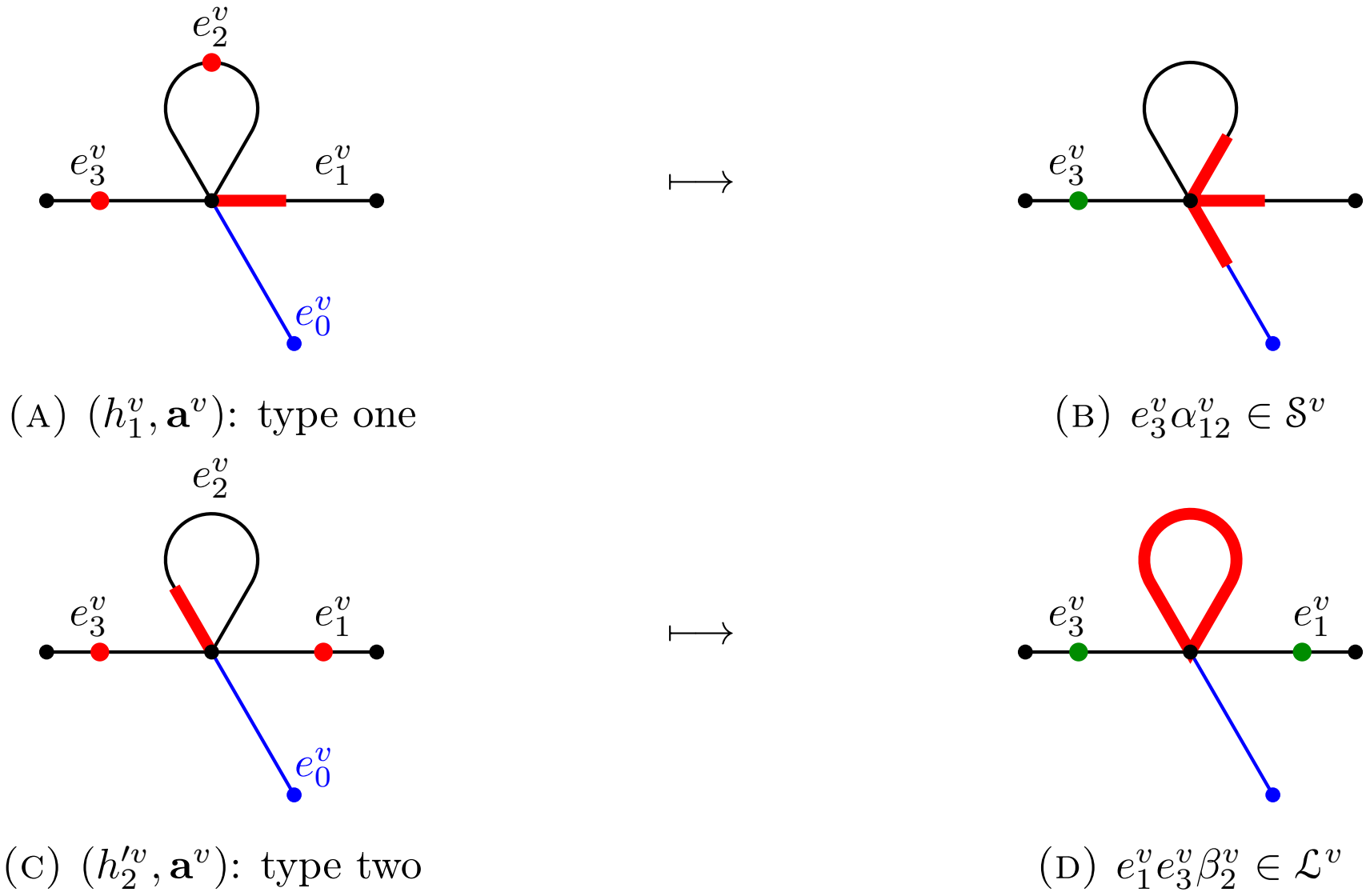
\begin{figure}[htbp]
\centering
\begin{subfigure}[t]{.44\textwidth}
\centering
\begin{tikzpicture}[scale=.88, every node/.style={font=\small},
  baseline=(current bounding box.north)]
  \path[use as bounding box] (-1.85,-1.55) rectangle (1.85,1.75);
    \draw[thick,blue] (0,0)--(-60:1.55);
    \draw[thick] (0,0)--(0:1.55) (0,0)--(180:1.55);
    \draw[thick] (0,0)--(60:.75)
      arc[start angle=-30,end angle=210,radius={.75/sqrt(3)}]--cycle;
    \draw[line width=2.8pt,red] (0,0)--(0:.7);
    \fill (0,0) circle(2pt) (0:1.55) circle(2pt) (180:1.55) circle(2pt);
    \fill[blue] (-60:1.55) circle(2pt);
    \fill[red] (90:{2.25/sqrt(3)}) circle(2.5pt)
      (180:1.05) circle(2.5pt);
    \node[above] at (0:1.15) {$e_1^v$};
    \node[above] at (90:{2.25/sqrt(3)}) {$e_2^v$};
    \node[above] at (180:1.15) {$e_3^v$};
    \node[right,blue] at (-60:1.25) {$e_0^v$};
\end{tikzpicture}
\caption{$(h_1^v,\mathbf{a}^v)$: type one}
\end{subfigure}%
\begin{minipage}[t]{.08\textwidth}
\centering
\begin{tikzpicture}[scale=.88, every node/.style={font=\small},
  baseline=(current bounding box.north)]
  \path[use as bounding box] (-.4,-1.55) rectangle (.4,1.75);
  \node at (0,.15) {$\longmapsto$};
\end{tikzpicture}
\end{minipage}%
\begin{subfigure}[t]{.44\textwidth}
\centering
\begin{tikzpicture}[scale=.88, every node/.style={font=\small},
  baseline=(current bounding box.north)]
  \path[use as bounding box] (-1.85,-1.55) rectangle (1.85,1.75);
    \draw[thick,blue] (0,0)--(-60:1.55);
    \draw[thick] (0,0)--(0:1.55) (0,0)--(180:1.55);
    \draw[thick] (0,0)--(60:.75)
      arc[start angle=-30,end angle=210,radius={.75/sqrt(3)}]--cycle;
    \draw[line width=2.8pt,red] (0,0)--(-60:.7)
      (0,0)--(0:.7) (0,0)--(60:.7);
    \fill (0,0) circle(2pt) (0:1.55) circle(2pt) (180:1.55) circle(2pt);
    \fill[blue] (-60:1.55) circle(2pt);
    \fill[green!55!black] (180:1.05) circle(2.5pt);
    \node[above] at (180:1.15) {$e_3^v$};
\end{tikzpicture}
\caption{$e_3^v\alpha_{12}^v\in\mathscr{S}^v$}
\end{subfigure}
\par\medskip
\begin{subfigure}[t]{.44\textwidth}
\centering
\begin{tikzpicture}[scale=.88, every node/.style={font=\small},
  baseline=(current bounding box.north)]
  \path[use as bounding box] (-1.85,-1.55) rectangle (1.85,1.75);
    \draw[thick,blue] (0,0)--(-60:1.55);
    \draw[thick] (0,0)--(0:1.55) (0,0)--(180:1.55);
    \draw[thick] (0,0)--(60:.75)
      arc[start angle=-30,end angle=210,radius={.75/sqrt(3)}]--cycle;
    \draw[line width=2.8pt,red] (0,0)--(120:.7);
    \fill (0,0) circle(2pt) (0:1.55) circle(2pt) (180:1.55) circle(2pt);
    \fill[blue] (-60:1.55) circle(2pt);
    \fill[red] (0:1.05) circle(2.5pt) (180:1.05) circle(2.5pt);
    \node[above] at (0:1.15) {$e_1^v$};
    \node[above] at (90:{2.25/sqrt(3)}) {$e_2^v$};
    \node[above] at (180:1.15) {$e_3^v$};
    \node[right,blue] at (-60:1.25) {$e_0^v$};
\end{tikzpicture}
\caption{$(h_2'^v,\mathbf{a}^v)$: type two}
\end{subfigure}%
\begin{minipage}[t]{.08\textwidth}
\centering
\begin{tikzpicture}[scale=.88, every node/.style={font=\small},
  baseline=(current bounding box.north)]
  \path[use as bounding box] (-.4,-1.55) rectangle (.4,1.75);
  \node at (0,.15) {$\longmapsto$};
\end{tikzpicture}
\end{minipage}%
\begin{subfigure}[t]{.44\textwidth}
\centering
\begin{tikzpicture}[scale=.88, every node/.style={font=\small},
  baseline=(current bounding box.north)]
  \path[use as bounding box] (-1.85,-1.55) rectangle (1.85,1.75);
    \draw[thick,blue] (0,0)--(-60:1.55);
    \draw[thick] (0,0)--(0:1.55) (0,0)--(180:1.55);
    \draw[line width=2.8pt,red] (0,0)--(60:.75)
      arc[start angle=-30,end angle=210,radius={.75/sqrt(3)}]--cycle;
    \fill (0,0) circle(2pt) (0:1.55) circle(2pt) (180:1.55) circle(2pt);
    \fill[blue] (-60:1.55) circle(2pt);
    \fill[green!55!black] (0:1.05) circle(2.5pt) (180:1.05) circle(2.5pt);
    \node[above] at (0:1.15) {$e_1^v$};
    \node[above] at (180:1.15) {$e_3^v$};
\end{tikzpicture}
\caption{$e_1^ve_3^v\beta_2^v\in \mathscr{L}^v$}
\end{subfigure}
\caption{Two local HE configurations with the same occupancy
vector $\mathbf{a}^v=(0,1,1,1)$ and their associated classes in
$H_1(B_3\Gamma^v)$.
%On the left, a thick red half-edge
%replaces one occupancy and the red dots record the other two.
%For type one, the first occupied successor of $r=1$ is $s=2$.
%On the right, the red subgraph supports the moving star or loop,
%and green dots are stabilized particles: two particles move in
%the star and one in the loop.  The blue arm is the pivot.
The picture uses the convention of \cite[Section~6.2]{AK}.}
\label{fig:he-local-examples}
\end{figure}

These are \cite[Definitions~5.1--5.2]{AK}.
In the diagram, the marked edge carries $a_r^v-1$
dots and its marked half-edge, and every other edge
carries $a_i$ dots.  The marker replaces one occupancy;
it does not add a particle.
The corresponding stabilized local cycles are
\[
\mathscr{L}^v=\{
e^{\mathbf{a}^v-\mathbf{1}_r^v}\beta_r^v:(h_r'^v,\mathbf{a}^v)\text{ Local HE configuration of type two}\}
% L_{r,\mathbf{A}_v}=e^{\mathbf{A}_v-\mathbf{1}_r^v}\beta_r
%                    \quad\text{for type two},
\]
and
\begin{equation}
\mathscr{S}^v=\{
e^{\mathbf{a}^v-\mathbf{1}_r^v-\mathbf{1}_s^v}\alpha_{rs}^v:
(h_r^v,\mathbf{a}^v)\text{ Local HE configuration of type one}\}.
% S_{r,A}=e^{A-\mathbf{1}_r^v-\mathbf{1}_s^v}\alpha_{rs},
% \qquad s=\min\{j>r:A_j>0\}
\label{eq:local-he-star}
\end{equation}
%for type one.  
The weights are respectively
$(n-1)+1$ and $(n-2)+2$.
For example, $\mathbf{a}^v=(0,1,1,1)$ gives
$e_3\alpha_{12}\in\mathscr{S}^v$; if $e_2$ is a loop, it also gives
$e_1e_3\beta_2\in \mathscr{L}^v$ with a different marker;
see Figure~\ref{fig:he-local-examples}.

\begin{proposition}[An--Kim's local basis]
\label{prop:ak-local-basis}
For each $n$, the classes $\mathscr{L}^v$ and $\mathscr{S}^v$
indexed by the local HE configurations form a basis
of $H_1(B_n\Gamma^v;\F)$.
\end{proposition}

This is \cite[Proposition~6.6]{AK}.
The admissibility condition and the first occupied
successor in \eqref{eq:local-he-star} are part of the
basis choice, not merely a notation for arbitrary stars.

\subsubsection{Global HE data and external-product cycles}
{\emergencystretch=2em
The global construction is \cite[Definition~5.8]{AK}.
Its standard local data put no particles on a pivot edge.
Consequently, after deleting the supporting vertices from the stem,
each remaining component has at most one edge eligible to carry
HE occupancy.  This is the feature used to recover the following
data in Lemma~\ref{lem:he-recovery}.\par}

\begin{definition}[Global HE configuration]
\label{def:global-he}
A degree-$d$, weight-$n$ HE configuration $\scrX$ is specified by
\[
 \scrX=\bigl(W,(j^v)_{v\in W},
       ((h^v,\mathbf a^v))_{v\in W},c_0,
       (c_e^v)_{\substack{v\in W\\e\in E^v(\mathbf a^v)}}\bigr),
\]
with the following data:
\begin{enumerate}
\item a supporting set $W\subseteq V(\sfT_\core)$ with $|W|=d$;
\item at each $v\in W$, a local SHE configuration
$(h^v,\mathbf a^v)$ of size $j^v\geq1$.  Put
\[
 E_{\scrX}^v=E^v(\mathbf a^v),\qquad
 j^v=|\mathbf a^v|=|E_{\scrX}^v|;
\]
\item a positive multiplicity $c_e^v$ for each
$v\in W$ and $e\in E_{\scrX}^v$, and a root multiplicity
$c_0\geq0$, satisfying
\[
 c_0+\sum_{v\in W}\sum_{e\in E_{\scrX}^v}c_e^v=n.
\]
\end{enumerate}
\end{definition}

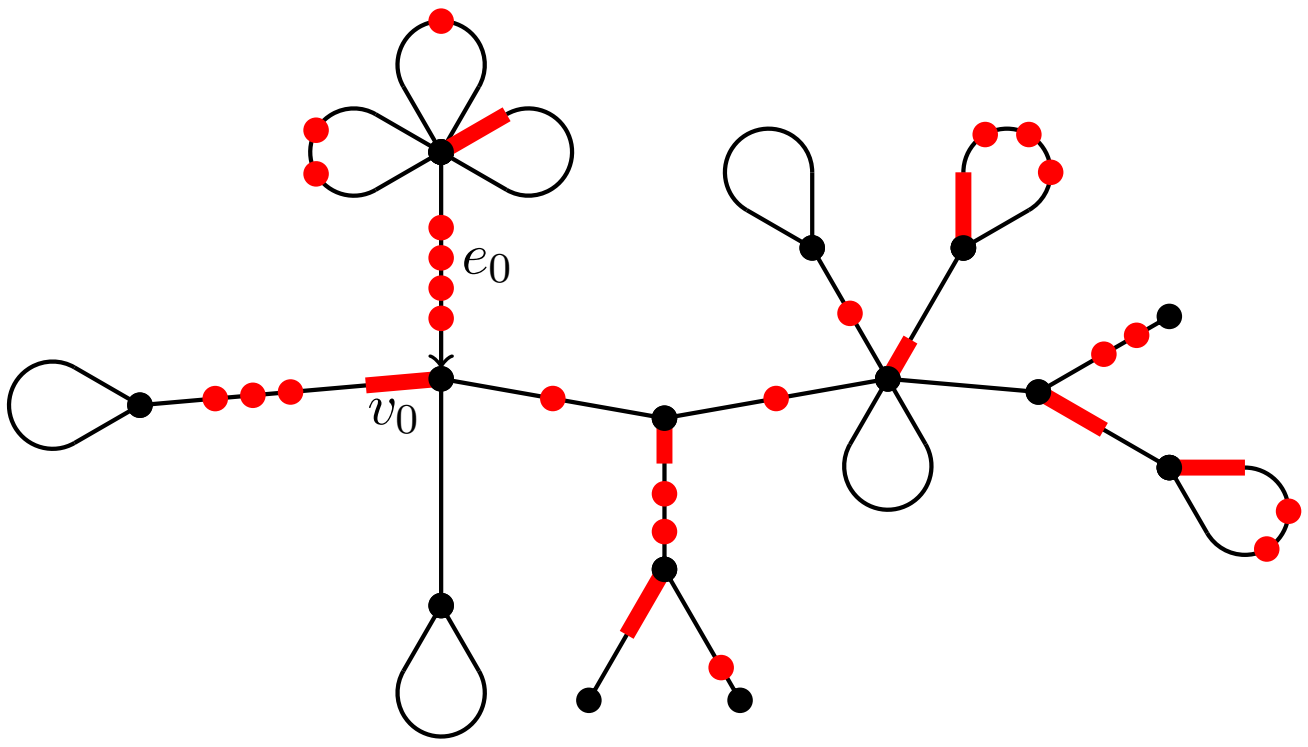
\begin{figure}
\[
\begin{tikzpicture}[baseline=-.5ex]
\draw[thick,fill] (0,0) circle (2pt) node (A) {} -- ++(5:2) circle(2pt) node(B) {};
\draw[thick,fill] (B.center) +(0,1.5) circle (2pt) node (C) {};
\draw[thick,fill,<-] (B.center)+(0,2pt) -- (C.center);
\node[below left] at (B.center) {$v_0$};
\path (B.center) -- node[midway,right] {$e_0$} (C.center);
\draw[thick,fill] (B.center) -- +(0,-1.5) circle (2pt) node(D) {} +(0,0) -- ++(-10:1.5) circle(2pt) node(E) {} -- ++(10:1.5) circle(2pt) node(F) {} -- +(120:1) circle(2pt) node(G) {} +(0,0) -- +(60:1) circle (2pt) node(H) {} +(0,0) -- ++(-5:1) circle (2pt) node(I) {} -- +(30:1) circle(2pt) node(J) {} +(0,0) -- +(-30:1) circle (2pt) node(K) {};
\draw[thick, fill] (E.center) -- ++(0,-1) circle (2pt) -- +(-60:1) circle (2pt) +(0,0) -- +(-120:1) circle (2pt);
\grape[180]{A}
\grape[0]{C} \grape[90]{C} \grape[180]{C}
\grape[-90]{D}
\grape[-90]{F}
\grape[120]{G}
\grape[60]{H}
\grape[-30]{K}

% dots
\draw[thick,fill,red] 
(A.center) +(5:1) circle(2pt) +(5:0.75) circle (2pt) +(5:0.5) circle (2pt)
(B.center) ++(-10:0.75) circle(2pt)
(C.center) +(90:{1.5/sqrt(3)}) circle (2pt) ++(180:{1/sqrt(3)}) +(150:{0.5/sqrt(3)}) circle (2pt) +(210:{0.5/sqrt(3)}) circle (2pt)
(E.center) +(10:0.75) circle (2pt) +(0,-0.5) circle (2pt) +(0,-0.75) circle (2pt)
(E.center) ++(0,-1) ++(-60:0.75) circle (2pt)
(F.center) ++(120:0.5) circle (2pt)
(H.center) ++(60:{1/sqrt(3)}) +(0:{0.5/sqrt(3)}) circle (2pt) +(60:{0.5/sqrt(3)}) circle (2pt) +(120:{0.5/sqrt(3)}) circle (2pt)
(I.center) +(30:0.75) circle (2pt) +(30:0.5) circle (2pt)
(K.center) ++(-30:{1/sqrt(3)}) +(-60:{0.5/sqrt(3)}) circle (2pt) +(0:{0.5/sqrt(3)}) circle (2pt);
% additional dots
\draw[thick,fill,red] 
(B.center) +(90:0.4) circle(2pt) +(90:0.6) circle(2pt) +(90:0.8) circle(2pt) +(90:1) circle(2pt)
;

%half edges
\draw[line width=3,fill,red] 
(B.center) -- +(5:-0.5)
(C.center) -- +(30:0.5)
(E.center) -- +(0,-0.3)
(E.center) ++(0,-1) -- +(-120:0.5)
(F.center) -- +(60:0.3)
(H.center) -- ++(90:0.5)
(I.center) -- ++(-30:0.5)
(K.center) -- +(0:0.5);

\draw[thick, fill] 
(B.center) circle (2pt)
(C.center) circle (2pt)
(E.center) circle (2pt)
(E.center) ++(0,-1) circle (2pt)
(F.center) circle (2pt)
(H.center) circle (2pt)
(I.center) circle (2pt)
(K.center) circle (2pt);
\end{tikzpicture}
\]
  \caption{A global HE configuration with oriented root $(v_0,e_0)$.}
  \label{fig:image21}
\end{figure}

Figure~\ref{fig:image21} illustrates a global HE configuration.
The oriented root $(v_0,e_0)$ is indicated by an arrow on $e_0$
pointing toward $v_0$.

A selected stem edge belongs to its endpoint nearer
the root, since it is a forbidden pivot at the other
endpoint.  The root edge is never selected.
Thus the sets $E_{\scrX}^v$, $v\in W$, are pairwise disjoint.
Writing $E_{\scrX}=\bigcup_{v\in W}E_{\scrX}^v$, we have
$|E_{\scrX}|=\sum_{v\in W}j^v$.
This number counts selected edges and need not equal
the homological degree $d$.
Replace the selected occupancy on $e\in E_{\scrX}^v$ by
$c_e^v$ occupancies and put $c_0$ particles on the global root edge.

Define the total edge occupancy by
\[
 c_{\scrX}(e)=
 \begin{cases}
 c_0,&e=e_0,\\
 c_e^v,&e\in E_{\scrX}^v\text{ for }v\in W,\\
 0,&\text{otherwise}.
 \end{cases}
\]
They include the marked half-edge occupancy, so
$\sum_e c_{\scrX}(e)=n$.  These are diagram occupancies,
not counts on each chain summand; the binary vector
$\mathbf a^v$ records only which local edges are selected.

Let $W_1,W_2\subseteq W$ be the vertices with type-one and
type-two markers, respectively.  For $v\in W_1$, write
$h^v=h_{r^v}^v$ and set
$s^v=\min\{i>r^v:a_i^v=1\}$ and
$\gamma^v=\alpha_{r^vs^v}^v$.
For $v\in W_2$, write $h^v=h_{r^v}'^v$ and set
$\gamma^v=\beta_{r^v}^v$.
Let $\mu_{\scrX}(e)$ count the moving occupancies:
one on each of $e_{r^v}^v,e_{s^v}^v$ for a star,
and one on $e_{r^v}^v$ for a loop.
The associated class is
\begin{equation}
 z_{\scrX}=\left(\prod_{e\in E(\Gamma)}
                     e^{c_{\scrX}(e)-\mu_{\scrX}(e)}\right)
       \left(\mathop{\times}_{v\in W}\gamma_v\right).
 \label{eq:he-external-product}
\end{equation}
The product is ordered by the fixed global vertex order.
Its factors are supported in pairwise disjoint moving
neighborhoods.  Their external product is a torus,
and the remaining monomial stabilizes it by
$n-2|W_1|-|W_2|$ particles.  This is the construction
of \cite[Section~6.3]{AK}.  Figure~\ref{fig:he-external-product}
shows a star--loop product with one additional stabilized particle.

\begin{figure}[htbp]
\centering
\begin{subfigure}[t]{.45\textwidth}
\centering
\begin{tikzpicture}[every node/.style={font=\small},
 line cap=round,line join=round]
 \path[use as bounding box] (-2,-1.8) rectangle (3.5,1.6);
 % Independent moving supports in the graph; the root particle is parked.
 \coordinate (v) at (0,0);
 \coordinate (w) at (2.7,0);
 \draw[thick,blue] (-1.75,0)--(v);
 \draw[thick] (v)--(w) (v)--(0,-1.2);
 \grape[90]{w}
 \draw[line width=2.8pt,red] (v)--(-.55,0)
   (v)--(.55,0) (v)--(0,-.55);
 \draw[line width=2.8pt,red] (w)--+(60:.5)
   arc[start angle=-30,end angle=210,radius={.5/sqrt(3)}]--(w);
 \fill (v) circle(2pt) (w) circle(2pt) (0,-1.2) circle(2pt);
 \fill[blue] (-1.75,0) circle(2pt);
 \fill[green!55!black] (-1.1,0) circle(2.7pt);
 \node[below] at (-1.75,0) {$r$};
 \node[above,blue] at (-1.1,0) {$e_0$};
 \node[below] at (-1.1,0) {$p_0$};
 \node[below left] at (v) {$v$};
 \node[below] at (w) {$w$};
 \node[right] at (0,-1.05) {$e_1^v$};
 \node[below] at (1.35,0) {$e_2^v=e_0^w$};
 \node[above] at (2.7,.92) {$e_1^w$};
 \draw[gray,thick,->] (.24,0) arc (0:325:.24);
 \node[align=center] at (0,1.12) {$\alpha_{12}^v$\\two moving particles};
 \node[align=center] at (2.7,-1.2) {$\beta_1^w$\\one moving particle};
\end{tikzpicture}
\caption{The moving supports in $\Gamma$.}
\label{fig:he-external-product-supports}
\end{subfigure}\hfill
\begin{minipage}[t]{.13\textwidth}
\centering
\begin{tikzpicture}[every node/.style={font=\small},
 line cap=round,line join=round]
 \path[use as bounding box] (-.75,-1.8) rectangle (.75,1.6);
 \draw[->,thick] (.7,.2)--(-.7,.2)
   node[midway,above] {$\tau_{\scrX}$};
\end{tikzpicture}
\end{minipage}\hfill
\begin{subfigure}[t]{.36\textwidth}
\centering
\begin{tikzpicture}[every node/.style={font=\small},
 line cap=round,line join=round]
 \path[use as bounding box] (-.4,-1.8) rectangle (3.1,1.6);
 % Parameter torus, with opposite sides identified.
 \begin{scope}[yshift=-.65cm]
  \draw[thick] (0,0) rectangle (1.65,1.65);
  \foreach \y in {0,1.65}
    {\draw[thick,->] (.5,\y)--(1.1,\y);}
  \foreach \x in {0,1.65}
    {\draw[thick,->] (\x,.5)--(\x,1.1);}
  \node at (.825,.825) {$S^1\times S^1$};
  \node[below] at (.825,0) {$s:\ \alpha_{12}^v$};
  \node[right] at (1.65,.825) {$t:\ \beta_1^w$};
 \end{scope}
\end{tikzpicture}
\caption{The parameter torus.}
\label{fig:he-external-product-torus}
\end{subfigure}
\[
 \tau_{\scrX}(s,t)=\{p_0\}\cup\gamma^v(s)\cup\gamma^w(t),
 \qquad
 z_{\scrX}=e_0\bigl(\alpha_{12}^v\times\beta_1^w\bigr)
       \in H_2(B_4\Gamma).
\]
\caption{A stabilized external product.  The red star near $v$
and the red loop at $w$ support independent motions; their
parameters form a torus (opposite sides of the square are
identified).  The green particle stays on the blue root edge.
Here $\gamma^v$ represents the star and $\gamma^w$ represents
the loop.  The total particle number is $2+1+1=4$.}
\label{fig:he-external-product}
\end{figure}

\begin{theorem}[An--Kim's global HE basis]
\label{thm:ak-he-basis}
Let $\Gamma=(\sfT,\ell)$ be a bunch of grapes whose stem
has at least one edge.
For every $d,n$, the classes $z_{\scrX}$ indexed by the
degree-$d$, weight-$n$ HE configurations form an
$\F$-basis of $H_d(B_n\Gamma;\F)$.
\end{theorem}

We use \cite[Theorem~6.8]{AK} as an input.
For $v\in W$, define the direction-total vector
\[
 \mathbf A^v(\scrX)=
 (A_0^v(\scrX),\ldots,A_{q^v-1}^v(\scrX))
\]
by retaining own-loop occupancies $c_{\scrX}(e)$ and projecting
every other edge occupancy to the first stem direction
on its path from $v$.  Then $|\mathbf A^v(\scrX)|=n$.
Unlike the binary SHE vector $\mathbf a^v$ of size $j^v$,
this vector records all particles after transport to $v$.
It describes the frozen coordinate circles of $z_{\scrX}$.
For any local exponent vector $\mathbf{b}^v=(b_i^v)$, we write
$e^{\mathbf{b}^v}=\prod_i(e_i^v)^{b_i^v}$.

In degree one, the basis is partitioned by its
supporting vertex.  With $G^v(n)$ denoting that
homology summand, we have
\begin{equation}
 H_1(B_n\Gamma;\F)=\bigoplus_{v\text{ essential}}G^v(n),
 \qquad G^v(n)\cong H_1(B_n\Gamma^v;\F).
 \label{eq:supporting-decomposition}
\end{equation}
The identification transports remote parked particles
to their first incident direction at $v$; its chain
justification is given in
Lemma~\ref{lem:coordinate-transport}.

\subsection{Coordinate circles and their cup evaluations}

Recall that a type-one local HE configuration
$(h_r^v,\mathbf a^v)$ selects the star $\alpha_{rs}^v$ with
$s=\min\{j>r:a_j^v>0\}$: thus $s$ is the first occupied index
\emph{after} the chosen half-edge index $r$.
Additional stabilization, including that obtained by transporting
remote stationary particles to $v$, can give a cycle
\[
 e^{\mathbf A^v-\mathbf{1}_r^v-\mathbf{1}_s^v}\alpha_{rs}^v,
\]
where $\mathbf A^v$ is the resulting total occupancy vector.
If $A_t^v>0$ for some $r<t<s$, this is still a cycle, but it
no longer has the HE basis form in \eqref{eq:local-he-star}:
$s$ is no longer the first occupied index after $r$.

We call rewriting such a cycle as a linear combination of
classes in $\mathscr{S}^v$ of the same particle weight
\emph{straightening}.  It uses the local X-relations, in the
form \eqref{eq:straightening-identity}, and preserves the
supporting vertex and particle weight, but can produce several
basis terms.  Lemma~\ref{lem:local-leading} describes its
leading term.  A stabilized loop already belongs to
$\mathscr{L}^v$ and requires no straightening.

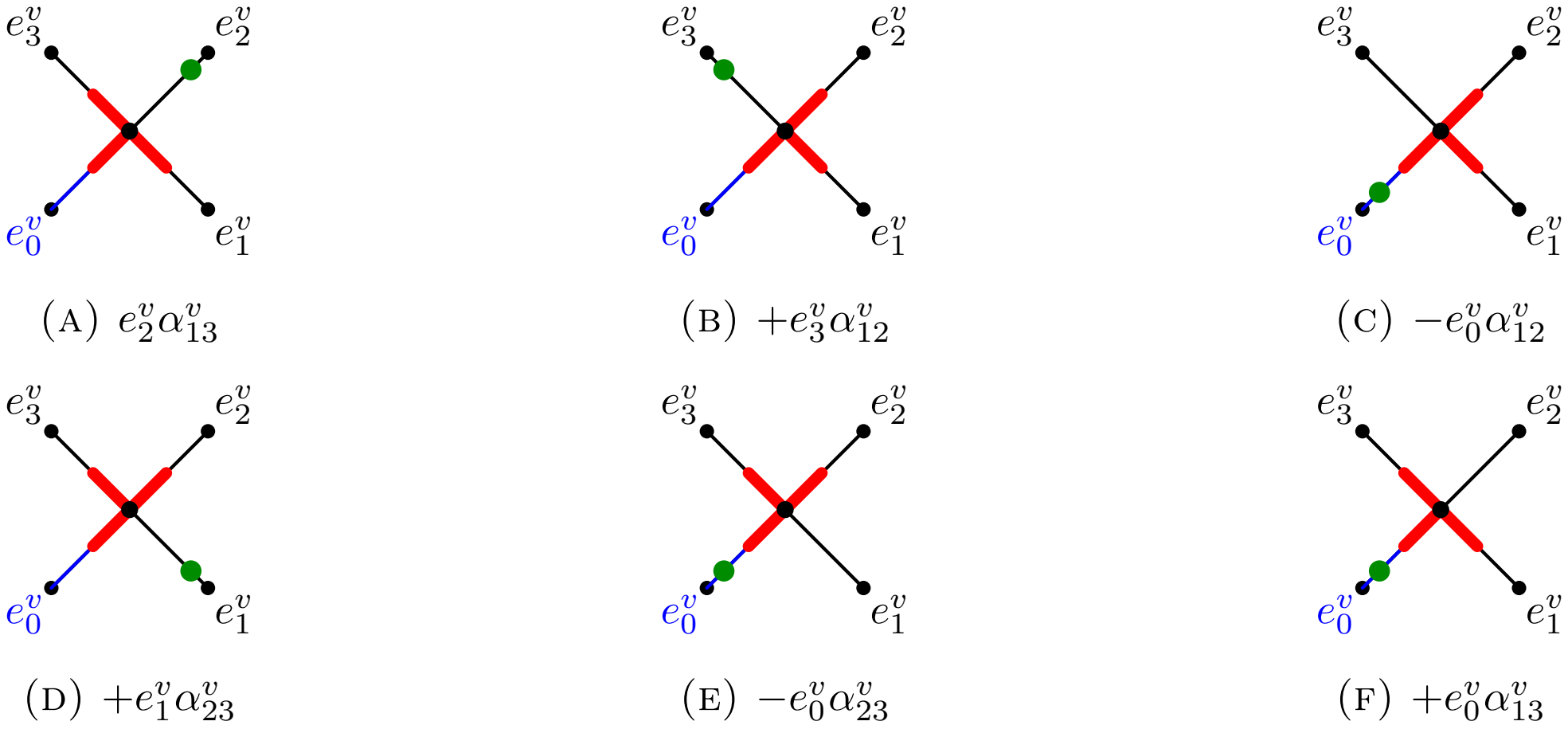
\begin{figure}[htbp]
\centering
  % Local panel: two moving particles in the red star and one parked dot.
  % The pivot is blue away from the moving neighborhood.
  \newcommand{\straighteningpanel}[3]{%
    \begin{tikzpicture}[every node/.style={font=\small},
      line cap=round,line join=round]
      \foreach \i in {0,1,2,3} {
        \draw[thick] (0,0)--({-135+90*\i}:.92);
        \fill ({-135+90*\i}:.92) circle(1.7pt);
        \ifnum\i>0\relax
          \node at ({-135+90*\i}:1.23) {$e_\i^v$};
        \fi
      }
      \draw[thick,blue] (0,0)--(-135:.92);
      \foreach \i in {0,#1,#2} {
        \draw[line width=2.8pt,red] (0,0)--({-135+90*\i}:.43);
      }
      \fill (0,0) circle(2pt);
      \fill[green!55!black] ({-135+90*#3}:.72) circle(2.5pt);
      \node[blue] at (-135:1.23) {$e_0^v$};
    \end{tikzpicture}%
  }
\begin{subfigure}[t]{.30\textwidth}
\centering
\straighteningpanel{1}{3}{2}
\caption{$e_2^v\alpha_{13}^v$}
\label{fig:straightening-input}
\end{subfigure}\hfill
\begin{subfigure}[t]{.30\textwidth}
\centering
\straighteningpanel{1}{2}{3}
\caption{$+e_3^v\alpha_{12}^v$}
\label{fig:straightening-term-1}
\end{subfigure}\hfill
\begin{subfigure}[t]{.30\textwidth}
\centering
\straighteningpanel{1}{2}{0}
\caption{$-e_0^v\alpha_{12}^v$}
\label{fig:straightening-term-2}
\end{subfigure}

\medskip
\begin{subfigure}[t]{.30\textwidth}
\centering
\straighteningpanel{2}{3}{1}
\caption{$+e_1^v\alpha_{23}^v$}
\label{fig:straightening-term-3}
\end{subfigure}\hfill
\begin{subfigure}[t]{.30\textwidth}
\centering
\straighteningpanel{2}{3}{0}
\caption{$-e_0^v\alpha_{23}^v$}
\label{fig:straightening-term-4}
\end{subfigure}\hfill
\begin{subfigure}[t]{.30\textwidth}
\centering
\straighteningpanel{1}{3}{0}
\caption{$+e_0^v\alpha_{13}^v$}
\label{fig:straightening-term-5}
\end{subfigure}
\caption{Straightening on a four-armed star.  The red arms
support a two-particle star cycle, the green dot is its
stationary third particle, and blue marks the pivot edge.
Panel (a) is the nonbasis input; its class is the sum of the
five signed HE basis terms in (b)--(f).
The signs refer to the orientations fixed in
\eqref{eq:star-cycle}.}
\label{fig:straightening-example}
\end{figure}

For example, take $\Gamma^v=\mathsf{K}_{1,4}$ with nonloop edges
$e_0^v<e_1^v<e_2^v<e_3^v$ and pivot $e_0^v$.
The cycle $e_2^v\alpha_{13}^v$ has particle weight three and
total occupancy $\mathbf A^v=(0,1,1,1)$.  It is not in HE
basis form: the star uses the pair $(1,3)$, whereas the first
occupied index after $1$ is $2$.  Substituting $(r,t,s)=(1,2,3)$
in the X-relation gives
\[
\begin{aligned}
 e_2^v\alpha_{13}^v
  &=(e_3^v-e_0^v)\alpha_{12}^v
    +(e_1^v-e_0^v)\alpha_{23}^v+e_0^v\alpha_{13}^v\\
  &=e_3^v\alpha_{12}^v-e_0^v\alpha_{12}^v
    +e_1^v\alpha_{23}^v-e_0^v\alpha_{23}^v
    +e_0^v\alpha_{13}^v.
\end{aligned}
\]
Each of the five stabilized stars in the last line belongs to $\mathscr{S}^v$.
For the pairs $(1,2)$ and $(2,3)$ there is no intermediate
index, and the last term has no occupancy on $e_2^v$.
In particular, the occupancy on $e_1^v$ in
$e_1^v\alpha_{23}^v$ is allowed: it lies before the marker.
This is also the leading term for the order used in
Lemma~\ref{lem:local-leading}.  The identity holds with the
displayed signs over $\F$; over $\F_2$ both minus signs become
plus signs.  Figure~\ref{fig:straightening-example} depicts the
input and the five signed basis terms.

Fix a degree-$d$, weight-$n$ global HE configuration $\scrX$.
List its supporting vertices as $W=\{v_1,\ldots,v_d\}$ in the
fixed global order, and orient each coordinate circle of
$z_{\scrX}$ by its loop or star factor.  For $v\in W$, let
$z_{\scrX}^v\in H_1(B_n\Gamma;\F)$ be the class obtained by
freezing every coordinate except the one supported at $v$.
Recall that $\mathbf A^v(\scrX)$ records the total occupancy
after transport to the incident directions at $v$.
For a star marker $h_r^v$, write $s=\min\{i>r:a_i^v>0\}$
for its successor in the original HE data, before transport.

\begin{lemma}[Stationary-particle transport]
\label{lem:coordinate-transport}
For a one-cycle supported at $v$, moving a stationary
particle through vertices other than $v$ preserves its homology
class, provided its direction at $v$ stays fixed.  In particular,
$z_{\scrX}^v\in G^v(n)$ is given by
\begin{equation}
 z_{\scrX}^v=
 \begin{cases}
  e^{\mathbf A^v(\scrX)-\mathbf{1}_r^v}\beta_r^v,
       &\text{for a loop marker }h_r'^v,\\
  e^{\mathbf A^v(\scrX)-\mathbf{1}_r^v-\mathbf{1}_s^v}\alpha_{rs}^v,
       &\text{for a star marker }h_r^v.
 \end{cases}
 \label{eq:coordinate-class}
\end{equation}
These coordinate classes are those of a torus map representing
$z_{\scrX}$, with factors ordered by $W$.
\end{lemma}
\begin{proof}
Let $w\ne v$ be a stationary vertex, $f,g$ two incident
edge variables, and $c$ a cycle supported at $v$.  The reduced
complex satisfies
\[
 \partial\bigl((h_f-h_g)c\bigr)=(f-g)c.
\]
Iterating along the unique stem paths transports every stationary
edge variable to its first direction at $v$.  After another
coordinate is frozen, its basic loop factor contributes one
particle and its basic star factor contributes two; all particles
added by stabilization are counted as well.
This proves \eqref{eq:coordinate-class}.  It also proves the
isomorphism in \eqref{eq:supporting-decomposition}, either
directly on the degree-one HE basis or by its local dimension
formula.  No graph collapse on configuration spaces is used.

To realize these classes as the coordinates of a torus map,
first include stabilizations on a moving loop in that loop factor.  If $k$ particles occupy a loop $f\cong S^1$,
the circle
\[
 t\longmapsto
 \bigl\{\exp(2\pi\mathrm{i}(t+j)/k):0\leq j<k\bigr\},
 \qquad t\in\mathbb R/\mathbb Z,
\]
represents $f^{k-1}\beta_f\in H_1(B_kf;\mathbb Z)$.
It has total winding one; the complex of the circle identifies
$f^{k-1}\beta_f$ as an integral generator, and stabilization
sends this generator to the next one.  Thus these $k$ particles
move together in a single circle factor, with no multiplicity
in its homology class.  Only particles outside the moving
factors are treated as fixed parked particles.
Taking external products of the local circles and composing
with the remaining stabilization maps gives a torus map
representing $z_{\scrX}$; no embedding assertion is needed.
Freezing a coordinate freezes all its particles, so the
direction totals and \eqref{eq:coordinate-class} are unchanged.
Its cup evaluations are therefore given by Lemma~\ref{lem:torus-cup-evaluation}.
\end{proof}

\begin{figure}[htbp]
\centering
\begin{subfigure}[t]{.42\textwidth}
\centering
\begin{tikzpicture}[every node/.style={font=\small},
 line cap=round,line join=round]
 \path[use as bounding box] (-1.9,-1.95) rectangle (2.9,1.3);
 % Freeze the w-coordinate of the torus in Figure~\ref{fig:he-external-product}.
 \begin{scope}
  \coordinate (v) at (0,0);
  \coordinate (w) at (2.4,0);
  \draw[thick,blue] (-1.65,0)--(v);
  \draw[thick] (v)--(w) (v)--(0,-1.1);
  \grape[90]{w}
  \draw[line width=2.8pt,red] (v)--(-.48,0)
    (v)--(.48,0) (v)--(0,-.48);
  % The dashed route stays on the graph and passes through w, not v.
  \draw[green!55!black,densely dashed,thick,->]
    (2.4,{1.5/sqrt(3)})
    arc[start angle=90,end angle=210,radius={.5/sqrt(3)}]
    --(w)--(1.1,0);
  \fill (v) circle(2pt) (w) circle(2pt) (0,-1.1) circle(2pt);
  \fill[blue] (-1.65,0) circle(2pt);
  \fill[green!55!black] (-1.05,0) circle(2.7pt)
    (2.4,{1.5/sqrt(3)}) circle(2.7pt);
  \node[below] at (-1.65,0) {$r$};
  \node[above,blue] at (-1.05,0) {$e_0$};
  \node[below] at (-1.05,0) {$p_0$};
  \node[above left] at (v) {$v$};
  \node[below right] at (w) {$w$};
  \node[right] at (0,-.9) {$e_1^v$};
  \node[below] at (1.35,0) {$e_2^v$};
  \node[above] at (2.4,{1.5/sqrt(3)}) {$p_w$};
  \node at (.45,-1.6) {$z_{\scrX}^v$};
 \end{scope}
\end{tikzpicture}
\caption{Freeze the loop coordinate.}
\label{fig:stationary-transport-freeze}
\end{subfigure}\hfill
\begin{minipage}[t]{.12\textwidth}
\centering
\begin{tikzpicture}[every node/.style={font=\small},
 line cap=round,line join=round]
 \path[use as bounding box] (-.7,-1.95) rectangle (.7,1.3);
 \draw[thick,->] (-.6,.05)--(.6,.05);
 \node[align=center] at (0,.65) {transport\\through $w$};
\end{tikzpicture}
\end{minipage}\hfill
\begin{subfigure}[t]{.42\textwidth}
\centering
\begin{tikzpicture}[every node/.style={font=\small},
 line cap=round,line join=round]
 \path[use as bounding box] (-1.9,-1.95) rectangle (2.9,1.3);
 % The same one-cycle, with both stationary particles on local directions.
 \begin{scope}
  \coordinate (v) at (0,0);
  \coordinate (w) at (2.4,0);
  \draw[thick,blue] (-1.65,0)--(v);
  \draw[thick] (v)--(w) (v)--(0,-1.1);
  \grape[90]{w}
  \draw[line width=2.8pt,red] (v)--(-.48,0)
    (v)--(.48,0) (v)--(0,-.48);
  \fill (v) circle(2pt) (w) circle(2pt) (0,-1.1) circle(2pt);
  \fill[blue] (-1.65,0) circle(2pt);
  \fill[green!55!black] (-1.05,0) circle(2.7pt) (1.1,0) circle(2.7pt);
  \node[below] at (-1.65,0) {$r$};
  \node[above,blue] at (-1.05,0) {$e_0$};
  \node[below] at (-1.05,0) {$p_0$};
  \node[above left] at (v) {$v$};
  \node[below right] at (w) {$w$};
  \node[right] at (0,-.9) {$e_1^v$};
  \node[below] at (1.1,0) {$e_2^v$};
  \node[above] at (1.1,0) {$p_w$};
  \node at (.45,-1.6) {$e_0e_2^v\alpha_{12}^v$};
 \end{scope}
\end{tikzpicture}
\caption{Park on the first direction at $v$.}
\label{fig:stationary-transport-park}
\end{subfigure}
\caption{Stationary-particle transport for the torus
$z_{\scrX}=e_0(\alpha_{12}^v\times\beta_1^w)$ in
Figure~\ref{fig:he-external-product}.  After freezing its loop
coordinate, the green particle $p_w$ moves through $w$ to
$e_2^v$ along the dashed route, without crossing $v$ or the red
moving support.  The particle $p_0$ remains on the blue root
edge.  Both pictures represent
$z_{\scrX}^v=e_0e_2^v\alpha_{12}^v\in H_1(B_4\Gamma)$:
two particles move in the star and two remain stationary.
The equality is in homology.}
\label{fig:stationary-transport}
\end{figure}
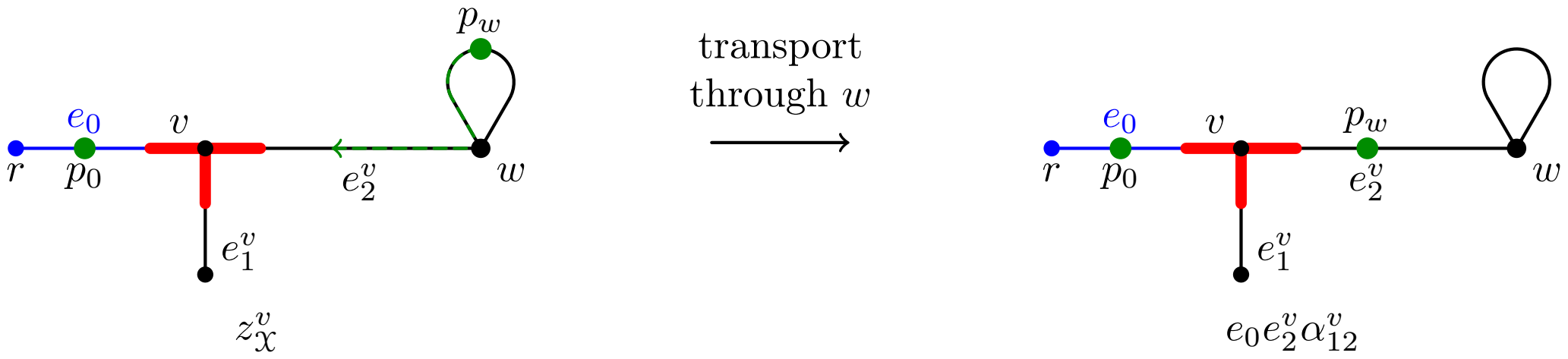

In \eqref{eq:coordinate-class}, the loop expression belongs to
$\mathscr{L}^v$, whereas the star expression may require
straightening in $\mathscr{S}^v$: transported particles can
occupy indices between $r$ and $s$.
Figure~\ref{fig:stationary-transport} illustrates this transport
for the star--loop torus of Figure~\ref{fig:he-external-product}:
the frozen loop supplies one additional stationary particle in
the stem direction from $v$ toward $w$.

\subsection{Integral bases and the triangular cup pairing}

Theorem~\ref{thm:cup-generation} already gives free integral homology.
To construct the promised cup-monomial bases, we must also know that
the HE cycles span the whole integral lattice: a rational basis
alone could have a nontrivial finite index.  We first settle this
point, then use straightening and recovery to obtain a unimodular
cup-evaluation matrix.

\begin{lemma}[Integral HE bases]\label{lem:integral-he-basis}
For a bunch of grapes $\Gamma$, the groups $H_d(B_n\Gamma;\mathbb Z)$
are free abelian, and the integral HE cycles form a basis.
Consequently, for every $R$ there is a natural ring isomorphism
\[
 H^*(B_n\Gamma;\mathbb Z)\otimes_{\mathbb Z}R
 \cong H^*(B_n\Gamma;R).
\]
\end{lemma}
\begin{proof}
Fix $n$.  Integral freeness follows from
Theorem~\ref{thm:cup-generation}.  The configuration space has a
finite CW model, and Theorem~\ref{thm:ak-he-basis} gives the same
HE cycles as bases over $\mathbb Q$ and every $\F_p$.
They therefore span a full-rank integral lattice.  Its index is
divisible by no prime, since freeness identifies reduction modulo
$p$ with homology over $\F_p$, where the reduced cycles are a basis.
Thus the index is one.  The cohomological universal coefficient
theorem gives the displayed multiplicative coefficient-change
isomorphism.
For a bouquet with no stem edge, or an interval or circle, the
reduced complex has dimension at most one and gives the same
conclusion directly.
\end{proof}

The straightening identities and torus evaluation formulas have
integral coefficients, so we now use the integral HE bases and
their supporting summands.

We choose the local order so that straightening has a unique
leading term with unit coefficient: increasing the marker makes
a term larger, whereas adding a pivot particle makes it smaller
when the marker is fixed.
At a fixed vertex $v$, write $\mathbf A^v=(A_i^v)$ for a
general local HE occupancy vector; it need not be standard.
Order the basis elements in $\mathscr{S}^v$ first by increasing
marker $r$, then by decreasing pivot occupancy $A_0^v$,
refining ties by reverse lexicographic order on the other exponents.
Thus the leading term has the largest marker and, for equal markers,
the fewest pivot particles.  Give $\mathscr{L}^v$ any fixed order
and keep it separate from $\mathscr{S}^v$.
Concatenate these local bases in the fixed vertex order.

\begin{lemma}[Local straightening]\label{lem:local-leading}
For a local occupancy vector $\mathbf A^v$ and
$0<r<s<q^v$ with $A_r^v,A_s^v>0$, put
\[
 z=e^{\mathbf A^v-\mathbf{1}_r^v-\mathbf{1}_s^v}\alpha_{rs}^v,
 \qquad t=\max\{i:r\leq i<s,\ A_i^v>0\}.
\]
Its leading term in the local HE basis is, up to sign,
\[
 e^{\mathbf A^v-\mathbf{1}_t^v-\mathbf{1}_s^v}\alpha_{ts}^v
       \in\mathscr{S}^v,
\]
with unit coefficient.  Other terms have smaller marker,
or the same marker and strictly more pivot particles.
\end{lemma}
\begin{proof}
If $t=r$, the cycle already has the form
\eqref{eq:local-he-star}.  Otherwise factor one $e_t^v$ and use
the half-edge identity
\begin{equation}
 e_t^v\alpha_{rs}^v
 =(e_s^v-e_0^v)\alpha_{rt}^v
  +(e_r^v-e_0^v)\alpha_{ts}^v+e_0^v\alpha_{rs}^v.
 \label{eq:straightening-identity}
\end{equation}
After restoring the factored monomial, the $e_r^v\alpha_{ts}^v$
term becomes $e^{\mathbf A^v-\mathbf{1}_t^v-\mathbf{1}_s^v}\alpha_{ts}^v$.
This lies in $\mathscr{S}^v$, since no index strictly between
$t$ and $s$ is occupied.  The $-e_0^v\alpha_{ts}^v$ term has
the same marker and one more pivot particle.  Induct on the
width of the pair to straighten $\alpha_{rt}^v$; all its
markers are below $t$.  The remaining $e_0^v\alpha_{rs}^v$
term has one fewer intermediate-edge particle and one more
pivot particle.  Induction on the number of such particles
straightens it, with no term reducing the pivot exponent.
The leading coefficient is therefore a unit and cannot cancel.
\end{proof}

Local straightening controls each coordinate separately.  To obtain
a triangular pairing, we must also rule out two different global
HE configurations having the same tuple of leading terms.
The next lemma recovers the global occupancies and original markers
from that tuple, and hence rules out this collision.

\begin{lemma}[Recovery of an HE configuration]
\label{lem:he-recovery}
For a fixed particle weight $n$ and supporting set $W$, the tuple
of local leading terms of the coordinate classes $z_{\scrX}^v$,
$v\in W$, determines the global HE configuration $\scrX$ uniquely.
\end{lemma}
\begin{proof}
If $W=\varnothing$, the only datum is $c_0=n$, so the claim is
immediate.  Assume henceforth that $W\ne\varnothing$.
Lemma~\ref{lem:local-leading} recovers every direction-total vector
$\mathbf A^v(\scrX)$ and distinguishes loop and star markers.
Let $\sfT_0$ be the closure of a component of $\sfT\setminus W$.
For $v\in\sfT_0\cap W$, let $m^v_{\sfT_0}$ be the entry of
$\mathbf A^v(\scrX)$ in the direction from $v$ into $\sfT_0$.
The total diagram occupancy on its stem edges is
\begin{equation}
 \sum_{e\in E(\sfT_0)}c_{\scrX}(e)
 =\sum_{v\in\sfT_0\cap W}m^v_{\sfT_0}
   -\bigl(|\sfT_0\cap W|-1\bigr)n.
 \label{eq:component-occupancy}
\end{equation}
Indeed, an occupancy on a stem edge of $\sfT_0$ is counted
$|\sfT_0\cap W|$ times in the sum on the right.  Every other
occupancy is counted $|\sfT_0\cap W|-1$ times, since it lies
beyond exactly one vertex of $\sfT_0\cap W$ in the tree.
In particular, loop occupancies at vertices of $\sfT_0\cap W$
are excluded from the left-hand side and counted by this second
rule.  For $|\sfT_0\cap W|=1$, this is the ordinary branch count.

Each $\sfT_0$ has at most one stem edge that can carry HE
occupancy.  For the root component, namely the one containing
the interior of $e_0$, this edge is $e_0$.  Otherwise it is
the child edge in $\sfT_0$ incident to the vertex of
$\sfT_0\cap W$ nearest the root.  Every other boundary edge
is a pivot at its supporting endpoint, and vertices outside
$W$ select no edges.
Consequently \eqref{eq:component-occupancy} recovers all stem
occupancies.  Own-loop occupancies are read directly from
$\mathbf A^v(\scrX)$.  Hence $c_{\scrX}(e)$ is recovered for every edge.

For $v\in W$, a nonpivot edge incident at $v$ can only have been
selected at $v$.  Thus $a_0^v=0$ and, for $i>0$,
$a_i^v=1$ precisely when $c_{\scrX}(e_i^v)>0$.
This recovers $\mathbf a^v$, the set $E_{\scrX}^v=E^v(\mathbf a^v)$,
and its size $j^v$.  The multiplicities are then
$c_e^v=c_{\scrX}(e)$ for $e\in E_{\scrX}^v$ and
$c_0=c_{\scrX}(e_0)$.

A loop marker is unchanged.  For a leading star with marker
$t$ and occupancy vector $\mathbf A^v(\scrX)$, the original
second edge and first marker are recovered by
\[
 s=\min\{i>t:A_i^v(\scrX)>0\},\qquad
 r=\max\{i:0<i<s,\ a_i^v=1\}.
\]
This is exact because the local SHE convention takes $s$
as the first selected index above $r$.  Remote parked particles
can introduce intermediate indices into $\mathbf A^v(\scrX)$,
but not into the recovered binary vector $\mathbf a^v$.
The recovered index gives $h^v=h_r^v$ for type one and
$h^v=h_r'^v$ for type two.
We have therefore recovered every $j^v$ and $(h^v,\mathbf a^v)$,
together with $c_0$ and all $c_e^v$.
These are exactly the data of $\scrX$ in Definition~\ref{def:global-he}.
\end{proof}

\begin{theorem}[Explicit HE cup bases]\label{thm:he-cup-basis}
Let $\Gamma$ be a bunch of grapes whose stem has at least one edge,
and let $n\geq1$.  The wedges of torus coordinate classes of the
HE basis have pairwise distinct leading exterior monomials, each
with unit coefficient.  For every nonzero commutative ring $R$
with identity, the associated degree-one cup monomials form an
$R$-basis in every cohomological degree of $H^*(B_n\Gamma;R)$.
\end{theorem}
\begin{proof}
Fix $n$ and first work over $\mathbb Z$.  Let $x_1,\ldots,x_N$ be the ordered basis of
$H_1(B_n\Gamma;\mathbb Z)$ chosen above, and let
$\eta_1,\ldots,\eta_N$ be its dual basis in $H^1(B_n\Gamma;\mathbb Z)$.
For an increasing index tuple $I=(i_1<\cdots<i_d)$, write
$x_I=x_{i_1}\wedge\cdots\wedge x_{i_d}$, and order these
exterior monomials lexicographically by their index tuples.
For an HE configuration $\scrX$ with supporting set $W$, define
\[
w_{\scrX}=\bigwedge_{v\in W}z_{\scrX}^v\in\bigwedge\nolimits^{|W|}H_1(B_n\Gamma;\mathbb Z).
\]
Its factors are in distinct supporting summands.  Its leading
monomial is therefore the product of their local leading terms,
with coefficient $\pm1$.  Different supporting sets give different
supporting monomials.  For a fixed supporting set, coincidence of
leading monomials implies coincidence of HE configurations by
Lemma~\ref{lem:he-recovery}.

Degree zero is generated by the unit.  For $d\geq1$, put
\[
 b_d=\rank_{\mathbb Z}H_d(B_n\Gamma;\mathbb Z)
     =\rank_{\mathbb Z}H^d(B_n\Gamma;\mathbb Z).
\]
By Lemma~\ref{lem:integral-he-basis}, this is the number of
degree-$d$, weight-$n$ HE configurations, over all supporting
sets.  If $b_d=0$, there is nothing to prove.  Otherwise enumerate
these configurations as $\scrX_1,\ldots,\scrX_{b_d}$ and put
$z_j=z_{\scrX_j}$ and $w_j=w_{\scrX_j}$, choosing the enumeration
so that their leading exterior indices satisfy
$I_1<\cdots<I_{b_d}$.
Write $I_j=(i_{j,1}<\cdots<i_{j,d})$ and set
\[
 u_j=\eta_{i_{j,1}}\smile\cdots\smile\eta_{i_{j,d}},
 \qquad 1\leq j\leq b_d.
\]
By Lemmas~\ref{lem:coordinate-transport} and~\ref{lem:torus-cup-evaluation},
the $b_d\times b_d$ evaluation matrix has entries
\[
 M_{ij}=\langle u_i,z_j\rangle=[x_{I_i}]w_j,
 \qquad 1\leq i,j\leq b_d,
\]
where $[x_I]w$ denotes the coefficient of $x_I$ in $w$.
This matrix is upper triangular with diagonal entries $\pm1$:
if $i>j$, the index $I_i$ exceeds the leading index of $w_j$.
Thus $M$ is unimodular, and the $b_d$ classes
$u_1,\ldots,u_{b_d}$ form a basis of $H^d(B_n\Gamma;\mathbb Z)$.
This constructs the asserted integral cup-monomial bases.
Lemma~\ref{lem:integral-he-basis} then extends the result and
the cup-monomial bases to every $R$.

When there is at most one essential vertex, the assertion reduces
to the degree-one HE basis and the unit, since higher homology
vanishes by the elementary case of Theorem~\ref{thm:cup-generation}.
\end{proof}

For a bouquet with no stem edge, the unit and any integral
degree-one basis give a cup-monomial basis directly.
An exterior-face presentation requires further control of all
relations among degree-one cup monomials.

\section{Five or more particles}
\label{sec:five-or-more}

Theorem~\ref{thm:cup-generation} gives the positive direction for
bunches of grapes at every particle number.  For the converse,
Proposition~\ref{prop:theta-generation-obstruction} has already excluded
graphs containing a theta subdivision when $n\geq4$.
By Lemma~\ref{lem:cactus-theta-free}, all remaining graphs are cacti,
so it remains to exclude cacti outside the grape class.
We first identify this class by the forbidden topological subgraph
$S_0$, and then construct an integral obstruction for every $n\geq5$.

\subsection{Cacti and the forbidden subgraph \texorpdfstring{$S_0$}{S0}}
\label{sec:cactus-generation}

Recall that a connected graph is a \emph{cactus} if any two distinct
simple cycles meet in at most one point.  A cycle in a cactus may
contain several essential vertices, so a cactus need not be a bunch
of grapes.

\begin{figure}[htbp]
\centering
\begin{subfigure}[t]{.46\textwidth}
\centering
\begin{tikzpicture}[line cap=round,line join=round,
 every node/.style={font=\small}]
 % Two cycles meet at A; a bridge at the distinct point B leads to a third.
 \coordinate (cactusA) at (-1,0);
 \coordinate (cactusB) at (1,0);
 \coordinate (cactusC) at (2.05,0);
 \draw[thick] (0,0) ellipse[x radius=1cm,y radius=.75cm];
 \draw[thick] (cactusB)--(cactusC);
 \grape[180]{cactusA}
 \grape[0]{cactusC}
 \fill (cactusB) circle(2pt);
\end{tikzpicture}
\caption{A cactus outside the grape class.}
\label{fig:cactus-outside-grapes}
\end{subfigure}\hfill
\begin{subfigure}[t]{.46\textwidth}
\centering
\begin{tikzpicture}[line cap=round,line join=round,
 every node/.style={font=\small}]
 % S_0: a circle with one pendant interval at each of two distinct points.
 \draw[thick] (0,0) ellipse[x radius=1cm,y radius=.75cm];
 \draw[thick] (-1.8,0)--(-1,0) (1,0)--(1.8,0);
 \foreach \x in {-1.8,-1,1,1.8}{\fill (\x,0) circle(2pt);}
\end{tikzpicture}
\caption{$S_0$.}
\label{fig:s0}
\end{subfigure}
\caption{A cactus that is not a bunch of grapes, and the obstruction
$S_0$.  In each graph, the central cycle contains two essential
vertices.  In $S_0$, these are precisely the two trivalent vertices.}
\label{fig:cactus-and-s0}
\end{figure}
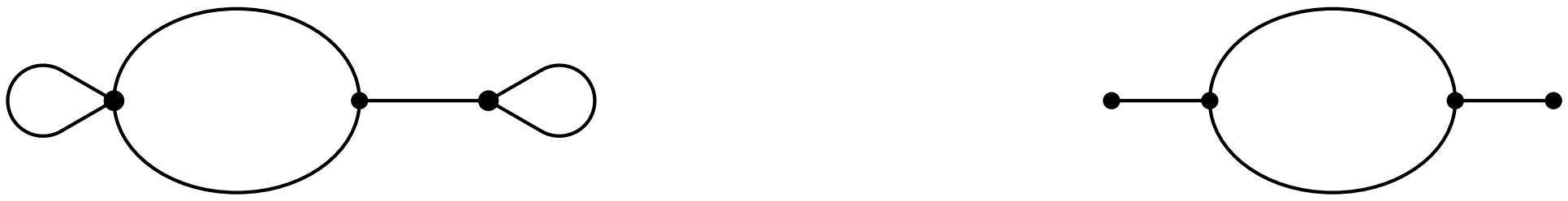

Recall that $S_0$ is a circle with one pendant interval attached at
each of two distinct points.  Thus $S_0$ is a cactus with two
trivalent vertices.  Figure~\ref{fig:cactus-and-s0} shows a cactus
outside the grape class and the graph $S_0$.

The particle threshold comes from two star motions using two
particles each, together with one extra particle: $2+2+1=5$.
Parking that extra particle on the two cycle arcs gives two tori
with the same coordinate-circle classes, so degree-one products
vanish on their difference.  The integral detector in
Theorem~\ref{thm:cactus-cup-generation} distinguishes this difference
from zero over every $R$; further stabilization covers all $n\geq5$.

For a quantitative strengthening over fields,
Lemma~\ref{lem:s0-cup-defect} recalls the cup-defect calculation of
Kim--Ko--Park \cite{KKP12}.  Its exact value for $S_0$ supplies the
lower bound in \eqref{eq:cactus-cup-defect}.
All displayed field statements hold over an arbitrary field.

\begin{lemma}[The forbidden subgraph $S_0$]
\label{lem:cactus-grape-subgraphs}
For any finite connected graph $\Gamma$, the following are equivalent:
\begin{enumerate}
\item $\Gamma$ contains no topological copy of $S_0$;
\item $c_{\mathrm{top}}(\Gamma)\leq1$;
\item $\Gamma$ is a bunch of grapes.
\end{enumerate}
In particular, $\Theta_3$ contains a topological copy of $S_0$
and is redundant in the forbidden-subgraph description of grapes.
\end{lemma}
\begin{proof}
Two paths of $\Theta_3$ form a circle.  Retaining short initial
segments at both ends of the third path gives a topological
copy of $S_0$.  By Lemma~\ref{lem:cactus-theta-free},
a graph without $S_0$ is therefore a cactus.
If a simple cycle in this cactus contains two essential vertices,
retain the cycle and a short off-cycle arm at each of the two
vertices to obtain an $S_0$, a contradiction.  Thus every simple
cycle has at most one essential vertex.  Suppressing bivalent
vertices turns every cycle into a loop at one vertex; removing
these loops leaves a tree.  The graph is a bunch of grapes and
has topological circumference at most one.  This includes the
circle, whose stem is a point.

Every bunch of grapes has topological circumference at most one.
Conversely, the circle in any embedded $S_0$ contains two
essential vertices of the ambient graph, so its topological
circumference is at least two.  Hence a graph of topological
circumference at most one cannot contain $S_0$.
\end{proof}

This single forbidden-subgraph description does not assert that
an arbitrary inclusion of $S_0$ preserves its homology obstruction.
Indeed, for $n\geq5$ no embedding $S_0\hookrightarrow\Theta_3$
induces an injection on integral $H_2$
\cite[Lemma~4.2]{KKP12}.  We therefore use
Proposition~\ref{prop:theta-generation-obstruction} for graphs
containing theta and the following calculation for the cactus case.

\begin{lemma}[The cup defect of $S_0$]
\label{lem:s0-cup-defect}
For every field $\F$ and every $n\geq5$,
\begin{align}
 \dim_{\F}H^2(B_nS_0;\F)&=\binom{n-1}{3},\nonumber\\
 \rank\!\left(\smile:\bigwedge\nolimits^2 H^1(B_nS_0;\F)
                         \longrightarrow H^2(B_nS_0;\F)\right)
                      &=\binom{n-2}{2}.
 \label{eq:s0-cup-ranks}
\end{align}
In particular, the quotient of $H^2(B_nS_0;\F)$ by the span
of degree-one products has dimension $\binom{n-2}{3}$.
\end{lemma}
\begin{proof}
We recall the calculation in \cite[Lemma~4.4]{KKP12} and
check that it is independent of the coefficient field.
The Morse complex for $B_nS_0$ has no cells above dimension two.
After eliminating generators, the presentation in that proof has
generators $t$, $\bar d_0,\ldots,\bar d_{n-2}$, and
$A_1,\ldots,A_{n-1}$, with relators
\[
 [t^{1-b}\bar d_m t^{b-1},A_a],
 \qquad a,b\geq1,\quad a+b\leq m\leq n-2.
\]
Its first homology is free abelian.  The integral second homology
is free of rank $\binom{n-1}{3}$, as follows from the Morse
boundary calculation in \cite[Lemma~4.4]{KKP12}.
By Hopf's formula the relator classes generate this homology;
there are exactly $\binom{n-1}{3}$ of them, so they form an
integral basis.  Denote these basis elements by $\rho_{a,b,m}$.
The map dual to the degree-one cup product is
\[
 \Phi_n:H_2(B_nS_0;\mathbb Z)
       \longrightarrow\bigwedge\nolimits^2H_1(B_nS_0;\mathbb Z),
 \qquad
 \Phi_n(\rho_{a,b,m})=\bar d_m\wedge A_a,
\]
where the generators on the right denote their abelianized classes.
The conjugation parameter $b$ disappears.  The distinct images
are the coordinate wedges indexed by
$1\leq a<m\leq n-2$, of which there are $\binom{n-2}{2}$.
Thus the matrix of $\Phi_n$ consists of repeated unit columns;
its rank is the same over every field.

Universal coefficients give the stated cohomology dimensions
and cup rank.  In characteristic two, the exterior-square map
still accounts for all degree-one products: integral $H^1$ spans
$H^1(B_nS_0;\F)$ after extension of scalars, and integral $H^2$
is torsion-free, so every degree-one square vanishes.
Subtracting the two ranks proves the final assertion.
For example, the nonzero class
$\rho_{1,1,3}-\rho_{1,2,3}$ lies in $\ker\Phi_n$ for every
$n\geq5$, including after reduction modulo two.
\end{proof}

\begin{theorem}[Cup generation for cacti]
\label{thm:cactus-cup-generation}
Let $\Gamma$ be a finite connected cactus with at least one edge,
let $R$ be a nonzero commutative ring with identity, and fix $n\geq5$.
Then $H^*(B_n\Gamma;R)$ is generated by its unit and its
degree-one classes if and only if $\Gamma$ is a bunch of grapes.
If $\Gamma$ is not a bunch of grapes, the quotient of $H^2$
by degree-one products has a direct summand isomorphic to $R$.
Moreover, over every field $\F$,
\begin{equation}
 \dim_{\F}
 \frac{H^2(B_n\Gamma;\F)}
 {H^1(B_n\Gamma;\F)\smile H^1(B_n\Gamma;\F)}
 \geq\binom{n-2}{3}>0,
 \label{eq:cactus-cup-defect}
\end{equation}
where the denominator denotes the linear span of degree-one products.
\end{theorem}
\begin{proof}
The positive direction is Theorem~\ref{thm:cup-generation}.
Otherwise, choose a cycle containing two essential vertices $u,v$,
and at each vertex a star using the two cycle directions and an
off-cycle arm.  Let $a,b$ be edges on the two open $u$--$v$
arcs of the cycle, and write $T=\alpha^u\times\alpha^v$.
For $n\geq5$ consider the integral cycle
\[
 z_n=a^{n-5}(a-b)T.
\]
At weight five it is the difference of the tori $aT$ and $bT$.
Base each star loop with its two particles on the off-cycle arm.
When the $u$-star moves, the additional particle can be moved
from $a$ to $b$ through $v$, avoiding the moving star and the
two frozen particles.  When the $v$-star moves, use the route
through $u$.  Thus the corresponding coordinate-circle classes
of the two tori agree in integral $H_1$.  Their evaluations
against every degree-one pair product agree over every $R$.
Applying the same $a$-stabilization $n-5$ times preserves this
equality, so all such products evaluate to zero on $z_n$.

For detection, put $W=\{u,v\}$.  Since $\Gamma$ is a cactus,
the two cycle arcs lie in distinct components of $\Gamma_W$,
with variables $A,B$.  At $w=u,v$ write the incident cycle
edges as $a_w,b_w$ and the chosen off-cycle edge as $c_w$.
Use the star representative
\[
 \alpha^w=(a_w-b_w)(h_{c_w}-h_{b_w})
              -(c_w-b_w)(h_{a_w}-h_{b_w})
\]
and the distinguished difference $\xi^w=h_{c_w}-h_{b_w}$.
Then
\[
 D_W(z_n)=A^{n-5}(A-B)^3,
\]
whose $A^{n-2}$ coefficient is one.
Lemma~\ref{lem:integral-coefficient-detector} gives an integral
cocycle evaluating to one on $z_n$.  Over $R$, evaluation on
$z_n$ descends to the quotient by degree-one products and is
split by this cocycle.  This proves the assertion about a
direct summand $R$, and hence the failure of generation.

For the stronger field estimate \eqref{eq:cactus-cup-defect},
Lemma~\ref{lem:cactus-grape-subgraphs} supplies an embedded
$S_0$ and excludes a subdivision of $\Theta_3$.
By \cite[Lemma~4.22]{KKP12}, one can choose the embedding
$i:S_0\hookrightarrow\Gamma$ so that it induces an injection
on integral second homology.  We use the chain argument in that
proof to obtain the same conclusion over $\F$.

Choose the maximal tree $T$ and the compatible source and target
orders as in that proof, satisfying $\operatorname{Cond}(\Gamma,i,T)$
of \cite[Section~4.2, pp.~347--348]{KKP12}.
The induced map of Morse complexes identifies the source critical $2$-cells with
ambient critical $2$-cells of the form $X_\mu(\vec x)\cup q$,
in the notation of \cite{KKP12}: $q$ is the distinguished deleted
edge and $X_\mu(\vec x)$ is a critical star cell.
Let $P$ be the coordinate projection onto their span.
The supporting boundary calculations
\cite[Lemmas~4.12, 4.15, 4.20 and Corollaries~4.16, 4.21]{KKP12}
show that every ambient $3$-boundary has zero coefficient on
these cells; cells lacking $q$ cannot acquire it under Morse
rewriting.  Thus
\[
 P\widetilde\partial_3=0.
\]
This coefficientwise identity remains valid over every field.
Since the source Morse complex has no $3$-cells, a nonzero
source $2$-cycle cannot become an ambient boundary.  Consequently
\[
 i_*:H_2(B_nS_0;\F)\hookrightarrow H_2(B_n\Gamma;\F)
\]
is injective.  This argument uses the boundary coordinates,
rather than reduction of an arbitrary integral injection.

Duality over $\F$ gives a surjection
\[
 i^*:H^2(B_n\Gamma;\F)\twoheadrightarrow H^2(B_nS_0;\F).
\]
Naturality of cup products therefore gives a surjection on the
quotients by the spans of degree-one products.
Lemma~\ref{lem:s0-cup-defect} proves
\eqref{eq:cactus-cup-defect}, and hence failure of generation.
\end{proof}

\subsection{The classification}

\begin{theorem}[Classification by the forbidden subgraph $S_0$]
\label{thm:cup-generation-classification}
Let $\Gamma$ be a finite connected graph with at least one edge,
let $R$ be a nonzero commutative ring with identity, and fix $n\geq5$.  The following are equivalent:
\begin{enumerate}
\item $H^*(B_n\Gamma;R)$ is generated in degree one;
\item $\Gamma$ contains no topological copy of $S_0$;
\item $\Gamma$ is a bunch of grapes, equivalently
      $c_{\mathrm{top}}(\Gamma)\leq1$.
\end{enumerate}
If these conditions fail, degree-one products do not span
$H^2(B_n\Gamma;R)$.  The uniform bound $5$ is optimal.
In particular, the classification is independent of the coefficient ring.
\end{theorem}
\begin{proof}
Lemma~\ref{lem:cactus-grape-subgraphs} gives
(2)$\Leftrightarrow$(3), and Theorem~\ref{thm:cup-generation}
gives (3)$\Rightarrow$(1) at the fixed particle number $n$.

Suppose that $\Gamma$ is not a bunch of grapes.  If it contains
a subdivision of $\Theta_3$, then
Proposition~\ref{prop:theta-generation-obstruction} shows that
degree-one products fail to span $H^2$ for every $n\geq4$.
Otherwise, $\Gamma$ is a cactus containing $S_0$, and
Theorem~\ref{thm:cactus-cup-generation} gives the same failure
for every $n\geq5$.  This proves (1)$\Rightarrow$(3) and the
degree-two assertion over every $R$.

Finally, the braid group $\pi_1(B_4S_0)$ is a right-angled
Artin group \cite[Example~2.3]{KKP12}.  By asphericity,
$H^*(B_4S_0;R)$ is generated in degree one even though
$S_0$ is not a bunch of grapes.
Thus the uniform bound cannot be lowered to $4$.
\end{proof}

Together with Theorems~\ref{thm:two-particle-generation},
\ref{thm:three-particle-classification}, and
\ref{thm:four-particle-classification}, this proves
Theorem~\ref{main:cup-generation-classification} and gives
Table~\ref{tab:cup-generation-classification} at every particle number.

\end{document}